\documentclass[10pt]{amsart}

\usepackage{color}
\usepackage{graphicx, tikz}
\usepackage{xcolor}
\usepackage{cancel}
\usepackage{amssymb,amsfonts,amsthm,amsmath,calligra, enumerate, stmaryrd}
\usepackage{extarrows}
\usepackage[utf8]{inputenc}
\usepackage{accents}
\usepackage{slashed}
\usepackage{yfonts}
\usepackage{mathrsfs,pifont}
\usepackage{mathtools}

\usetikzlibrary{arrows.meta}

\usepackage[bookmarksnumbered=true, bookmarksopen=true]{hyperref}
\usepackage[all]{xy}

\usepackage[margin=1in]{geometry}
\usepackage{amsmath,amssymb}
\usepackage{xcolor}
\usepackage{tikz}
\usetikzlibrary{arrows.meta}

\theoremstyle{definition}

\newtheorem{Theorem}{Theorem}[section]
\newtheorem{Proposition}[Theorem]{Proposition}
\newtheorem{Lemma}[Theorem]{Lemma}
\newtheorem{Corollary}[Theorem]{Corollary}
\newtheorem{Definition}[Theorem]{Definition}

\newtheorem{Remark}[Theorem]{Remark}
\newtheorem{Example}[Theorem]{Example}

\numberwithin{equation}{section}

\def\ben{\begin{eqnarray*}}
\def\een{\end{eqnarray*}}

\newcommand{\oO}{\mathcal{O}}

\newcommand{\GL}{\mathrm{GL}}

\newcommand{\Z}{\mathbb{Z}}

\newcommand{\dR}{\textbf{R}}

\newcommand{\C}{\mathbb C}

\newcommand{\OO}{\mathcal O}
\newcommand{\cH}{\mathcal H}
\newcommand{\cK}{\mathcal K}
\newcommand{\cM}{\mathcal M}
\newcommand{\cA}{\sA}
\newcommand{\sA}{\mathscr A}

\newcommand{\frakm}{\mathfrak m}
\newcommand{\BPS}{\mathscr{BPS}^{\mathrm{coh}}}
\newcommand{\hK}{\widehat{\cK}}
\newcommand{\kK}{\mathcal{K}}

\newcommand{\id}{\mathrm{id}}
\newcommand{\disj}{\mathrm{disj}}

\DeclareMathOperator{\End}{End}
\DeclareMathOperator{\Hom}{Hom}

\DeclareMathOperator{\Tr}{Tr}
\DeclareMathOperator{\Sym}{Sym}
\DeclareMathOperator{\Spec}{Spec}
\DeclareMathOperator{\Supp}{Supp}
\DeclareMathOperator{\im}{im}

\DeclareMathOperator{\gr}{gr}
\DeclareMathOperator{\Coh}{Coh}

\DeclareMathOperator{\Span}{Span}
\DeclareMathOperator{\Cl}{Cl}

\newcommand{\HH}{\mathsf H}

\newcommand{\into}{\hookrightarrow}

\makeatletter
\newcommand{\ostar}{\mathbin{\mathpalette\make@circled\star}}
\newcommand{\make@circled}[2]{%
  \ooalign{$\m@th#1\smallbigcirc{#1}$\cr\hidewidth$\m@th#1#2$\hidewidth\cr}%
}
\newcommand{\smallbigcirc}[1]{%
  \vcenter{\hbox{\scalebox{0.77778}{$\m@th#1\bigcirc$}}}%
}
\makeatother

\title[Cohomological Hall algebra of $\mathbb{C}^4$]{Cohomological Hall algebra of  affine four-space}

\author{Yalong Cao}
\address{Morningside Center of Mathematics, Institute of Mathematics \& State Key Laboratory of Mathematical Sciences, Academy of Mathematics and Systems Sciences, Chinese Academy of Sciences, Beijing, China}
\email{yalongcao@amss.ac.cn}


\begin{document}

\begin{abstract}
We consider the cohomology of a two-periodic complex of coherent sheaves on the moduli stack of zero dimensional sheaves on $\mathbb{C}^4$. 
We construct an associative Hall product on this cohomology by pull-push along the attracting correspondence. 
We define coherent BPS sheaves and prove a PBW type theorem. 
We show that this cohomological Hall algebra acts on the coherent cohomology of Hilbert schemes of points on $\mathbb{C}^4$ with tautological insertions. 
As an application, we give a new proof of Nekrasov's magnificent four conjecture. 
Finally, we outline how the same cohomological Hall algebra acts on the coherent cohomology of moduli spaces of spiked instantons.

\end{abstract}

\maketitle

\setcounter{tocdepth}{1}
\tableofcontents




\section{Introduction}

\subsection{Background}

Cohomological Hall algebras (COHA) for quivers with potentials are introduced by Kontsevich-Soibelman \cite{KS}. 
Their theory and its dimensional reductions have subsequently been developed from various perspectives, including
connections to $\mathcal{W}$-algebras \cite{SV}, Yangian type algebras and their representations \cite{Dav, DM, RSYZ, VV1, VV2, MO, COZZ1, COZZ2} and many others. 
They are cohomological categorification of Donaldson-Thomas invariants of Calabi-Yau 3-folds that are representable by quivers with potentials. 
The aim of this paper is to study a four-dimensional analogue of cohomological Hall algebras. They are rooted in the recent development of Donaldson-Thomas theory on Calabi-Yau 4-folds \cite{CL, BJ, OT, Ku}, where the underlying vector spaces provide categorification \cite{Ku} of $K$-theoretic $\mathrm{DT}_4$ invariants defined in \cite{OT}.

\subsection{COHA of $\C^4$}

While there is no fundamental reason to limit one's attention to the affine four-space $\C^4$, for concreteness and applications in
mind, we fix our Calabi-Yau 4-fold to be $\C^4$ in this paper, and consider moduli stacks of zero dimensional sheaves on it. 
Such moduli stacks have a description by quivers with relations. 

To be precise, we fix $V_n=\C^n$, $G_n=\GL(V_n)$ and write the representation space and its quotient stack by 
\[
 R_n=\End(V_n)\otimes \C^4,\quad
\mathcal{A}_n=[R_n/G_n].
\]
Consider the quadratic oriented vector space $E_n=\End(V_n)\otimes\Lambda^2\C^4$ which defines a vector bundle on $\mathcal{A}_n$ and 
admits an isotropic section $s_n$ whose zero locus is isomorphic to the stack of length $n$ zero dimensional sheaves on $\C^4$:
$$s_n^{-1}(0)\cong \Coh^n_0(\C^4).$$
Fix a basis $e_0,e_1,e_2,e_3$ of $\C^4$ and consider the maximal isotropic subspace of $E_n$
$$F_n=\End(V_n)\otimes\Span(e_0\wedge e_1,e_0\wedge e_2,e_0\wedge e_3). $$ 
We  define a  $G_n$-equivariant two-periodic complex of finite rank vector bundles on $R_n$: 
\begin{equation}\label{intro eq:spinor}
 \hK_n=(\OO_{R_n}\otimes\Lambda^\bullet F_n^\vee, \, \delta),
\end{equation}
which descends to a  two-periodic complex on $\mathcal{A}_n$. Here the square root of the determinant line bundle can be chosen to be trivial, so we do not need to twist 
by that, see Remark \ref{rmk on twist by sq root} when we turn on the flavor torus. 

The cohomology sheaves of \eqref{intro eq:spinor} are supported on 
$\Coh^n_0(\C^4)$ and we define its pushforward by the good moduli space map $\pi_n: \Coh^n_0(\C^4)\to \Sym^n(\C^4)$  
to the symmetric product of $\C^4$:
$$\sA_n^{\bullet}:=(\pi_n)_*\cH^{\bullet}(\hK_n), \quad \sA:=\bigoplus_{n\geqslant 0}(\sA_n^{0}\oplus \sA_n^{1}).$$
Here $\sA_n^{\bullet}$ are \(\mathbb Z/2\)-graded  coherent sheaves by \cite[Thm.~4.16 (x)]{Alp}.
We also consider their global sections: 
$$\HH_n^{\bullet}:=\Gamma(\Sym^n(\C^4),\sA_n^{\bullet}), \quad \HH:=\bigoplus_{n\geqslant 0}(\HH_n^{0}\oplus\HH_n^{1}). $$
Here the vector spaces are also \(\mathbb Z/2\)-graded.

\begin{Theorem}[Theorem \ref{thm on Hall prod}, Proposition \ref{prop on hall product sheaf}]
The Hall product $*$ defined in \eqref{hall prod} endows $\sA$ and $\HH$ with unital associative algebra structures whose multiplication maps are even.
\end{Theorem}
We prove that volume-preserving linear changes of coordinates on $\C^4$ give isomorphic Hall products (Proposition \ref{prop:SL4}).
We also show how sheaf theoretic Hall product on $\sA$ behave when restricted to the 
open subset of pairs of zero-cycles with disjoint support (Theorem \ref{thm:factorization}).

\subsection{Coherent BPS sheaf and PBW type theorem}

Motivated by the work of Davison-Meinhardt \cite{DM}, we want to define BPS sheaf in the coherent cohomology.  
For $1\leqslant r\leqslant n$, we define a closed subset of $\Sym^n(\C^4)$:
\[
 Z_{n,\leqslant r}=\{\xi\in \Sym^n(\C^4):\#\Supp(\xi)\leqslant r\},
\]
and consider the subsheaf of sections (set-theoretically) supported on $Z_{n,\leqslant r}$:
$$\cH^0_{Z_{n,\leqslant r}}(-). $$ 
The \textit{support filtration} of $\sA_n$ is
\begin{equation*} 
 P_r\sA_n:=\cH^0_{Z_{n,\leqslant r}}(\sA_n)=\cH^0_{Z_{n,\leqslant r}}(\sA^0_n)\oplus \cH^0_{Z_{n,\leqslant r}}(\sA^1_n).
\end{equation*}
For $n>0$, the \textit{coherent BPS sheaf} and its coherent cohomology are
\begin{equation*} 
 \BPS_n:=P_1\sA_n, \quad
 \mathfrak g_n:=\Gamma(\Sym^n(\C^4),\BPS_n).
\end{equation*}
\begin{Lemma}[Lemma \ref{lem:filtered}]
For any $r,s\geqslant 1$, with respect to the Hall product $*$, we have 
\[
 P_r\sA*P_s\sA\subseteq P_{r+s}\sA,\quad
 [P_r\sA,P_s\sA]_*\subseteq P_{r+s-1}\sA,
\]
where $ [-,-]_*$ is the graded Hall commutator.
\end{Lemma}
Therefore $ [-,-]_*$ decorates $\mathfrak g=\bigoplus_{n>0}\mathfrak g_n$ with a $\Z/2$-graded Lie algebra structure.

\begin{Theorem}[Theorems \ref{thm:PBW}, \ref{cor on Ug}]
For sheaf theoretic Hall algebra $(\sA,*)$ \eqref{eq:Hall-sheaf}, Hall product induces an
isomorphism of graded-commutative algebra objects in the category of \(\mathbb Z/2\)-graded coherent sheaves
\begin{equation}\label{eq:PBW}
\Phi\colon \Sym_\odot(\BPS)\xrightarrow{\sim}\gr_P\sA.
\end{equation}
Hall symmetrization \eqref{equ on hall sym} induces an isomorphism of filtered $\Z/2$-graded sheaves
\begin{equation}\label{eq:symmetrization}
\mathrm{sym}\colon \Sym_\odot(\BPS)\xrightarrow{\sim}\sA.
\end{equation}
By taking global sections, the natural inclusion \(\mathfrak g\hookrightarrow\mathsf H\) induces an 
isomorphism of filtered associative superalgebras
\[
U(\mathfrak g)\xrightarrow{\sim}\mathsf H.
\]
Here \(U(\mathfrak g)\) is the universal enveloping algebra equipped with the PBW filtration and \(\mathsf H\) is with the support filtration.
\end{Theorem}

\subsection{COHA modules}
Consider the moduli of framed representations with cyclic stability: 
$$A_{n,1}:=\big\{(X_0,X_1,X_2,X_3,v)\in \End(V_n)^{\oplus 4}\times V_n:v\text{ is cyclic}\big\}/\mathrm{GL}(V_n). $$
The closed locus on which the matrices $X_i$'s commute is the Hilbert scheme of $n$-points on $\C^4$: 
\[
\operatorname{Hilb}^n(\mathbb C^4)\subset A_{n,1}.
\]
Recall the two-periodic complex $\hK_n$ and we define its pullback to \(A_{n,1}\) as $\kK_n^{\mathrm{fr}}$. 
Consider its tensor product with the wedge product of the dual of tautological bundle $\mathcal V_n$:
\begin{equation*}
\mathrm{Taut}_n(y):=\bigoplus_{j=0}^n\bigl(\kK_n^{\mathrm{fr}}\otimes\Lambda^j\mathcal V_n^\vee\bigr)
                 [j]\otimes y^{\,j-n/2}.
\end{equation*}
Here $y$ is the character of an extra  trivial $\C_y^*$-action and we pass to the double cover $\widetilde{\C}_y^*$ of the torus on which \(y^{1/2}\) exists.
We refer to \S \ref{sect on conn to nek} and also \cite{Nek1, CKM, KR, CK} for its connections to tautological $\mathrm{DT}_4$ invariants of $\C^4$. 
Define its hypercohomology:
\begin{equation}\label{equ on Mny intro}M_n(y):=\mathbb H^{0}(A_{n,1},\mathrm{Taut}_n(y))\oplus \mathbb H^{1}(A_{n,1},\mathrm{Taut}_n(y)), \quad M(y)=\bigoplus_{n\geqslant 0}M_n(y). \end{equation}
\begin{Theorem}[Theorem \ref{thm on coha ass}]
There is a natural unital left COHA module structure on \(M(y)\). Moreover, upon assigning the character \(y^{-k/2}\) to \(\HH_k^{ }\), the action is \(\widetilde{\mathbb C}_y^*\)-equivariant.
\end{Theorem}

\subsection{Applications to Nekrasov's conjecture}

Take the Calabi-Yau torus 
$$T:=\big\{(t_0,t_1,t_2,t_3)\in (\C^*)^4: t_0t_1t_2 t_3=1\big\}. $$
It is easy to check the above COHA and the COHA module  can be made $T$-equivariant.
We define 
$$Z_{\mathbb C^4}^{\mathrm{DT_4}}(q,y):=\sum_{n,j}a_{n,j}q^ny^{j-n/2},  
$$
where $a_{n,j}:=\chi_T^{\mathrm{loc}}(\mathbb H^\bullet(A_{n,1}, \kK_n^{\mathrm{fr}}\otimes\Lambda^j\mathcal V_n^\vee[j]))$ is the $T$-equivariant Euler characteristic defined by torus localization formula. The generating series encodes Nekrasov's invariants by \eqref{equality to nek inv}\,\footnote{To be more precise, we define Nekrasov's invariants 
as torus localized $K$-theoretic invariants instead of those given by combinatoric formula as in the original approach of \cite{Nek1}.}.
\begin{Theorem}[Theorem \ref{thm on ZDT4}]
\[
Z_{\mathbb C^4}^{\mathrm{DT_4}}(q,y)
=
\operatorname{Exp}\left(
\frac{[t_0t_1][t_0t_2][t_0t_3][y]}
{[t_0][t_1][t_2][t_3]
[y^{1/2}q][y^{1/2}q^{-1}]}
\right).
\]
Here \(\operatorname{Exp}\) is the plethystic exponential.
\end{Theorem}
This is first conjectured by Nekrasov \cite{Nek1} and proved by Kool-Rennemo \cite{KR} using factorization sequence of Okounkov. 
Our proof uses categorification by vector spaces \eqref{equ on Mny intro} and the Hall algebra action.

To be more precise, we use Kempf-Ness stratification on the stack of framed representations to deduce a recursive formula of $a_{n,j}$
(Proposition \ref{prop on rec id}), where the initial value $a_{n,0}$ is fixed by the vacuum-generated submodule (Proposition \ref{prop on vac gene})
of the COHA action. These provide a strong constrain on the shape of the formula for $Z_{\mathbb C^4}^{\mathrm{DT_4}}(q,y)$, where 
it is expressed using character of the COHA, see \eqref{equ on Zdt4}.
Then we use PBW type theorem to reduce the calculation to the computation of character formula of the BPS Lie algebra,
which we compute using dimensional reduction (Proposition \ref{prop on dim red}) to Okounkov's computation of $K$-theoretic DT invariants 
of $\mathrm{Hilb}(\C^3)$ \cite{Oko}.

Our proof shares with that of Kool-Rennemo \cite{KR} the idea of factorization over disjoint zero-cycles. While \cite{KR} establishes factorizability for sheaves arising from Hilbert schemes and applies Okounkov's factorization lemma, we establish factorization for the (globally defined) Hall product on the unframed moduli stacks. This leads to a PBW theorem and provides a Lie-theoretic interpretation of the plethystic exponential formula. The framed partition function is then recovered from the unframed one via the Kempf-Ness stratification as mentioned above.


Finally in \S \ref{sec on spiked mod}, we sketch a construction of COHA action on the cohomology of periodic complexes on moduli spaces of spiked instantons 
of Nekrasov \cite{Nek2}. A similar construction is expected for tetrahedron instantons of \cite{PYZ}. 
It is also interesting to explore connections to related topics in physics literature in the future, e.g.\,\cite{KN1, KN2, HLTW}.

\subsection*{Acknowledgments}
The project of computing $\mathrm{DT}_4$ invariants of Hilbert schemes of points on $\C^4$ began since the author visited Martijn Kool on 2017, and has led to several subsequent joint works.
The author is deeply grateful to him for their long-standing collaboration and many fruitful discussions.
This work benefits from helpful communications with Xiaolong Liu, Yukinobu Toda, Yehao Zhou. 
We also thank Pavel Safronov for related discussions when the author visited Edinburgh on September 2023.

\subsection*{Statements and Declarations}We have no conflicts of interest to disclose.


\subsection*{AI disclosure} 

The author used ChatGPT-6 Astra to discuss mathematical ideas, check and refine arguments, and improve the exposition. The paper was written by the author, who 
verified all arguments and references and takes full responsibility for its contents.

\section{Coherent cohomology}\label{sec:model}
The moduli stack of zero dimensional sheaves on $ X=\C^4$ of length $n$:
$$\cM_n=\Coh^n_0(X)$$
has a good moduli space map  
\[
 \pi_n:\cM_n\rightarrow \Sym^n(X)
\]
to the symmetric product, 
which assigns a sheaf to its support cycle, with multiplicities. We write
$$\Delta_n: X\to \Sym^n(X), \quad x\mapsto n[x] $$ 
for the small diagonal when $n>0$.
The stack $\cM_n$ has a presentation by quiver with relation, e.g. \cite[App.~B]{CZZ}.

Let $V_n=\C^n$, $G_n=\GL(V_n)$ and write the representation space and its stack quotient: 
\[
 R_n=\End(V_n)^{\oplus4},\quad
\mathcal{A}_n=[R_n/G_n].
\]
Choose a basis $e_0,e_1,e_2,e_3$ of $W=\C^4$ with the standard volume form $e_0\wedge e_1 \wedge e_2 \wedge e_3$, and consider the oriented quadratic space
\begin{equation}\label{eq:quadratic}
E_n=\End(V_n)\otimes\Lambda^2W,
\end{equation}
where the pairing is given by combining trace and wedge product. 
The section
\begin{equation}\label{equ on sect sn}
 s_n=\sum_{i<j}[X_i,X_j]\otimes (e_i\wedge e_j): R_n\to E_n
\end{equation}
satisfies 
\begin{equation}\label{equ on Mn}\cM_n\cong [s_n^{-1}(0)/G_n]. \end{equation}
Using the volume form, we may write 
\begin{equation}\label{equ on max iso}
E_n=F_n\oplus F_n^\vee, \quad 
F_n=\End(V_n)\otimes\Span(e_0\wedge e_1,e_0\wedge e_2,e_0\wedge e_3). \end{equation}
Then  
\[
 s_n=(E,J), \quad E=\sum_{i=1}^3[X_0,X_i]\,e_0\wedge e_i, \,\,\, J=\sum_{1\leqslant i<j}[X_i,X_j]\otimes (e_i\wedge e_j)
\]
The Jacobi identity and cyclic invariance of the trace map imply that 
$\langle E,J\rangle=0$, i.e. $s_n$ is isotropic.

Consider the $G_n$-equivariant \textit{two-periodic complex} of vector bundles on $R_n$: 
\begin{equation}\label{eq:spinor}
 \hK_n=(\OO_{R_n}\otimes\Lambda^\bullet F_n^\vee, \, \delta=\iota_E+J\wedge).
\end{equation}
Here $\delta^2=0$ and we note that $\sqrt{\det F_n}$ can be trivialized $G_n$-equivariantly. In terms of conventions in \cite{Ku}, the spin structure can be chosen trivially. 
\begin{Remark}
The above setting gives rise to a \textit{Clifford algebra}
\(\mathrm{Cl}( E_n)\), which is generated by \(v\in F_n\) and \(\lambda\in F_n^\vee\), with relations
\[
vv'+v'v=0,\quad
\lambda\lambda'+\lambda'\lambda=0,\quad
v\lambda+\lambda v=\lambda(v)\,1.
\]
And $\OO_{R_n}\otimes\Lambda^\bullet F_n^\vee$ is a $\mathrm{Cl}( E_n)$-module, where 
a vector \(v\) acts by contraction \(\iota_v\), and a covector \(\lambda\) acts by wedge multiplication \(\lambda\wedge(-)\). In particular, the differential $\delta$ is the action of the element \(E+J\).
\end{Remark}
\begin{Remark}\label{rmk on twist by sq root}
When we turn on the flavor torus 
$$T=\big\{(t_0,t_1,t_2,t_3)\in(\mathbb C^*)^4 : t_0t_1t_2t_3=1\big\}, $$ 
the $T$-equivariant version of \eqref{eq:spinor} needs to be twisted by the square root:
$$\sqrt{\det F_n}=t_0^{n^2}.$$
We continue to denote the resulting equivariantly twisted two-periodic complex by \(\widehat{\mathcal K}_n\).
\end{Remark}
\begin{Remark}
Throughout the paper, we adopt the standard Koszul sign convention for tensor products of two-periodic complexes. For two such complexes \((\mathcal K_1,\delta_1)\) and \((\mathcal K_2,\delta_2)\), the differential on their tensor product is 
\[
\delta(x\otimes y)
=\delta_1x\otimes y
+(-1)^{|x|}x\otimes\delta_2y,
\]
where \(x,y\) are homogeneous local sections. The same convention applies to external tensor products. The shift \([k]\) changes the parity by \(k\bmod 2\) and multiplies the differential by \((-1)^k\).
\end{Remark}
By the $G_n$-equivariance, we may view $\hK_n$ as a two-periodic complex on $[R_n/G_n]$. 
Its cohomology sheaves define coherent sheaves:
\[
 \cH^{0}(\hK_n)=\ker\delta_{0}/\im\delta_{1},
 \quad
 \cH^{1}(\hK_n)=\ker\delta_{1}/\im\delta_{0}.
\]
For local vectors \(\alpha\in F_n^\vee\), \(v\in F_n\), the anticommutator identities give
\begin{equation}\label{equ on cliff mult}
\delta(\alpha\wedge\,)+(\alpha\wedge\,)\delta=\alpha(E)\,\mathrm{id},
\quad
\delta\iota_v+\iota_v\delta=J(v)\,\mathrm{id}.
\end{equation}
Thus multiplication by each component of \(E\) and \(J\) is null-homotopic, so the ideal of the zero locus of \(s_n\) annihilates both cohomology sheaves.
Therefore the cohomology sheaves descend to 
the moduli stack  
\[
 \cM_n=\Coh_0^n(\C^4).
\]
\begin{Definition}\label{def on An Hn}
Define the following sheaves on $\Sym^n(\C^4)$:
\begin{equation}\label{equ on state sheaves} 
\sA_n^{\bullet}:=(\pi_n)_*\cH^{\bullet}(\hK_n), \quad  \sA_n:=\sA_n^{0}\oplus\sA_n^{1}, \quad \sA:=\bigoplus_{n\geqslant 0}\sA_n, \end{equation}
and vector spaces 
\begin{equation}\label{equ on state space} \HH_n^{\bullet}:=\Gamma(\Sym^n(\C^4),\sA_n^{\bullet}), \quad  \HH_n:=\HH_n^{0}\oplus\HH_n^{1}, \quad \HH:=\bigoplus_{n\geqslant 0}\HH_n. 
\end{equation}
Here we set $\sA_0=\HH_0=\C$. Sometimes we also write $\sA_n=\sA_n^{\bullet}$, $\HH_n^{}=\HH_n^{\bullet}$ when there is no ambiguity.
\end{Definition}
\begin{Remark}
Since global section functor on $\mathcal{A}_n=[R_n/G_n]$ is exact, we have 
$$\HH_n^{\bullet}=\mathbb H^{\bullet}(\mathcal{A}_n, \hK_n)=
H^{\bullet}(\Gamma(\mathcal{A}_n, \hK_n),\delta).$$
\end{Remark}
\begin{Example}
We have $\sA_1^{0}=\oO_{\C^4}\otimes W$, $\sA_1^{1}=\oO_{\C^4}\otimes W^\vee$, where $W=\C^4$.
\end{Example}

 \section{Hall product}\label{sec:Hall}
 
 In this section, we define a Hall product on the coherent cohomology \eqref{equ on state space}
 and verify associativity. We also show this Hall product can be sheafified to a product structure on \eqref{equ on state sheaves}. 

\subsection{Attracting correspondence}
Fix $n=a+b$ and $V_n=V_a\oplus V_b$. Consider the parabolic subgroup
\[
 P=\{g\in G_n:g(V_a)=V_a\},\quad
 \mathfrak p=\operatorname{Lie}(P)
   =\{A\in\End(V_n):A(V_a)\subset V_a\}.
\]
Here $\mathfrak p$ is the Lie algebra
consists of block upper-triangular endomorphisms of form
\[
 \begin{pmatrix}A&C\\0&B\end{pmatrix},\quad
 A\in\End(V_a),\quad B\in\End(V_b),\quad C\in\Hom(V_b,V_a).
\]
The correspondence of smooth quotient stacks is
\begin{equation}\label{equ on attr corr}
\mathcal{A}_a\times\mathcal{A}_b
 \xleftarrow{q}\mathcal E^A_{a,b}:=[\mathfrak p^{\oplus4}/P]
 \xrightarrow{p}\mathcal{A}_{a+b}. 
\end{equation}
Here $P$ acts on $\mathfrak p^{\oplus4}$ by simultaneous conjugation. 
The maps are given by 
$$p(V,U,X_0,X_1,X_2,X_3)=(V,X_0,X_1,X_2,X_3), $$
$$q(V,U,X_0,X_1,X_2,X_3)=((U,X_0,X_1,X_2,X_3), (V/U,X_0,X_1,X_2,X_3)),$$
where $V$ and $U$ are of rank $n$ and $a$ respectively.
The map $q$ is obviously smooth.  
\begin{Lemma}\label{lem on proper smooth}
The map $p$ is representable, proper and perfect\footnote{This means the map has finite Tor-dimension.}. With
$M:=\Hom(V_a,V_b)$, regarded as the descent bundle on
$\mathcal E^A_{a,b}$, there is a canonical isomorphism
\begin{equation}\label{eq:duality-line}
 p^!\OO_{\mathcal{A}_{a+b}}
 \cong(\det M)^3[-3ab].
\end{equation}
\end{Lemma}
\begin{proof}
Let $n=a+b$. After base change by the atlas $R_n\to\cA_n$, the morphism $p$ is represented by $\widetilde p:Y\to R_n$, where
\[
Y=\{(U,X_\bullet)\in\operatorname{Gr}(a,V_n)\times R_n:
                  X_i(U)\subset U\text{ for }0\leqslant i \leqslant 3\}.
\]
It factors as the closed immersion followed by a projection
\[
Y\xrightarrow{ i } Z:=\operatorname{Gr}(a,V_n)\times R_n\xrightarrow{ r }R_n.
\]
In particular, $p$ is representable and proper. 

Consider the exact sequence of tautological bundles on $\operatorname{Gr}(a,V_n)$: 
\[
0\rightarrow\mathcal U\rightarrow V_n\otimes\OO_{\operatorname{Gr}(a,V_n)}
 \rightarrow\mathcal Q\rightarrow0.
\]
We use the same notation for its pullbacks. Then $M$ is the descent of $\mathcal Hom(\mathcal U,\mathcal Q)|_Y$ from $Y$ to $\mathcal E^A_{a,b}$.
And the defining equations of $Y$ are
given by the four compositions 
\begin{equation}\label{equ on sect on hom bdl}\mathcal U\hookrightarrow V_n\otimes\OO_Z\xrightarrow{X_i}
V_n\otimes\OO_Z\twoheadrightarrow\mathcal Q, \quad \text{where}\,\, 0\leqslant i \leqslant 3. 
\end{equation}
Together these form a section of
$\mathcal Hom(\mathcal U,\mathcal Q)\otimes W$. In a local chart, we may write
\[
X_i=\begin{pmatrix}A_i&C_i\\D_i&B_i\end{pmatrix},
\]
then the equations are $D_i=0$ for all $i$. Therefore $i$ is a regular immersion
of codimension $4ab$, with normal bundle
$$N_{Y/Z}\cong(\mathcal Hom(\mathcal U,\mathcal Q)\otimes W)|_Y. $$ 
Since $r$ is smooth, this also proves that
$p$ is perfect.

By a straightforward calculation, we obtain canonical $G_n$-equivariant isomorphisms:
\[
i^!\OO_Z\cong\det(\mathcal Hom(\mathcal U,\mathcal Q)\otimes W)[-4ab],\quad
r^!\OO_{R_n}\cong(\det\mathcal Hom(\mathcal U,\mathcal Q))^{-1}[ab].
\]
Therefore 
\begin{align*}
\widetilde p^!\OO_{R_n}
 &\cong i^!r^!\OO_{R_n}\cong\det(\mathcal Hom(\mathcal U,\mathcal Q)\otimes W)\otimes(\det\mathcal Hom(\mathcal U,\mathcal Q))^{-1}[-3ab].
\end{align*}
Using the fixed volume form to trivialize $\det W$, and descent from the atlas to
$\mathcal E^A_{a,b}$, we obtain the claim. 
\end{proof}

\begin{Proposition}\label{prop:coefficient}
On $\mathcal E^A_{a,b}$, there is a canonical map of two-periodic complexes
\begin{equation}\label{fab}f_{a,b}: q^*(\hK_a\boxtimes\hK_b)\to p^!\hK_{a+b}. \end{equation}
\end{Proposition}
\begin{proof}
We claim that there is a natural inclusion of two-periodic complexes
\begin{equation}\label{equ on nat incl}
(\det M)^{-3}[3ab]\otimes
q^*( \hK_a\boxtimes \hK_b)
\hookrightarrow p^* \hK_n.
\end{equation}
Then the proposition follows by combining it with \eqref{eq:duality-line}, and using $p^!(-)=p^*(-)\otimes p^!\oO$.

Let
\[
\mathfrak g=\operatorname{End}(V_n),\quad
\mathfrak u=\operatorname{Hom}(V_b,V_a)\subset\mathfrak p,
\]
where \(\mathfrak u\) consists of strictly upper-block matrices. Denote  
\[
\C^3_{e_0\wedge}=\operatorname{Span}(e_0\wedge e_1,e_0\wedge e_2,e_0\wedge e_3),  
\]
hence $F_n=\mathfrak g\otimes \C^3_{e_0\wedge}$.
The parabolic subgroup \(P\) preserves the filtration
$\mathfrak u\subset\mathfrak p\subset\mathfrak g$, 
which gives inclusions
\[
C:=\left((\mathfrak g/\mathfrak p)\otimes \C^3_{e_0\wedge}\right)^\vee
 \subset
D:=\left((\mathfrak g/\mathfrak u)\otimes \C^3_{e_0\wedge}\right)^\vee
\subset F_n^\vee.
\]
Since \(\mathfrak g/\mathfrak p\cong M=\operatorname{Hom}(V_a,V_b)\), we obtain 
\[
C\cong(M\otimes \C^3_{e_0\wedge})^\vee,\quad
D/C\cong F_a^\vee\oplus F_b^\vee.
\]
There is a canonical injective map
\begin{equation}\label{equ on Psi}
\Psi\colon \det C\otimes\Lambda^\bullet(D/C)
\rightarrow\Lambda^\bullet F_n^\vee
\end{equation}
defined by
\[
\Psi\bigl(\eta\otimes
(\bar v_1\wedge\cdots\wedge\bar v_k)\bigr)
=
\eta\wedge v_1\wedge\cdots\wedge v_k,
\]
where \(v_i\in D\) are any lifts of \(\bar v_i\).
This is well-defined as choosing a different lift adds an element of \(C\), which wedges to zero against the volume form \(\eta\in\Lambda^mC\). 
By choosing a splitting, one can show that $\Psi$ is injective. 
As the filtration is preserved by \(P\)-action and the construction is canonical, \(\Psi\) is \(P\)-equivariant and descends to \(\mathcal E^A_{a,b}\).

Next we show $\Psi$ is a chain map with respect to the differential $\delta_n=\iota_E+J\wedge$.
On \(\mathfrak p^{\oplus4}\), all four matrices are upper triangular, so all their commutators are upper triangular. Therefore
\(E\in\mathfrak p\otimes \C^3_{e_0\wedge}\), hence contraction \(\iota_E\) kills \(C\), and \[
  \iota_E\eta=0.
  \]
Under the trace pairing, we may view $J\in F_n^\vee$.  
As an upper-triangular matrix has zero trace pairing with every strictly upper-block matrix, hence $J\in D\subset F_n^\vee$. 
Note also that the induced operator of $\delta_n$ on \(D/C\cong F_a^\vee\oplus F_b^\vee\) is exactly the differential \(\delta_{a,b}\) of the tensor product of the two diagonal complexes.

Therefore, for \(\omega\in\Lambda^\bullet(D/C)\) and any lift \(\widetilde\omega\), we have 
\[
\begin{aligned}
\delta_n(\eta\wedge\widetilde\omega)
&=\iota_E(\eta\wedge\widetilde\omega)
  +J\wedge\eta\wedge\widetilde\omega\\
&=(-1)^{3ab}\eta\wedge
  \bigl(\iota_E\widetilde\omega+J\wedge\widetilde\omega\bigr)\\
&=(-1)^{3ab}\Psi(\eta\otimes\delta_{a,b}\omega),
\end{aligned}
\]
where last equality holds because any ambiguity between lifts contains an extra factor from \(C\), and hence vanishes after wedging with \(\eta\).

In the two-periodic convention, shifting by \([3ab]\) results in multiplying the differential by \((-1)^{3ab}\). With this shift, \(\Psi\) is an even map of complexes.
The determinant calculation gives
\[
\det C=(\det M)^{-3}.
\]
Substituting this into the wedge map $\Psi$ gives precisely \eqref{equ on nat incl}.
\end{proof}
\begin{Remark}\label{rmk on Lab}
Denote $L_{a,b}=\operatorname{Hom}(V_b,V_a)\otimes\Lambda^2W$. Then 
\[
\left\{\psi\in\mathcal O_{\mathfrak p^{\oplus4}}\otimes\Lambda^\bullet F_n^\vee
 \ \middle|\ \ell\cdot\psi=0\text{ for every }\ell\in L_{a,b}\right\}
\]
gives the inclusion of complexes \eqref{equ on nat incl}, equivalently \eqref{equ on Psi}.
\end{Remark}

\subsection{Hall products and associativity}

Recall state spaces \eqref{equ on state space}, 
the canonical map \eqref{fab} of two-periodic complexes:
$$f_{a,b}:q^*(\hK_a\boxtimes\hK_b)\to p^!\hK_{a+b}, $$ 
and the trace map in Grothendieck duality
$$\Tr_p:\dR p_*p^!\hK_{a+b}\to\hK_{a+b}. $$ 

\begin{Definition}\label{def:Hall-product}
For $n=a+b$, the \textit{Hall product} is given by the composition  
\begin{equation}\label{hall prod}
\begin{aligned}
*:\mathsf H_a\otimes\mathsf H_b
&\xrightarrow{\boxtimes}
\mathbb H^{\bullet}\!\left(
\mathcal  A_a\times \mathcal A_b, 
\widehat{\mathcal K}_a\boxtimes\widehat{\mathcal K}_b)
\right)\\
&\xrightarrow{q^*}
\mathbb H^{\bullet}\!\left(
\mathcal E^A_{a,b},
q^*(\widehat{\mathcal K}_a\boxtimes\widehat{\mathcal K}_b)
\right)\\
&\xrightarrow{f_{a,b}}
\mathbb H^{\bullet}\!\left(
\mathcal E^A_{a,b},p^!\widehat{\mathcal K}_n
\right)\\
&\xrightarrow{\;\mathrm{Tr}_p\;}
\mathbb H^{\bullet}(\mathcal A_n,\widehat{\mathcal K}_n)
=\mathsf H_n.
\end{aligned}
\end{equation}
\end{Definition}

\begin{Theorem}\label{thm on Hall prod}
The Hall product defines an unital and associative even algebra structure on
$\HH=\bigoplus_{n\geqslant 0}\HH_n$. 
\end{Theorem}
\begin{proof}

Both \((x*y)*z\) and \(x*(y*z)\) are computed using the same stack of invariant flags
\[
0\subset V_a\subset V_{a+b}\subset V_{a+b+c}.
\]
To compare them, we define
\[
\mathcal E_{a,b,c}
=
\left\{
\begin{array}{l}
(V_{a+b+c},V_a,V_{a+b},X_0,\ldots,X_3) :
\dim V_{\bullet}=\bullet\,, \\
X_i(V_a)\subset V_a, \quad X_i(V_{a+b})\subset V_{a+b}
\end{array}
\right\}\Big/\text{isomorphisms}.
\]
Let $P_{a,b,c}$ be the parabolic subgroup preserving $V_{a}$ and $V_{a+b}$, and $\mathfrak p_{a,b,c}:=\mathrm{Lie}(P_{a,b,c})$. Then 
\[
\mathcal E_{a,b,c}=\left[\mathfrak p_{a,b,c}^{\oplus4}/P_{a,b,c}\right].
\]
There are maps
\[
\mathcal{A}_a\times\mathcal{A}_b\times\mathcal{A}_c
\xleftarrow{q_3}\mathcal E_{a,b,c}\xrightarrow{p_3}\mathcal{A}_n,
\]
where \(q_3\) remembers the induced matrices action on
$V_a$, $V_{a+b}/V_a$, $V_{a+b+c}/V_{a+b}$, and \(p_3\) forgets the flag.

We have two flat base-change squares:
\begin{equation}\label{two cart diag LR}
\xymatrix{
\mathcal E_{a,b,c}  \ar[d]_{r_L} \ar[r]^-{s_L} & \mathcal E^A_{a,b}\times\mathcal{A}_c  \ar[d]^{p_{a,b}\times \id} \\
\mathcal E^A_{a+b,c} \ar[r]^{q_{a+b,c}\quad} &  \mathcal{A}_{a+b}\times\mathcal{A}_c,
}
\qquad 
\xymatrix{
\mathcal E_{a,b,c}  \ar[d]_{r_R} \ar[r]^-{s_R} & \mathcal{A}_a\times\mathcal E^A_{b,c} \ar[d]^{\id \times p_{b,c}} \\
\mathcal E^A_{a,b+c} \ar[r]^{q_{a,b+c} \quad} &  \mathcal{A}_a\times\mathcal{A}_{b+c},
}
\end{equation}
where \(r_L\) forgets \(V_a\), \(r_R\) forgets \(V_{a+b}\). In particular,
\begin{equation}\label{equ on ppp}
p_3=p_{a+b,c}\circ r_L
=p_{a,b+c}\circ r_R, \quad q_3=(q_{a,b}\times1)\circ s_L.
\end{equation}
To compare the morphisms \eqref{fab}, we denote
\[
\widehat{\mathcal K}_{abc}
=
\widehat{\mathcal K}_a\boxtimes
\widehat{\mathcal K}_b\boxtimes
\widehat{\mathcal K}_c.
\]
To compute \((x*y)*z\), we consider the composition
\begin{equation}\label{equ fL}
\begin{aligned}
f_L:q_3^*\widehat{\mathcal K}_{abc}
&\xrightarrow{s_L^*(f_{a,b}\boxtimes1)}
s_L^*(p_{a,b}^!\widehat{\mathcal K}_{a+b}\boxtimes\widehat{\mathcal K}_c)\\
&\overset{\sim}{\longrightarrow}
r_L^!q_{a+b,c}^*(\widehat{\mathcal K}_{a+b}\boxtimes\widehat{\mathcal K}_c)\\
&\xrightarrow{r_L^!f_{a+b,c}}
r_L^!p_{a+b,c}^!\widehat{\mathcal K}_n
\overset{\sim}{\longrightarrow}p_3^!\widehat{\mathcal K}_n,
\end{aligned}
\end{equation}
where the first isomorphism uses the flat base change  
\begin{equation}\label{equ on theta}
\theta:
s_L^*(p_{a,b}^!\widehat{\mathcal K}_{a+b}\boxtimes\widehat{\mathcal K}_c)
\xrightarrow{\sim}
r_L^!q_{a+b,c}^*(\widehat{\mathcal K}_{a+b}\boxtimes\widehat{\mathcal K}_c).
\end{equation}
To compute \(x*(y*z)\), we consider the composition
\begin{equation}\label{equ fR}
\begin{aligned}
f_R:q_3^*\widehat{\mathcal K}_{abc}
&\xrightarrow{s_R^*(1\boxtimes f_{b,c})}
s_R^*(\widehat{\mathcal K}_a\boxtimes p_{b,c}^!\widehat{\mathcal K}_{b+c})\\
&\overset{\sim}{\longrightarrow}
r_R^!q_{a,b+c}^*(\widehat{\mathcal K}_a\boxtimes\widehat{\mathcal K}_{b+c})\\
&\xrightarrow{r_R^!f_{a,b+c}}
r_R^!p_{a,b+c}^!\widehat{\mathcal K}_n
\overset{\sim}{\longrightarrow}p_3^!\widehat{\mathcal K}_n.
\end{aligned}
\end{equation}
To show $f_L=f_R$, we choose a local splitting:
\[
V_{a+b+c}=V_a\oplus V_b\oplus V_c,
\]
which is compatible with the fixed flag. The construction \eqref{equ on Psi} involves three bundles of off-diagonal covectors 
\[
C_{ab},\,\,\, C_{ac},\,\,\, C_{bc}.
\]
Both compositions above insert the top exterior powers of all three bundles.
For the first composition, the wedges are grouped into
\[
C_{ab}\,\,\,\text{and}\,\,\,(C_{ac}\oplus C_{bc}),
\]
while for the second, they are grouped into
\[
(C_{ab}\oplus C_{ac})\,\,\,\text{and}\,\,\, C_{bc}.
\]
Both compositions are the single top exterior power map for
$C_{ab}\oplus C_{ac}\oplus C_{bc}$, which shows $f_L=f_R$.

It remains to show the iterated pushforwards and traces become the trace along \(p_3\). 

In the left square \eqref{two cart diag LR}, start with the class 
\[
\alpha=
f_{a,b}\bigl(q_{a,b}^*(x\boxtimes y)\bigr)\boxtimes z\in \mathbb H\!\left(
\mathcal E^A_{a,b}\times\sA_c,\,
p_{a,b}^!\widehat{\mathcal K}_{a+b}
\boxtimes\widehat{\mathcal K}_c
\right).
\]
Compatibility of trace with external products gives
\begin{equation}\label{equ B}
\operatorname{Tr}_{p_{a,b}}(\alpha)=(x*y)\boxtimes z.
\end{equation}
We chase this class through the following diagrams.

The compatibility of trace map with flat base change implies a commutative diagram 
\begin{equation}\label{equ C}
\xymatrix{
\mathbb H(\mathcal E^A_{a,b}\times\mathcal{A}_c,p_{a,b}^!\widehat{\mathcal K}_{a+b}\boxtimes\widehat{\mathcal K}_c)
  \ar[d]_{ \theta\circ s_L^*} \ar[r]^-{\operatorname{Tr}_{p_{a,b}}} & \mathbb H(\mathcal{A}_{a+b}\times\mathcal{A}_c,\widehat{\mathcal K}_{a+b}\boxtimes\widehat{\mathcal K}_c) 
   \ar[d]^{q_{a+b,c}^*} \\
\mathbb H(\mathcal E_{a,b,c},r_L^!q_{a+b,c}^*(\widehat{\mathcal K}_{a+b}\boxtimes\widehat{\mathcal K}_c)) 
\ar[r]^{\operatorname{Tr}_{r_L} } &  \mathbb H(\mathcal E^A_{a+b,c},q_{a+b,c}^*(\widehat{\mathcal K}_{a+b}\boxtimes\widehat{\mathcal K}_c)).
}
\end{equation}
Using \eqref{equ B} and the commutative diagram \eqref{equ C}, we get
\begin{equation}\label{equ D}
\operatorname{Tr}_{r_L}(\theta(s_L^*\alpha))
=
q_{a+b,c}^*\bigl((x*y)\boxtimes z\bigr).
\end{equation}
By the naturality of the trace map 
\[
\dR r_{L*}r_L^!\rightarrow\mathrm{id},
\]
we get a commutative diagram 
\begin{equation}\label{equ E}
\xymatrix{
\mathbb H(\mathcal E_{a,b,c},r_L^!q_{a+b,c}^*(\widehat{\mathcal K}_{a+b}\boxtimes\widehat{\mathcal K}_c))
  \ar[d]_{\operatorname{Tr}_{r_L}} \ar[rr]^-{r_L^!f_{a+b,c}} & & \mathbb H(\mathcal E_{a,b,c},r_L^!p_{a+b,c}^!\widehat{\mathcal K}_n)
     \ar[d]^{\operatorname{Tr}_{r_L}} \\
\mathbb H(\mathcal E^A_{a+b,c},q_{a+b,c}^*(\widehat{\mathcal K}_{a+b}\boxtimes\widehat{\mathcal K}_c))
\ar[rr]^{\quad\quad f_{a+b,c} } & & \mathbb H(\mathcal E^A_{a+b,c},p_{a+b,c}^!\widehat{\mathcal K}_n).
}
\end{equation}
By the commutative diagram \eqref{equ E}, we have 
\begin{equation}\label{equ E2}
f_{a+b,c}\bigl(\operatorname{Tr}_{r_L}(\theta(s_L^*\alpha))\bigr)
=
\operatorname{Tr}_{r_L}\left(r_L^!f_{a+b,c}(\theta(s_L^*\alpha)) \right).
\end{equation}
To ease the notation, denote 
\[
\beta=r_L^!f_{a+b,c}\theta(s_L^*\alpha).
\]
Expanding it using the definition of $\alpha$, we have 
\begin{align}\label{equ on beta}
\beta&=
\left(
r_L^!f_{a+b,c}
\circ\theta\circ s_L^*(f_{a,b}\boxtimes1)
\right)
\bigl(q_3^*(x\boxtimes y\boxtimes z)\bigr) \\ \nonumber 
&=f_L\bigl(q_3^*(x\boxtimes y\boxtimes z)\bigr).
\end{align}
Note also the  commutative diagram
\begin{align}\label{equ F}
\xymatrix{
\dR(p_{a+b,c})_*\dR(r_L)_*r_L^!p_{a+b,c}^!
\widehat{\mathcal K}_n \ar[d]_{\cong} \ar[rr]^-{\operatorname{Tr}_{r_L}} & & \dR(p_{a+b,c})_*p_{a+b,c}^!\widehat{\mathcal K}_n \ar[d]^{\operatorname{Tr}_{p_{a+b,c}}} \\
\dR(p_3)_*p_3^!\widehat{\mathcal K}_n \ar[rr]^{\operatorname{Tr}_{p_3}} &  & \widehat{\mathcal K}_n,
}
\end{align}
where the left vertical isomorphism uses \eqref{equ on ppp}.
To sum up, we obtain 
\begin{align*}
(x*y)*z
&=
\operatorname{Tr}_{p_{a+b,c}}
\left(
f_{a+b,c}\bigl(
q_{a+b,c}^*((x*y)\boxtimes z)
\bigr)
\right)
\\
&\overset{\eqref{equ D}}=
\operatorname{Tr}_{p_{a+b,c}}
\left(
f_{a+b,c}\bigl(\operatorname{Tr}_{r_L}(\theta(s_L^*\alpha))\bigr)
\right)
\\
&\overset{\eqref{equ E2}}=
\operatorname{Tr}_{p_{a+b,c}}
\left(\operatorname{Tr}_{r_L}(\beta)\right)
\\
&\overset{\eqref{equ F}}=
\operatorname{Tr}_{p_3}(\beta)
\\
&\overset{\eqref{equ on beta}}=
\operatorname{Tr}_{p_3}
\left(
f_L\bigl(q_3^*(x\boxtimes y\boxtimes z)\bigr)
\right).
\end{align*}
Similarly, we can deduce 
\[
x*(y*z)
=
\operatorname{Tr}_{p_3}
\left(
f_R\bigl(q_3^*(x\boxtimes y\boxtimes z)\bigr)
\right).
\]
Since \(f_L=f_R\), we obtain
\[
(x*y)*z=
x*(y*z).
\]
Taking \(a=0\) or \(b=0\) makes the correspondence the identity, so \(1\in H_0=\mathbb C\) is the unit. The Hall product 
preserves total parity, so it is an even morphism. 
\end{proof}

\subsection{Sheafification of Hall products}

Next we show the above Hall products can be lifted to the \(\mathbb Z/2\)-graded sheaves \eqref{equ on state sheaves} 
on the symmetric product $S_n:=\Sym^n(\C^4)$.  
For $a,b\geqslant 0$, we consider the addition of
zero-cycles: 
\begin{equation}\label{equ on add map on Sn}\sigma=\sigma_{a,b}:S_a \times S_b\to S_{a+b}. \end{equation}
Define \textit{convolution product} for sheaves on $S_a$ and $S_b$ by 
\begin{equation}\label{conv prod}
 \mathcal F\odot\mathcal G
    =(\sigma_{a,b})_*(\mathcal F\boxtimes\mathcal G).
\end{equation}
As $\sigma_{a,b}$ is a finite morphism, its pushforward preserves coherent property of sheaves.

The product  $\odot$ is associative, and symmetric by combining
exchange of the factors with Koszul sign rule: 
\[
u\boxtimes v\mapsto
(-1)^{|u||v|}v\boxtimes u.
\]

\begin{Proposition}\label{prop on hall product sheaf}
There is a sheaf theoretic Hall product:
\begin{equation}\label{eq:Hall-sheaf}
\mu_{a,b}:\sA_a\odot\sA_b\rightarrow\sA_{a+b}.
\end{equation}
It is an even \(\mathcal O_{S_{a+b}}\)-linear morphism,
which makes $\sA=\oplus_{n\geqslant 0} \sA_n$ a unital and associative algebra object\,\footnote{An algebra object is an object equipped with a multiplication and a unit, where the category specifies what it means to tensor two objects together.} for the convolution $\odot$.
\end{Proposition}
\begin{proof}
In Definition \ref{def:Hall-product}, Hall product is 
\[
m_{a,b}=*:\mathsf H_a\otimes_{\mathbb C}\mathsf H_b
\rightarrow\mathsf H_n, \,\,\,\text{if}\,\,\,  n=a+b,
\]
where $\mathsf H_n=\Gamma(S_n,\mathscr A_n)$.
As $S_n$ is affine, it remains to prove that $m_{a,b}$ is linear over \(\mathcal O(S_{n})\).

We decorate \(\mathsf H_a\otimes_{\mathbb C}\mathsf H_b\) with  \(\mathcal O(S_{n})\)-module structure by the pullback 
\begin{equation}\label{equ on pb OSn}
\sigma^{*}:\mathcal O(S_{n})\rightarrow \mathcal O(S_{a})\otimes_{\mathbb C}\mathcal O(S_{b}).
\end{equation}
Then it is enough to verify for any $f\in \mathcal O(S_{n})$, we have
\begin{equation}\label{equ on mab}
m_{a,b}\bigl((\sigma^{*}f)\,x\bigr)
=f\,m_{a,b}(x). \end{equation}
For a multi-index $\alpha=(\alpha_0,\alpha_1,\alpha_2,\alpha_3)\in\mathbb Z_{\geqslant 0}^4$, and $\sum_{j=1}^n[x_j]\in S_n$,
we define the power-sum function
\[
\tau_{n,\alpha}\left(\sum_{j=1}^n[x_j]\right)
=
\sum_{j=1}^n
x_{j,0}^{\alpha_0}x_{j,1}^{\alpha_1}
x_{j,2}^{\alpha_2}x_{j,3}^{\alpha_3}\in \oO(S_n),
\]
where $x_j=(x_{j,0},\ldots,x_{j,3})\in \C^4$. 
One can check it satisfies the equation
\begin{equation}\label{equ on sigmatau}
\sigma^{*}\tau_{n,\alpha}
=\tau_{a,\alpha}\otimes1+1\otimes\tau_{b,\alpha}.
\end{equation}
We have two maps
\[
\mathcal{A}_n
\xleftarrow{\ i_n\ }
\mathcal M_n
\xrightarrow{\ \pi_n\ }
S_n=\operatorname{Sym}^n(\C^4),
\]
where \(i_n\) is the inclusion, and \(\pi_n\) sends a commuting quadruple to its support cycle. 

For a power sum \(\tau_{n,\alpha}\in\mathcal O(S_n)\), we define $T_{n,\alpha}\in\mathcal O(\mathcal{A}_n)$ by  
\[
T_{n,\alpha}(X_0,X_1,X_2,X_3)
=
\operatorname{Tr}
\left(X_0^{\alpha_0}X_1^{\alpha_1}
X_2^{\alpha_2}X_3^{\alpha_3}\right).
\]
It is a lift of $\tau_{n,\alpha}$ in the sense that as functions on $\mathcal M_n$, we have 
\begin{equation}\label{equ on rest T to tau}
i_n^*T_{n,\alpha}=\pi_n^*\tau_{n,\alpha}.
\end{equation}
In fact, by a theorem of Domokos-Vaccarino (\cite[Thm.~1]{Pro}), restriction to diagonal matrices induces an isomorphism
\[
\operatorname{res}\colon
\mathbb C[s_n^{-1}(0)]^{G_n}
\xrightarrow{\cong}
\mathbb C[(\mathbb C^4)^n]^{\mathfrak S_n}.
\]
where $s_n^{-1}(0)$ is given by \eqref{equ on Mn}.
Under this identification, \(\pi_n^*\) is the inverse of \(\operatorname{res}\). 
Define diagonal matrices
\[
X_i=\operatorname{diag}(x_{1,i},\ldots,x_{n,i}),
\quad 0\leqslant i \leqslant3.
\]
Then by definition
\[
\begin{aligned}
\operatorname{res}(i_n^*T_{n,\alpha})(x_1,\ldots,x_n)
&=\operatorname{Tr}
\left(X_0^{\alpha_0}X_1^{\alpha_1}
X_2^{\alpha_2}X_3^{\alpha_3}\right) \\
&=\operatorname{Tr}
\left(
\operatorname{diag}(x_1^\alpha,\ldots,x_n^\alpha)
\right)\\
&=\tau_{n,\alpha}\left(\sum_{j=1}^n[x_j]\right)\\
&=\operatorname{res}(\pi_n^*\tau_{n,\alpha}).
\end{aligned}
\]
As $\operatorname{res}$ is an isomorphism, so \eqref{equ on rest T to tau} is proven. 

On \(\mathcal E^A_{a,b}\), choose a local splitting and write
\[
X_i=
\begin{pmatrix}
A_i&C_i\\
0&B_i
\end{pmatrix}, \,\,\,0\leqslant i \leqslant 3.
\]
It is easy to check 
\[
T_{n,\alpha}(X_i)
=
T_{a,\alpha}(A_i)+T_{b,\alpha}(B_i).
\]
Equivalently, on the correspondence \eqref{equ on attr corr}, we have a polynomial identity in the matrix entries:
\begin{equation}\label{equ on Tnab}
p^*T_{n,\alpha}
=
q^*(T_{a,\alpha}\otimes1+1\otimes T_{b,\alpha}).
\end{equation}
Therefore we have
\[
\begin{aligned}
\operatorname{Tr}_p\!\left(f_{a,b}\bigl(q^*(T_{a,\alpha}\otimes1+1\otimes T_{b,\alpha})(x\boxtimes y)\bigr)\right)
&=\operatorname{Tr}_p\!\left(f_{a,b}\bigl((q^*(T_{a,\alpha}\otimes 1+1\otimes T_{b,\alpha}))\,q^*(x\boxtimes y)\bigr)\right)\\
&=\operatorname{Tr}_p\!\left(f_{a,b}\bigl((p^*T_{n,\alpha})\,q^*(x\boxtimes y)\bigr)\right)\\
&=\operatorname{Tr}_p\!\left((p^*T_{n,\alpha})\,f_{a,b}(q^*(x\boxtimes y))\right)\\
&=T_{n,\alpha}\,\operatorname{Tr}_p\!\left(f_{a,b}(q^*(x\boxtimes y))\right).
\end{aligned}
\]
Here the third equality uses that \(f_{a,b}\) is \(\mathcal O_{\mathcal E^A_{a,b}}\)-linear, and the last 
uses the trace is linear over functions on \(\mathcal{A}_n\).

On the corresponding cohomology, \(T_{n,\alpha}\) acts as \(\tau_{n,\alpha}\) \eqref{equ on rest T to tau}. 
Combining with \eqref{equ on sigmatau} and the definition of Hall product \eqref{hall prod} we have 
\begin{align*}
 m_{a,b}\bigl(\sigma^*\tau_{n,\alpha}(x\boxtimes y)\bigr)&=
m_{a,b}\bigl((\tau_{a,\alpha}x)\otimes y
+x\otimes(\tau_{b,\alpha}y)\bigr) \\
&=\tau_{n,\alpha}\,m_{a,b}(x\otimes y),
\end{align*} 
i.e. \eqref{equ on mab} holds for power-sums. 
Note also that if \eqref{equ on mab} holds for \(f\) and \(g\), then
\[
\begin{aligned}
m_{a,b}\bigl(\sigma^*(fg)v\bigr)
&=m_{a,b}\bigl((\sigma^* f)(\sigma^* g)v\bigr)\\
&=f\,m_{a,b}\bigl((\sigma^* g)v\bigr)\\
&=fg\,m_{a,b}(v).
\end{aligned}
\]
The equality \eqref{equ on mab} is also preserved under sums and scalar multiples. Therefore \eqref{equ on mab} holds for 
all regular functions on \(S_{n}\), because they are polynomials in power-sums \cite[Thm.~1]{Va}.

Finally the equivalence between modules and quasi-coherent sheaves on the affine scheme $S_n$ turns \(m_{a,b}\) into a unique sheaf morphism \eqref{eq:Hall-sheaf}.
\end{proof}
\begin{Remark}
Explicitly, on a principal open subset \(D(f)\subset S_n\), let 
$$(\mathsf H_n)_f:=\Gamma(D(f),\sA_n)=\mathsf H_n\otimes_{\oO(S_n)}\oO(S_n)[f^{-1}]. $$ 
Then we have 
\[
\mu_{a,b}|_{D(f)}:
(\mathsf H_a\otimes_{\mathbb C}\mathsf H_b)_{\sigma^{*}f}
\to(\mathsf H_n)_f,
\quad
\frac{x\otimes y}{(\sigma^{*}f)^k}
\mapsto
\frac{m_{a,b}(x,y)}{f^k}.
\]
It is well-defined precisely by \eqref{equ on mab}.

\end{Remark}

In the rest of this section, we discuss some properties of Hall products. 

\subsection{Invariance under $\mathrm{SL}(W)$}
We first study how Hall algebras depend on the choice of volume form on $W=\C^4$.

\begin{Proposition}\label{prop:SL4}
Let \(W=\mathbb C^4\) with a fixed volume form. The two-periodic complex \(\widehat{\mathcal K}_n\) and the morphism
\[
f_{a,b}:
q^*(\widehat{\mathcal K}_a\boxtimes\widehat{\mathcal K}_b)
\rightarrow p^!\widehat{\mathcal K}_{a+b}
\]
are \( \mathrm{SL}(W)\)-equivariant. Hence the induced action on $\mathsf H$
preserves the Hall product:
\[
g\cdot(x*y)=(g\cdot x)*(g\cdot y).
\]
In particular, volume-preserving linear changes of coordinates give isomorphic Hall products.
\end{Proposition}
\begin{proof} 

Recall the quadratic space
\[E_n=\operatorname{End}(V_n)\otimes\Lambda^2W, 
\]
with pairing
\[
\langle A\otimes\alpha,B\otimes\beta\rangle
=
\operatorname{Tr}(AB)\,\operatorname{vol}(\alpha\wedge\beta).
\]
For \(g\in \mathrm{SL}(W)\), $(\Lambda^2g)(u\wedge v)=gu\wedge gv$, then we have
\[
(\Lambda^2g\,\alpha)\wedge(\Lambda^2g\,\beta)
=\Lambda^4g(\alpha\wedge\beta)
=\alpha\wedge\beta.
\]
Thus \(1\otimes\Lambda^2g\) preserves the pairing. So there is an induced morphism 
\[
\rho_n: \mathrm{SL}(W)\rightarrow \mathrm{SO}(E_n), \quad g\mapsto 1\otimes\Lambda^2g. 
\]
Here the image lies in the special orthogonal group as \( \mathrm{SL}(W)\) is connected.

Moreover, since \(\mathrm{SL}(W)\) is simply connected, \(\rho_n\) admits a unique lift
\[
\widetilde\rho_n:
 \mathrm{SL}(W)\rightarrow\operatorname{Spin}(E_n).
\]
So $\mathrm{SL}(W)$ also preserves the differential of the two-periodic complex $\widehat{\mathcal K}_n$. 


Next we study how $f_{a,b}$ behave under $\mathrm{SL}(W)$-action. The isotropic subspace
\[
L_{a,b}:=\operatorname{Hom}(V_b,V_a)\otimes\Lambda^2W
\subset E_{n}
\]
is preserved by \(\mathrm{SL}(W)\). Hence the subspace annihilated by it
$$\{\psi\in \OO_{\mathfrak p^{\oplus4}}\otimes\Lambda^\bullet F_n^\vee\,:\ell\cdot\psi=0
\text{ for every }\ell\in L_{a,b}\}$$ 
is also preserved. 
By Remark \ref{rmk on Lab}, this subspace is (up to pullback) identified with
\[
(\det M)^{-3}[3ab]\otimes(\hK_a\boxtimes\hK_b),
\quad
M=\operatorname{Hom}(V_a,V_b),
\]
via the map \(\Psi\) \eqref{equ on Psi},
which intertwines actions of Clifford multiplications by $\Cl(E_a\oplus E_b)$. 

Note that the map \(\Psi\) \eqref{equ on Psi} which realizes the above inclusion is obtained by extending scalars from a morphism of finite-dimensional \(\mathbb C\)-vector spaces, since its construction only involves the fixed filtration \(C\subset D\subset F_n^\vee\). The same holds 
for \(g\cdot\Psi\) with any \(g\in\mathrm{SL}(W)\), since the spin representations are independent of the matrix coordinates. Thus it suffices to consider Clifford module homomorphisms between the underlying vector spaces over \(\mathbb C\).

We claim that the space of such homomorphisms is one-dimensional. In fact, for any other such homomorphism \(\Psi'\), the endomorphism  \(T:=\Psi^{-1}\Psi'\) satisfies 
\[
\iota_h T(1)=T(\iota_h1)=0 \,\,\,\text{for any}\,\,\, h\in F_a\oplus F_b.
\]
This implies that \(T(1)=c\,1\) for some constant $c$, therefore $T=c\,\mathrm{id}$. 

For any $g\in \mathrm{SL}(W)$, through the map $\widetilde\rho_n$, it acts on $\Psi$ such that $g\cdot \Psi$ is also a 
homomorphism preserving the above Clifford multiplications. Hence 
$$g\cdot \Psi=\chi(g)\cdot \Psi, $$
for some character $\chi: \mathrm{SL}(W)\rightarrow\mathbb C^*$. 
As \(\mathrm{SL}(W)\) has no nontrivial characters, so $\Psi$ is $\mathrm{SL}(W)$-equivariant. 

The relative dualizing identification
\[
p^!\mathcal O_{\mathcal{A}_{a+b}}
\cong(\det M)^3[-3ab]
\]
is also $\mathrm{SL}(W)$-equivariant. Tensoring with it gives equivariance of \(f_{a,b}\).

Finally, linear combinations of matrices preserving \(V_a\) still preserve \(V_a\). Thus \( \mathrm{SL}(W)\) acts on the Hall correspondence, and both \(q\) and \(p\) are equivariant. Naturality of the trace map makes
\[
\operatorname{Tr}_p:
\dR p_*p^!\widehat{\mathcal K}_{a+b}
\rightarrow\widehat{\mathcal K}_{a+b}
\]
equivariant as well. Every map in the definition of Hall product \eqref{hall prod} is therefore $\mathrm{SL}(W)$-equivariant.
\end{proof}

\subsection{Hall products on disjoint cycles}

Next we discuss how sheaf theoretic Hall products behave under the addition map \eqref{equ on add map on Sn} of disjoint cycles. 
Consider the open subset of pairs of zero-cycles with \textit{disjoint support}: 
$$U_{a,b}\subset S_a\times S_b. $$
By adjunction, the map \eqref{eq:Hall-sheaf} induces
\[
\widetilde\mu_{a,b}\colon
\sA_a\boxtimes\sA_b
\rightarrow
\sigma_{a,b}^{!}\sA_{a+b}.
\]
Since \(\sigma_{a,b}\) is \'{e}tale on \(U_{a,b}\), there is a canonical isomorphism
\[
(\sigma_{a,b}^{!}\sA_{a+b})|_{U_{a,b}}
\cong
(\sigma_{a,b}^{*}\sA_{a+b})|_{U_{a,b}}.
\]
Therefore, restricting $\widetilde\mu_{a,b}$ to \(U_{a,b}\) gives
\begin{equation}\label{eq:disjoint-map}
 \mu_{a,b}^{\disj}:
 (\sA_a\boxtimes\sA_b)|_{U_{a,b}}
 \rightarrow (\sigma_{a,b}^*\sA_{a+b})|_{U_{a,b}}.
\end{equation}
\begin{Theorem}\label{thm:factorization}
The morphism \eqref{eq:disjoint-map} is an isomorphism. They satisfy the following properties: 
\begin{itemize}
\setlength{\parskip}{1ex}
\item For the exchange map \(\tau_{a,b}:U_{a,b}\to U_{b,a}\) of two cycles, define the graded symmetry map 
\[
\beta_{a,b}:
(\sA_a\boxtimes\sA_b)|_{U_{a,b}}
\rightarrow
\tau_{a,b}^{*}((\sA_b\boxtimes\sA_a)|_{U_{b,a}}),  
\]
given by $x\boxtimes y\mapsto(-1)^{|x||y|}y\boxtimes x$ on homogeneous sections. 
Then
\[
\mu_{a,b}^{\mathrm{disj}}
=(\tau_{a,b}^{*}\mu_{b,a}^{\mathrm{disj}})\circ\beta_{a,b}.
\]
Here the targets are canonically identified because \(\sigma_{b,a}\circ\tau_{a,b}=\sigma_{a,b}\).
\item Let \(U_{a,b,c}\subset S_a\times S_b\times S_c\) be the locus of triples with pairwise disjoint supports. On this locus, let
\[
s_{12}(\xi,\eta,\zeta)=(\xi+\eta,\zeta),
\quad
s_{23}(\xi,\eta,\zeta)=(\xi,\eta+\zeta).
\]
These maps take values in \(U_{a+b,c}\) and \(U_{a,b+c}\) respectively. Then
\[
(s_{12}^{*}\mu_{a+b,c}^{\mathrm{disj}})
\circ\bigl(\mu_{a,b}^{\mathrm{disj}}\boxtimes\mathrm{id}_{\sA_c}\bigr)
=
(s_{23}^{*}\mu_{a,b+c}^{\mathrm{disj}})
\circ\bigl(\mathrm{id}_{\sA_a}\boxtimes\mu_{b,c}^{\mathrm{disj}}\bigr).
\]
Both sides are isomorphisms on \(U_{a,b,c}\) from \(\sA_a\boxtimes\sA_b\boxtimes\sA_c\) to \(\sigma_{a,b,c}^{*}\sA_{a+b+c}\), where \(\sigma_{a,b,c}(\xi,\eta,\zeta)=\xi+\eta+\zeta\).
\end{itemize}
\end{Theorem}
\begin{proof}
We only need to prove things locally. And the idea of proof is to compute the composition of $\mu_{a,b}^{\disj}$ with the natural restriction \eqref{equ on barrho}. 
To do that, we need to choose good local coordinates. 
Fix \((\xi,\eta)\in U_{a,b}\) and choose a generic linear function on $W=\C^4$: 
$$\ell=\lambda_0x_0+\lambda_1x_1+\lambda_2x_2+\lambda_3x_3$$  
such that 
\begin{equation}\label{equ on dis supp}
\ell(\,\mathrm{Supp}\,\xi)\cap\ell(\,\mathrm{Supp}\,\eta)=\emptyset.
\end{equation}
We may complete the row \((\lambda_0,\lambda_1,\lambda_2,\lambda_3)\) to an invertible \(4\times4\) matrix $g\in \mathrm{SL}(W)$, with the prescribed first row, i.e.
in the new coordinates \(x_i'=\sum_j g_{ij}x_j\), we have \(x_0'=\ell\).

On a quadruple of matrices $(X_0,\ldots,X_3)$, we define \(X_i'=\sum_j g_{ij}X_j\). In particular,
\[
X_0'=\lambda_0X_0+\lambda_1X_1+\lambda_2X_2+\lambda_3X_3=:\ell(X).
\]
By Proposition \ref{prop:SL4}, we may carry out calculations below using \(X_0'=\ell(X)\) as the distinguished matrix and write it as \(X_0\) for the rest of the proof.

Note that for a zero dimensional sheaf \(F\) on \(\C^4\), 
the matrix \(\ell(X)=\sum_i\lambda_iX_i\) represents the multiplication by \(\ell(x)=\sum_i\lambda_i x_i\) on \(V=\Gamma(\C^4, F)\).
For a support point \(p=(p_0,p_1,p_2,p_3)\), some power of the maximal ideal \(\mathfrak m_p\) acts on the summand \(V_p=F_p\) by zero, because \(V_p\) has finite length. Since
\[
\ell-\ell(p)=\sum_i\lambda_i(x_i-p_i)\in\mathfrak m_p,
\]
the multiplication by \(\ell-\ell(p)\) on \(V_p\) is nilpotent, i.e. $\ell(X)|_{V_p}-\ell(p)\,\mathrm{id}_{V_p}$
is a nilpotent matrix. 
Therefore the only eigenvalue on \(V_p\) is \(\ell(p)\), with multiplicity \(\dim_{\mathbb C}V_p\).
In general, if the support cycle is \(\xi=\sum_p m_p[p]\), we write \(V=\bigoplus_p V_p\), and then 
\[\det(tI-\ell(X))=\prod_{p\in\,\mathrm{Supp}\,\xi}(t-\ell(p))^{m_p}.
\]
Therefore the choice \eqref{equ on dis supp} implies that the two \(X_0\)-blocks have disjoint spectra, i.e. 
\[
\det(tI-X_0)=p_a(t)\,p_b(t).
\]
with $p_a$ and $p_b$ coprime, and
\[
V_{a+b}=\ker p_a(X_0)\oplus\ker p_b(X_0)=V_a\oplus V_b.
\]
With respect to this decomposition, we write
\[
X_0=
\begin{pmatrix}
X_0^{(a)}&0\\
0&X_0^{(b)}
\end{pmatrix},
\quad
X_i=
\begin{pmatrix}
X_i^{(a)}&P_i\\
Q_i&X_i^{(b)}
\end{pmatrix},
\quad i=1,2,3,
\]
where \(P_i\in\operatorname{Hom}(V_b,V_a)\) and \(Q_i\in\operatorname{Hom}(V_a,V_b)\). We denote the space of such matrices by
\begin{equation}\label{equ on Rno}R_n^{\circ}\subset R_n=\End(V_n)^{\oplus4}, \end{equation}
which is an open subset of the closed slice \(P_0=Q_0=0\) on which \(X_0^{(a)}\) and \(X_0^{(b)}\) have disjoint spectra.
It is equivariant under the action of $G_a\times G_b$ and 
\[
[R_n^\circ/(G_a\times G_b)]\rightarrow [R_n/G_n]
\]
is an \'etale local chart. 
We will relate the complex $\hK_n$ \eqref{eq:spinor}
with $\hK_a$ and $\hK_b$ when restricted to this chart. 

Define
\[
D_+(P_i)=X_0^{(a)}P_i-P_iX_0^{(b)},\quad
D_-(Q_i)=X_0^{(b)}Q_i-Q_iX_0^{(a)}.
\]
Both operators are invertible. Indeed, \(D_+(P_i)=0\) implies $\left(X_0^{(a)}\right)^kP_i=P_i\left(X_0^{(b)}\right)^k$ for any $k$. Therefore
\[
0=p_a\left(X_0^{(a)}\right)P_i=P_ip_a\left(X_0^{(b)}\right),
\]
where the first equality uses the Cayley-Hamilton theorem.
Since \(p_a\) and \(p_b\) are coprime, there exists $u, v$ such that \(u p_a+v p_b=1\). Evaluating it at $X_0^{(b)}$ implies  
\(p_a\left(X_0^{(b)}\right)\) is invertible, so $P_i=0$. The same argument applies to \(D_-\).

Let \(d_{123}\) denote exterior differentiation in the entries of \(X_1,X_2,X_3\), with \(X_0\) fixed. Then differential \eqref{eq:spinor} satisfies
\[
\delta=\iota_v+(d_{123}w)\wedge\,, \,\,\, \text{where} \,\,\,
v=([X_0,X_1],[X_0,X_2],[X_0,X_3]), \,\,\,
w=\operatorname{Tr}\bigl(X_1[X_2,X_3]\bigr).
\]
We decompose \(w=w_{\mathrm{diag}}+w_{\mathrm{off}}\), where
\[
w_{\mathrm{diag}}
=\operatorname{Tr}\!\left(X_1^{(a)}[X_2^{(a)},X_3^{(a)}]\right)
+\operatorname{Tr}\!\left(X_1^{(b)}[X_2^{(b)},X_3^{(b)}]\right).
\]
Every monomial of \(w_{\mathrm{off}}\) contains exactly one upper-block factor \(P_i\) and one lower-block factor \(Q_j\). Define 
\[
\theta=\sum_{i=1}^3
\left\langle\partial_{P_i}w_{\mathrm{off}},D_+^{-1}d_{123}P_i\right\rangle,
\quad
\beta=-d_{123}\theta.
\]
Here \(\partial_{P_i}w_{\mathrm{off}}\in \operatorname{Hom}(V_a,V_b)\) is the derivative of \(w_{\mathrm{off}}\) in the matrix variable \(P_i\), and $\langle*,- \rangle$
is given by $\mathrm{Tr}_{V_b}(*\circ -)$. 

A direct calculation implies that 
$$
\iota_v(d_{123}X_i)=[X_0,X_i]=
\begin{pmatrix}
\left[X_0^{(a)},X_i^{(a)}\right] & X_0^{(a)}P_i-P_iX_0^{(b)}\\
X_0^{(b)}Q_i-Q_iX_0^{(a)} & \left[X_0^{(b)},X_i^{(b)}\right]
\end{pmatrix}.
$$
Therefore 
$$\iota_v(d_{123}P_i)=D_+(P_i), $$ 
and
\[
\iota_v\theta
=\sum_i\left\langle\partial_{P_i}w_{\mathrm{off}},P_i\right\rangle
=w_{\mathrm{off}},
\]
where the first equality uses that 1-form in $\theta$ comes only from $d_{123}P_i$, and the second equality uses homogeneity of degree one of $w_{\mathrm{off}}$ in variables \((P_1,P_2,P_3)\). 

Conjugation by \(e^{tX_0}\) preserves \(\theta\), so \(\mathcal L_v\theta=0\). 
Cartan's formula  
implies \(\iota_v\beta=d_{123}w_{\mathrm{off}}\). Hence we may write 
\begin{equation}\label{decompose delta}
\delta=e^{-\beta\wedge}\delta_0e^{\beta\wedge}, \quad
\delta_0=\delta_a+\delta_b+\iota_{D_+P}+\iota_{D_-Q}, 
\end{equation} 
where \(\delta_a+\delta_b\) is the graded tensor-product differential of the diagonal complexes and 
$$D_+P=(D_+(P_i))_{i=1}^3, \quad D_-Q=(D_-(Q_i))_{i=1}^3. $$
Let \(R_0\) be the coordinate ring of the diagonal \(X_i^{(a)}\) and $X_i^{(b)}$. The ring obtained by adjoining the off-diagonal coordinates is
\[
R=R_0\big[p_{i,rs},q_{i,sr} : 1\leqslant i\leqslant 3,\ 1\leqslant r\leqslant a,\ 1\leqslant s\leqslant b \big],
\]
where \(p_{i,rs}=(P_i)_{rs}\) and \(q_{i,sr}=(Q_i)_{sr}\) are matrices elements.

Let \(E_{6ab}\) be the free \(R\)-module with basis the one-forms \(d_{123}p_{i,rs}\) and \(d_{123}q_{i,sr}\) and form the Koszul complex
\[
K^\bullet
=
\left(
\bigwedge\nolimits_R^{6ab}E_{6ab}
\xrightarrow{d_K}\cdots
\xrightarrow{d_K}\bigwedge\nolimits_R^2 E_{6ab}
\xrightarrow{d_K}E_{6ab}
\xrightarrow{d_K}R
\right). \]
Here the last arrow \(E_{6ab}\to R\) is given by
\begin{equation}\label{equ on dK}
d_K(d_{123}p_{i,rs})=(D_+(P_i))_{rs}, \quad d_K(d_{123}q_{i,sr})=(D_-(Q_i))_{sr}\,.
\end{equation}
Other arrows are determined by \(R\)-linearity and the graded Leibniz rule. 
As $D_+, D_-$ are invertible, this Koszul complex therefore resolves the structure sheaf of the block-diagonal locus inside \eqref{equ on Rno}: 
$$ R_{a,b}^{\circ}:=\{P_i=Q_i=0 : i=1,2,3\}\xhookrightarrow{i_Z}  R_n^{\circ}. $$
Here $R_{a,b}^{\circ}$ is an open subset of $R_a\times R_b$ where two \(X_0\)-blocks have disjoint spectra.

We have a well-defined $(G_a\times G_b)$-equivariant chain map between two-periodic complexes  
\begin{equation}\label{equ on rho}\rho: \hK_n|_{R_n^{\circ}}\to i_{R_{a,b}^{\circ}*}\left((\hK_a\boxtimes \hK_b)|_{R_{a,b}^{\circ}}\right), \quad \alpha\mapsto i_{R_{a,b}^{\circ}}^*\alpha. 
\end{equation}
Here we note that $i_{R_{a,b}^{\circ}}^*\beta=0$ as every term of \(\theta\) contains an entry of \(D_+^{-1}(d_{123}P_i)\). 
Combining \eqref{decompose delta} with the above Koszul resolution, we know $\rho$ is a quasi-isomorphism. 

On \(R_n^\circ\), it is enough to consider the following locus that preserves the flag $V_a\subset V_{a+b}$:
\[
R_{a,b,n}^\circ=\{Q_1=Q_2=Q_3=0\}\subset R_n^\circ.
\]
Denote its inclusion by \(p: R_{a,b,n}^\circ\to R_n^\circ\), and \(q: R_{a,b,n}^\circ\to R_{a,b}^{\circ}\) to be the projection to the two diagonal blocks.

Let \(\nu_Q\) be the top wedge of differentials of all entries of \(Q_1,Q_2,Q_3\). Then the map \eqref{equ on Psi} in this locus is given by
\[
\nu_Q\otimes\alpha \mapsto \nu_Q\wedge\alpha,
\]
where \(\alpha\) is pulled back from the diagonal complex along \(q\). 

Since \(w_{\mathrm{off}}\) is bilinear in \(P=(P_i)\) and \(Q=(Q_i)\), the coefficients of
\[
\theta=\sum_{i=1}^3
\left\langle\partial_{P_i}w_{\mathrm{off}},D_+^{-1}(d_{123}P_i)\right\rangle
\]
belong to the ideal of \(R_{a,b,n}^\circ\), i.e. we may write \(\theta=\sum_{\lambda=1}^m q_\lambda\eta_\lambda\) for one-forms \(\eta_\lambda\) such that 
$q_\lambda|_{R_{a,b,n}^\circ}=0$. Therefore  
\[
\left.\beta\right|_{R_{a,b,n}^\circ}
=-\left.d_{123}\theta\right|_{R_{a,b,n}^\circ}
=-\sum_{\lambda=1}^m d_{123}q_\lambda\wedge\left.\eta_\lambda\right|_{R_{a,b,n}^\circ}.
\]
As \(d_{123}q_\lambda\wedge\nu_Q=0\) for every \(\lambda\), it follows that
\[
\left.\beta\right|_{R_{a,b,n}^\circ}\wedge\nu_Q=0, \,\,\text{and hence}
\,\,\, e^{\left.\beta\right|_{R_{a,b,n}^\circ}}\wedge(\nu_Q\wedge\alpha)
=\nu_Q\wedge\alpha.
\]
Thus the chain isomorphism 
$$T=e^{\beta\wedge}: (\hK_n,\delta)\to (\hK_n,\delta_0)$$ 
from the complex with differential \(\delta\) to the one with differential \(\delta_0\) fixes the image of the inclusion \eqref{equ on Psi}. After tensoring with the relative dualizing complex, the corresponding inclusions $f_{a,b;\delta}, f_{a,b;\delta_0}$ in \eqref{fab} satisfy
$$p^!T\circ f_{a,b;\delta}=f_{a,b;\delta_0}. $$
Naturality of the trace map gives
\[
T\circ\operatorname{Tr}_{p,\delta}\circ \dR p_*f_{a,b;\delta}
=
\operatorname{Tr}_{p,\delta_0}\circ \dR p_*f_{a,b;\delta_0}.
\]
Hence the Hall product \eqref{hall prod} on this chart may be computed using \(\delta_0\) and the same top-exterior-power inclusion, 
which we use in the remainder of the proof.

We list the entries of $P_1,P_2,P_3$ by \(x=(x_1,\ldots,x_{3ab})^t\) and entries of \(Q_1,Q_2,Q_3\) by \(y=(y_1,\ldots,y_{3ab})^t\). 
The structure sheaf
of $R_{a,b,n}^\circ$ has the Koszul resolution 
$$K(y)=\left(
\bigwedge\nolimits_R^{3ab}E_{3ab}
\xrightarrow{d_{K(y)}}\cdots
\xrightarrow{d_{K(y)}}\bigwedge\nolimits_R^2 E_{3ab}
\xrightarrow{d_{K(y)}}E_{3ab}
\xrightarrow{d_{K(y)}}R
\right), $$ 
where $E_{3ab}$ is the free $R$-module with ordered basis $e_1,\ldots, e_{3ab}$ and the differential is given by 
\[d_{K(y)}(e_i)=y_i,\]
with other arrows determined by \(R\)-linearity and the graded Leibniz rule. 

Let \(E'_{3ab}\) be the free \(R\)-module with ordered basis \(\epsilon_1,\ldots,\epsilon_{3ab}\) with \(\epsilon_i=d_{123}y_i\). 
We define Koszul complex 
$$K(D_-y)=\left(
\bigwedge\nolimits_R^{3ab}E'_{3ab}
\xrightarrow{d_{K(D_-y)}}\cdots
\xrightarrow{d_{K(D_-y)}}\bigwedge\nolimits_R^2 E'_{3ab}
\xrightarrow{d_{K(D_-y)}}E'_{3ab}
\xrightarrow{d_{K(D_-y)}}R
\right), $$
where the differential is exactly the same as the second equality of \eqref{equ on dK}, i.e.
\begin{equation}\label{equ on dy=z}
d_{K(D_-y)}(\epsilon_i)=z_i=\left(D_-^{\oplus 3}y\right)_i, 
\end{equation}
with other arrows determined by \(R\)-linearity and the graded Leibniz rule. 

By replacing $y$ by $x$ and $D_-$ by $D_+$, we also define Koszul complex
$\left(K(D_+x),d_{K(D_+x)}\right)$.
By \eqref{decompose delta}, we have an isomorphism of complexes  
\[
p^!(\widehat{\mathcal K}_{a+b}|_{R_n^{\circ}})
\cong q^*((\widehat{\mathcal K}_a\boxtimes\widehat{\mathcal K}_b)|_{R_{a,b}^{\circ}})\otimes p^*K(D_+x)\otimes p^!K(D_-y),
\]
where the LHS is with differential $\delta_0$. Under this,  the inclusion 
\[
f_{a,b}\colon q^*(\widehat{\mathcal K}_a\boxtimes\widehat{\mathcal K}_b)|_{R_{a,b}^{\circ}}
\rightarrow p^!\widehat{\mathcal K}_{a+b}|_{R_n^{\circ}}
\]
is of the form 
\begin{equation}\label{equ on fabK}
q^*((\widehat{\mathcal K}_a\boxtimes\widehat{\mathcal K}_b)|_{R_{a,b}^{\circ}})\otimes_{\oO_{R_{a,b,n}^\circ}} \oO_{R_{a,b,n}^\circ}\otimes_{\oO_{R_{a,b,n}^\circ}} \oO_{R_{a,b,n}^\circ} \xrightarrow{\mathrm{id}\,\otimes\,u_+\,\otimes\,f}\
q^*((\widehat{\mathcal K}_a\boxtimes\widehat{\mathcal K}_b)|_{R_{a,b}^{\circ}})\otimes p^*K(D_+x)\otimes p^!K(D_-y),
\end{equation}
where $u_+(1)=1$ and 
\[f_{}(1)=(\nu_Q\bmod I_{R_{a,b,n}^\circ})\otimes(e_1\wedge\cdots\wedge e_{3ab})^\vee,
\quad I_{R_{a,b,n}^\circ}=(y_1,\ldots,y_{3ab}).
\]
Its adjoint is represented by a chain map  
\begin{equation}\label{equ on f}f: K(y)\to K(D_-y), \,\,\, \text{such that}\,\,\,
f(e_1\wedge\cdots\wedge e_{3ab})=dy_1\wedge\cdots\wedge dy_{3ab}, \end{equation}
where we use the free resolution $K(y)\simeq \oO_{R_{a,b,n}^\circ}$. Next we compute $f$.

We first construct a chain map
\[
g\colon K(y)\rightarrow K(D_-y),
\]
such that in degree $0$, $g_0=\mathrm{id}_R$. In degree \(-1\), we define
\[
g_{-1}\colon E_{3ab}\rightarrow E_{3ab}', \quad u\mapsto Bu,
\]
where $B:=A^{-t}:=(A^{-1})^t$ and $A:=D_-^{\oplus 3}$.
The chain map condition in degree \(-1\) holds because
\[
\begin{aligned}
d_{K(D_-y)}(Bu)=z^tBu=y^tA^tBu=y^tu=d_{K(y)}u.
\end{aligned}
\]
where the second equality uses \eqref{equ on dy=z}. In other degrees, we extend \(B\) multiplicatively by defining
\[
\begin{aligned}
g_{-k}\colon\bigwedge^kE_{3ab}\rightarrow\bigwedge^kE_{3ab}', \quad u_1\wedge\cdots\wedge u_k \mapsto Bu_1\wedge\cdots\wedge Bu_k,\,\, \text{i.e.}
\end{aligned}
\]
\[
g_{-k}=\Lambda^k(A^{-t}).
\]
It is easy to check that this is a chain map.
On the top exterior power, the map acts by \(\det(A)^{-1}\). The normalization in \eqref{equ on f} requires $f$ in the top exterior power to be identity, 
which is satisfied by $\det(A)\,g$. Therefore by Lemma \ref{lem on homotopy class} and the fact that Hall product only depends on $f$ in the derived category, so we may choose 
$$f=\det(A)\,g.$$
It remains to compare presentations of the line bundle \(\omega_p\) using two local generators. In the above presentation using Koszul complexes, we use generator 
\[
\lambda_y:=\omega_y^\vee=\bigl([y_1]\wedge\cdots\wedge[y_{3ab}]\bigr)^\vee.
\]
Recall in the Hall product, we use maps 
\[
R_{a,b,n}^\circ \xrightarrow{k } \operatorname{Hom}(V_a,V_b)\times R_n^\circ \xrightarrow{\pi }R_n^\circ,
\quad
k(X_\bullet)=(0,X_\bullet),\quad \pi(S,X_\bullet)=X_\bullet,
\]
where $\mathrm{Im}(k)$ is given by the vanishing of sections $F_i$ \eqref{equ on sect on hom bdl}. We consider the graph chart:
$$U_S=\{(u,Su):u\in V_a\}, $$
and identify \(U_S\cong V_a\) by projection and \(V_n/U_S\cong V_b\) by \([(u,v)]\mapsto v-Su\). Under this, we may write
\[
F_i=
\begin{pmatrix}-S&I_b\end{pmatrix}
X_i
\begin{pmatrix}I_a\\ S\end{pmatrix}
\in\operatorname{Hom}(V_a,V_b), \quad 0\leqslant i\leqslant 3,
\]
i.e. more explicitly
\[
F_0=D_-(S),\quad
F_i=Q_i+X_i^{(b)}S-SX_i^{(a)}-SP_iS,\quad 1\leqslant i\leqslant 3.
\]
Then the generator of \(\omega_p\) used in Hall product is 
$$\lambda_{\mathrm{Hall}}:=\omega_F^\vee\otimes \omega_{S}, \,\,\,
\text{where}\,\,\, \omega_F=
\bigwedge_{i=0}^{3}\bigl([F_{i 1}]\wedge\cdots\wedge[F_{i ab}]\bigr),  \,\, \omega_{S}=\bigwedge_i[s_i]. $$
Here $F_{i j}$'s generate ideal of the map $k$ and $[F_{i j}]$'s are residue classes in conormal bundle of $k$, $s_i$'s are coordinates of 
$S\in \operatorname{Hom}(V_a,V_b)$. 
The change of variable is computed by 
\[
\frac{\partial(F_0,F_1,F_2,F_3)}
     {\partial(S,Q_1,Q_2,Q_3)}
=\begin{pmatrix}
D_-&0&0&0\\
*&I&0&0\\
*&0&I&0\\
*&0&0&I
\end{pmatrix},
\]
whose determinant is \(\det(D_-)\). Therefore 
\begin{equation}\label{equ on lambda compare}
\omega_F=\det(D_-)\,\omega_S\wedge\omega_y, \quad  \lambda_{\mathrm{Hall}}=(-1)^{ab}\det(D_-)^{-1}\lambda_y.
\end{equation}
The Koszul complexes give augmentation maps 
\[
\operatorname{aug}_{D_+x}\colon K(D_+x)\rightarrow R/(x), \quad
\operatorname{aug}_{D_-y}\colon K(D_-y)\rightarrow R/(y).
\]
With them, we may write the quasi-isomorphism $\rho$ \eqref{equ on rho} as 
\[
\rho: \widehat{\mathcal K}_n|_{R_n^\circ}
\cong
((\hK_a\boxtimes \hK_b)|_{R_{a,b}^{\circ}})\otimes_{R_0}R\otimes_R K(D_+x)\otimes_R K(D_-y)
\to ((\hK_a\boxtimes \hK_b)|_{R_{a,b}^{\circ}})\otimes_{R_0}R\otimes_R R/(x)\otimes_R R/(y),
\]
\begin{equation}\label{equ on rho by aug}\rho=\id\otimes \operatorname{aug}_{D_+x}\otimes\operatorname{aug}_{D_-y}. \end{equation}
Taking the cohomology and \((G_a\times G_b)\)-invariants of the equivariant quasi-isomorphism \(\rho\), we obtain
\begin{equation}\label{equ on barrho}
\bar\rho_{a,b}\colon \sigma_{a,b}^{*}\sA_{a+b}
\cong \sA_a\boxtimes\sA_b,
\end{equation}
on the chosen neighborhood of \((\xi,\eta)\), where $\sigma_{a,b}$ is the sum map \eqref{equ on add map on Sn}.

For a cocycle \(\alpha\) in the complex \((\widehat{\mathcal K}_a\boxtimes\widehat{\mathcal K}_b)|_{R_{a,b}^\circ}\), by \eqref{equ on fabK}, \eqref{equ on lambda compare} and \eqref{equ on rho by aug}, we obtain  
\begin{align}\label{equ on muab}
(\bar\rho_{a,b}\circ\mu_{a,b}^{\mathrm{disj}})([\alpha])
&=\frac{\lambda_{\mathrm{Hall}}}{\lambda_y}(\bar\rho_{a,b})([\alpha]\otimes 1\otimes f_0(1)) \\ \nonumber 
&=\frac{\lambda_{\mathrm{Hall}}}{\lambda_y}(\bar\rho_{a,b})([\alpha]\otimes 1\otimes \det(D_-)^3) \\ \nonumber
&=\frac{\lambda_{\mathrm{Hall}}}{\lambda_y}\det(D_-)^3[\alpha] \\ \nonumber
&=(-1)^{ab}\det(D_-)^2[\alpha].\end{align}
Here \(\det(D_-)\) depends only on \(X_0^{(a)},X_0^{(b)}\), so it belongs to \(R_0\) and is fixed by both augmentations.

Since \(D_-\) is invertible, the  inverse of $\mu_{a,b}^{\mathrm{disj}}$ is given by $(-1)^{ab}\det(D_-)^{-2}\bar\rho_{a,b}$,
which is an isomorphism on \(U_{a,b}\).
To show the graded symmetry, we exchange the two blocks. The operator in the lower-block for the opposite order is \(D_+\). Under the trace pairing, we have 
\[
\langle D_+P,Q\rangle=-\langle P,D_-Q\rangle,
\]
so $$\det(D_+)^2=\det(D_-)^2. $$ 
Hence the scalar in \eqref{equ on muab} is the same in both orders. Therefore, we obtain that 
\begin{equation}\label{equ on rhoabba}
\bar\rho_{a,b}\circ\mu_{a,b}^{\mathrm{disj}}=(-1)^{ab}\det(D_-)^2,
\quad
(\tau_{a,b}^*\bar\rho_{b,a})\circ
(\tau_{a,b}^*\mu_{b,a}^{\mathrm{disj}})=\tau_{a,b}^*(\bar\rho_{b,a}\circ \mu_{b,a}^{\mathrm{disj}})=(-1)^{ab}\det(D_-)^2.
\end{equation}
The map $\rho_{a,b}$ is the restriction to the diagonal. Exchanging the diagonal factors sends a homogeneous tensor by 
$$u\boxtimes v \mapsto (-1)^{|u||v|}v\boxtimes u, $$ 
which is precisely the map given by \(\beta_{a,b}\). Hence we get 
\begin{equation}\label{equ on tauabba}\tau_{a,b}^*\bar\rho_{b,a}=\beta_{a,b}\circ\bar\rho_{a,b}. \end{equation}
Combining \eqref{equ on rhoabba}, \eqref{equ on tauabba} and using $\bar\rho_{a,b}$ is an isomorphism, we obtain
$$
\mu_{a,b}^{\mathrm{disj}}
=(\tau_{a,b}^*\mu_{b,a}^{\mathrm{disj}})\circ\beta_{a,b}. $$
Finally, we fix an element \((\xi,\eta,\zeta)\in U_{a,b,c}\) and choose an \(\ell\) which separates the three supports. In the summands \(V_a,V_b,V_c\), multiplying the first two factors first selects \(V_a\subset V_a\oplus V_b\), while multiplying the last two first selects \(V_a\subset V_n\) and then selects \(V_b\) in the quotient by \(V_a\). The inverse image of this \(V_b\) is \(V_a\oplus V_b\). Hence we arrive at the same flag: 
\[
V_a\subset V_a\oplus V_b\subset V_a\oplus V_b\oplus V_c=V_n, 
\]
in both ways. 
The associativity of the Hall product and trace map on the two-step flag correspondence then restricts to this ordered flag. With \(s_{12}(\xi,\eta,\zeta)=(\xi+\eta,\zeta)\) and \(s_{23}(\xi,\eta,\zeta)=(\xi,\eta+\zeta)\), it gives
\[
\bigl(s_{12}^{*}\mu_{a+b,c}^{\mathrm{disj}}\bigr)
\circ\bigl(\mu_{a,b}^{\mathrm{disj}}\boxtimes\mathrm{id}_{\sA_c}\bigr)
=
\bigl(s_{23}^{*}\mu_{a,b+c}^{\mathrm{disj}}\bigr)
\circ\bigl(\mathrm{id}_{\sA_a}\boxtimes\mu_{b,c}^{\mathrm{disj}}\bigr).
\]
These neighborhoods cover \(U_{a,b,c}\), proving compatibility with iterated addition on the pairwise-disjoint locus.
\end{proof}

\begin{Lemma}\label{lem on homotopy class}
Notations as above, assume 
\[
f\colon K(y)\rightarrow K(D_-y)
\]
is a chain map such that $f$ in degree $-3ab$ satisfies 
\begin{equation}\label{equ on norml}
f_{-3ab}(e_1\wedge\cdots\wedge e_{3ab})
=\epsilon_1\wedge\cdots\wedge\epsilon_{3ab}.
\end{equation}
Then \(f\) is chain homotopic to the chain map given by
\[
f_{-k}=\det(A)\Lambda^k(A^{-t}),
\quad 0\leqslant k\leqslant 3ab.
\]
\end{Lemma}
\begin{proof}
Let $I=I_{R_{a,b,n}^\circ}=(y_1,\ldots,y_m)$. 
Consider the chain map
\[
g\colon K(y)\rightarrow K(D_-y),
\quad
g_{-k}=\Lambda^k(A^{-t}),
\]
so we have
\[
g_0=\mathrm{id}_R,\quad
g_{-m}=\det(A)^{-1}\mathrm{id}.
\]
Since \(f_0\colon R\to R\) is an \(R\)-module homomorphism, it is the multiplication by some \(c\in R\). Thus \(f\) and \(cg\) induce the same morphism on degree-zero cohomology
\[
R/I\xrightarrow{ }R/I.
\]
By the comparison theorem for projective resolutions, there exists a homotopy \(h\) such that
\begin{equation}\label{equ on homot}
f-cg=d_{K(D_-y)}h+hd_{K(y)}.
\end{equation}
Note that all entries of differentials of both Koszul complexes belong to \(I\). Reducing \eqref{equ on homot} modulo \(I\), we  obtain
\[
f_{-k}\equiv cg_{-k}\pmod I
\]
for any $k$.
In particular, taking \(k=3ab\) and using \eqref{equ on norml}, we obtain
\[
1\equiv c\det(A)^{-1}\pmod I.
\]
Consequently,
\[
c\equiv\det(A)\pmod I.
\]
It follows that \(f\) and \(\det(A)g\) induce the same morphism on degree-zero cohomology. Applying the comparison theorem once again
shows that \(f\) and \(\det(A)g\) are chain homotopic.
\end{proof}
\begin{Remark}
The above theorem implies that the sequence of \(\mathbb Z/2\)-graded coherent sheaves \(\{\sA_n\}_{n\geqslant1}\) (which arises from moduli stacks of zero dimensional sheaves on \(\mathbb C^4\)) is factorizable in the sense of Okounkov \cite{Oko} and Kool-Rennemo \cite[Def.~2.5]{KR}. In our setting, the factorization isomorphisms are induced by the globally defined Hall product. This additional compatibility plays an essential role in the construction of the coherent BPS sheaves and the proof of the PBW theorem in \S \ref{sec:BPS}. We refer to \cite[Prop.~3.14]{KR} for a related factorization result for coherent sheaves arising from Hilbert schemes of points on \(\mathbb C^4\).
\end{Remark}

\section{BPS sheaf and PBW type theorem}\label{sec:BPS}
\subsection{The support filtration and BPS sheaf}
For $1\leqslant r\leqslant n$, we define a closed subset of $\Sym^n(\C^4)$:
\[
 Z_{n,\leqslant r}=\{\xi\in \Sym^n(\C^4):\#\Supp(\xi)\leqslant r\}.
\]
Here we set $Z_{n,\leqslant 0}=\emptyset$ if $n>0$.
When $r=1$, it is the small diagonal
$$Z_{n,\leqslant 1}=\Delta_n(X). $$
For a coherent sheaf $\mathcal F$ and a closed
subset $Z$, we write $\cH^0_Z(\mathcal F)$ for the subsheaf of sections
(set-theoretically) supported on $Z$. If the ideal $I$ defines $Z$, then locally
\[
 \cH^0_Z(\mathcal F)=\bigcup_{k\geqslant 1}\{s\in\mathcal F:I^ks=0\}.
\]
This union stabilizes locally because $\mathcal F$ is coherent, and it is
again coherent by \cite[Tag 07ZM]{Stacks}. 

\begin{Definition}\label{def:support}\label{def:BPS}
The \textit{support filtration} of $\sA_n$ \eqref{equ on state sheaves} is
\begin{equation}\label{eq:support-filtration}
 P_r\sA_n:=\cH^0_{Z_{n,\leqslant r}}(\sA^0_n)\oplus \cH^0_{Z_{n,\leqslant r}}(\sA^1_n).
\end{equation}
Here we set $P_{-1}\sA_n=0$ for any $n$, $P_0\sA_n=0$ if $n>0$,
$P_r\sA_n=\sA_n$ when $r\geqslant n$.  

For $n>0$, the \textit{coherent BPS sheaf} and its coherent cohomology are
\begin{equation}\label{eq:BPS-definition}
 \BPS_n:=P_1\sA_n, \quad
 \mathfrak g_n:=\Gamma(\Sym^n(\C^4),\BPS_n).
\end{equation}
\end{Definition}
We let $\BPS=\bigoplus_{n>0}\BPS_n$. 

\begin{Example}\label{rem:BGm}
In length one, we have 
\[
 \BPS_1=\sA_1=\OO_{\C^4}\otimes\Lambda^{\mathrm{odd}}\C^3\oplus \OO_{\C^4}\otimes\Lambda^{\mathrm{even}}\C^3.
\]
\end{Example}

\subsection{The graded Lie bracket}
For homogeneous sections,
we define the \textit{graded Hall commutator}:
\begin{equation}\label{equ on hall comm}
 [a,b]_* =a*b-(-1)^{|a||b|}b*a.
\end{equation}
As a morphism of sheaves, the second term includes exchange of the two
factors of the addition map.

\begin{Lemma}\label{lem:filtered}
For any $r,s\geqslant 1$, we have 
\[
 P_r\sA*P_s\sA\subseteq P_{r+s}\sA,\quad
 [P_r\sA,P_s\sA]_*\subseteq P_{r+s-1}\sA.
\]
In particular, $\BPS$ is closed under the graded Hall commutator.  
\end{Lemma}
\begin{proof}
Fix lengths \(a,b\geqslant 1\) and let \(n=a+b\), and consider the addition map \eqref{equ on add map on Sn}.
Addition of a cycle with at most $r$ support points and one with at most $s$ support points has at most
$r+ s$ support points. This proves
\[
P_r\mathcal \sA_a*P_s\mathcal \sA_b\subseteq P_{r+s}\mathcal \sA_n.
\]
Next we show that the graded commutator vanishes on $S_n\setminus Z_{n,\leqslant r+s-1}$.
Fix a cycle \(\zeta\) in this open subset and consider an ordered decomposition \(\zeta=\xi+\eta\) of lengths \(a,b\). 
Since $P_r\mathcal A_a\boxtimes P_s\mathcal A_b$ is supported on $Z_{a,\leqslant r}\times Z_{b,\leqslant s}$, it suffices to consider decompositions \(\zeta=\xi+\eta\) for which \(\xi\) has at most \(r\) support points and \(\eta\) has at most \(s\), i.e. 
\[
\#\,\mathrm{Supp}(\xi)\leqslant r,\quad
\#\,\mathrm{Supp}(\eta)\leqslant s.
\]
Since the number of support points of \(\zeta\) is at least \(r+s\), we obtain
\[
r+s
\leqslant  \#\,\mathrm{Supp}(\zeta)
=\#\bigl(\mathrm{Supp}(\xi)\cup\,\mathrm{Supp}(\eta)\bigr)
\leqslant \#\,\mathrm{Supp}(\xi)+\#\,\mathrm{Supp}(\eta)
\leqslant r+s.
\]
Therefore all inequalities above are equalities. In particular,
\(\,\mathrm{Supp}(\xi)\cap\,\mathrm{Supp}(\eta)=\emptyset\). Thus every contributing ordered decomposition belongs to \(U_{a,b}\).
By Theorem \ref{thm:factorization}, we have an equality of sheaf morphisms
\[
\mu_{a,b}^{\mathrm{disj}}
=(\tau_{a,b}^{*}\mu_{b,a}^{\mathrm{disj}})\circ\beta_{a,b}.
\]
The right-hand side is exactly the Hall product in other order appearing in the graded commutator. Hence the commutator vanishes on the summand corresponding to \((\xi,\eta)\).

Finally, the graded Jacobi
identity follows from associativity of the Hall product.
\end{proof}

\subsection{Translation and the trace-zero decomposition}
For $n>0$, we define the barycenter by
\[
b_n\colon \operatorname{Sym}^n(\mathbb C^4)\rightarrow \mathbb C^4,
\quad
\sum_{i=1}^n[x_i]\mapsto \frac1n\sum_{i=1}^n x_i.
\]
where we use vector addition in \(\mathbb C^4\). Denote 
\[ \Sym^n(\C^4)_0=b_n^{-1}(0). \]
Translation gives an isomorphism
\begin{equation}\label{equ on T}
\mathcal{T}: \mathbb C^4\times\operatorname{Sym}^n(\mathbb C^4)_0
\rightarrow \operatorname{Sym}^n(\mathbb C^4),
\quad
\left(x,\sum_j m_j[p_j]\right)
\mapsto \sum_j m_j[p_j+x].
\end{equation}
\begin{Lemma}\label{lem on bycenter}
We have an isomorphism of \(\mathbb Z/2\)-graded coherent sheaves:
\begin{equation}\label{eq:translation}
\mathcal{T}^*\sA_n\cong\OO_{\mathbb C^4}\boxtimes \sA_n|_{\operatorname{Sym}^n(\mathbb C^4)_0}.
\end{equation}
\end{Lemma}
\begin{proof}
For each of the four matrices, we write
\[
x_i=\frac1n\operatorname{Tr}(X_i), \quad \widetilde X_i=X_i-x_i I, \quad 0\leqslant  i \leqslant 3.
\]
Let \(R_n^0=\mathfrak{sl}(V_n)^{\oplus4}\subset R_n=\mathfrak{gl}(V_n)^{\oplus4}\). The above decomposition gives a \(G_n\)-equivariant isomorphism
\[
\C^4\times R_n^0\xrightarrow{\sim}R_n,\quad
(x,\widetilde X_0, \widetilde X_1, \widetilde X_2,\widetilde X_3)\mapsto
(x_i I+\widetilde X_i)_{i=0}^3,
\]
where \(G_n\) acts trivially on \(x\) and by simultaneous conjugation on \(\widetilde X_\bullet\).

This is the matrix version of \(\mathcal{T}\). If a commuting quadruple has support cycle \(\sum_p m_p[p]\), then
\[
\operatorname{Tr}(X_i)=\sum_p m_p p_i.
\]
Recall that the differential $\delta$ on \(\widehat{\mathcal K}_n\) \eqref{eq:spinor}. Since scalar matrices commute with every matrix, we have 
\[
[X_i,X_j]=[\widetilde X_i,\widetilde X_j].
\]
Hence every coefficient of \(\delta\) depends only on \(\widetilde X_\bullet\). The exterior algebra is also constant in the \(x\)-coordinates. Therefore we have an isomorphism of periodic complexes
\[
\widehat{\mathcal K}_n
\cong
\mathcal O_{\C^4}\boxtimes
\bigl(\widehat{\mathcal K}_n|_{R_n^0}\bigr), \quad
\delta=1\otimes\delta|_{R_n^0}.
\]
Since \(G_n\) acts trivially on \(\C^4\), for every \(G_n\)-module \(N\), we have
\[
\bigl(\mathbb C[\C^4]\otimes_{\mathbb C}N\bigr)^{G_n}
=\mathbb C[\C^4]\otimes_{\mathbb C}N^{G_n}.
\]
Let \(\pi_n^0\) be the support-cycle map from the stack of commuting trace-zero quadruples to \(\operatorname{Sym}^n(\mathbb C^4)_0\). Under the translation decompositions, \(\pi_n\) becomes \(\mathrm{id}_X\times\pi_n^0\). 
Then 
\[
\mathcal{T}^*\sA_n^{\bullet}
\cong \mathcal O_{\C^4}\boxtimes (\pi_n^0)_*\,
\mathcal H^{\bullet}\!\left(\widehat{\mathcal K}_n|_{R_n^0}\right).
\]
Taking the direct sum of the two parities proves the claim. 
\end{proof}

\subsection{The PBW theorem}

We work with families of \(\mathbb Z/2\)-graded sheaves \(\mathcal F=(\mathcal F_n)_{n\geqslant 0}\) on \(S_n=\operatorname{Sym}^n(\mathbb C^4)\). The tensor product is the convolution $\odot$ \eqref{conv prod}.
A \textit{graded-commutative algebra object} is such a family equipped with a unit in length zero and associative multiplication maps
\[
m_{a,b}\colon \mathcal F_a\odot\mathcal F_b\rightarrow\mathcal F_{a+b}.
\]
such that 
\[
m_{a,b}(u\odot v)=(-1)^{|u||v|}m_{b,a}(v\odot u),
\]
This applies to the associated graded object \(\operatorname{gr}_P\sA\). Explicitly, if \(u\in P_r\sA_a\) and \(v\in P_s\sA_b\) are homogeneous, then
\[
u*v-(-1)^{|u||v|}v*u\in P_{r+s-1}\sA_{a+b},
\]
by Lemma \ref{lem:filtered}.
Thus in \(P_{r+s}\sA_{a+b}/P_{r+s-1}\sA_{a+b}\) their classes satisfy graded commutativity.

We define the \textit{Hall symmetrization} map: 
for \(r\) homogeneous sections $b_1,\ldots,b_r$ of BPS sheaf,
\begin{equation}\label{equ on hall sym}
\operatorname{sym}(b_1\cdots b_r)
=\frac1{r!}\sum_{\sigma\in\mathfrak S_r}
\epsilon(\sigma;b_1,\ldots,b_r)\,
b_{\sigma(1)}*\cdots*b_{\sigma(r)},
\end{equation}
where $\epsilon(\sigma;b_1,\ldots,b_r)$ is the Koszul sign for reordering from \(b_1,\ldots,b_r\) to \(b_{\sigma(1)},\ldots,b_{\sigma(r)}\).
Explicitly, writing \(|b_i|\in\{0,1\}\) for the parity of \(b_i\), we have
\[
\epsilon(\sigma;b_1,\ldots,b_r)
=
\prod_{\substack{i<j\\ \sigma^{-1}(i)>\sigma^{-1}(j)}}
(-1)^{|b_i||b_j|},
\]
where \(\sigma^{-1}(i)\) is the position of \(b_i\) in the reordered list.

\begin{Theorem}\label{thm:PBW}
For sheaf theoretic Hall algebra $(\sA,*)$ \eqref{eq:Hall-sheaf}, Hall product induces an
isomorphism of graded-commutative algebra objects in the category of \(\mathbb Z/2\)-graded coherent sheaves, preserving length and
filtration degree:
\begin{equation}\label{eq:PBW}
\Phi\colon \Sym_\odot(\BPS)\xrightarrow{\sim}\gr_P\sA.
\end{equation}
Hall symmetrization induces an isomorphism of filtered $\Z/2$-graded sheaves
\begin{equation}\label{eq:symmetrization}
\mathrm{sym}\colon \Sym_\odot(\BPS)\xrightarrow{\sim}\sA.
\end{equation}
Here the symmetric product is 
\[
\operatorname{Sym}_{\odot}(-)
=\bigoplus_{r\geqslant 0}\operatorname{Sym}_{\odot}^{r}(-),
\quad
\operatorname{Sym}_{\odot}^{r}(-)
=\bigl((-)^{\odot r}\bigr)_{\mathfrak S_r}.
\]
\end{Theorem}
\begin{proof}
Since \(P_0\mathcal A_n=0\) if $n>0$, we have
\[
\BPS_n=P_1\sA_n=\operatorname{gr}_P^1\sA_n.
\]
The universal property of symmetric algebra defines a map 
$$\Phi\colon \Sym_\odot(\BPS)\to \gr_P\sA. $$ 
More explicitly, let \(b_i\in\BPS_{n_i}\) ($1\leqslant i\leqslant r$) be homogeneous sections with $n_i>0$ and \(n=n_1+\cdots+n_r\). Then 
\[
\Phi(b_1\cdots b_r)
=b_1*\cdots*b_r\pmod{P_{r-1}\mathcal A_n}
\in\operatorname{gr}_P^r\mathcal A_n.
\]
The product lies in \(P_r\mathcal A_n\) because each \(b_i\) lies in \(P_1\).
It respects the symmetric relation in the source by the second equality in Lemma \ref{lem:filtered}.
Next we show its component $\Phi_{n,r}$ in each length and filtration degree is an isomorphism.

Fix \(1\leqslant r\leqslant n\), and write
\[
N_{n,r}:=\bigl(\operatorname{Sym}_{\odot}^{r}\BPS\bigr)_n,
\quad
P_{n,r}:=P_r\sA_n/P_{r-1}\sA_n.
\]
Let \(j\colon U\hookrightarrow S_n\) be the complement of \(Z_{n,\leqslant r-1}\). Then $j^*\Phi_{n,r}$ is an isomorphism by Lemma \ref{lem:Phi-open}. 

Using Lemma \ref{lem:Hartogs}, we have an isomorphism 
\[
N_{n,r}\xrightarrow{\ \sim\ }j_*j^*N_{n,r}.
\]
By naturality, the composition of the following
\begin{equation}\label{equ on comp NG}
N_{n,r}\xrightarrow{\Phi_{n,r}}P_{n,r}
\rightarrow j_*j^*P_{n,r}
\end{equation}
is equal to the composition
\[
N_{n,r}\xrightarrow{\sim}j_*j^*N_{n,r}
\xrightarrow{\,j_*j^*\Phi_{n,r}\,}j_*j^*P_{n,r}.
\]
Both arrows here are isomorphisms. Thus the composition in \eqref{equ on comp NG} is an isomorphism. Its second arrow is injective by Lemma \ref{lem:saturation} and surjective because the composition is surjective. It follows that \(\Phi_{n,r}\) is an isomorphism. This proves the first isomorphism.

For homogeneous sections of BPS sheaf, the Hall symmetrization map \eqref{equ on hall sym} is defined on symmetric convolution and takes values in \(P_r\sA\). After modulo \(P_{r-1}\sA\), we get exactly the Koszul sign when interchanging the adjacent factors. Thus the associated graded map of $\operatorname{sym}$ satisfies 
\[
\operatorname{gr}(\operatorname{sym})=\Phi.
\]
In length \(n\), both filtrations are finite. One can show that \(\operatorname{sym}\) is an isomorphism of filtered sheaves by inductions. 
\end{proof}
\begin{Remark}
In the cohomological integrality theorem of Davison-Meinhardt \cite[Thm.\,A]{DM}, the BPS sheaf is tensored with \(H^\bullet(B\mathbb C^*)_{\mathrm{vir}}\) before taking the symmetric algebra, which reflects the scalar automorphisms of stable objects. In our setting, the corresponding coherent cohomology satisfies
\[
\dR\Gamma(B\mathbb C^*,\mathcal O_{B\mathbb C^*})\cong\mathbb C.
\]
Thus scalar automorphisms contribute no additional polynomial factor to the coherent PBW theorem.
\end{Remark}
Next we deduce PBW theorem at the level of vector spaces. Let $$\mathfrak g=\bigoplus_{n>0}\mathfrak g_n, \quad \mathsf H=\bigoplus_{n\geqslant0}\mathsf H_n, $$
and equip \(\mathsf H\) with the support filtration
\[
P_r\mathsf H:=\bigoplus_{n\geqslant0}
\Gamma(S_n,P_r\sA_n).
\]
The graded commutator \eqref{equ on hall comm} makes \(\mathfrak g\) a length-graded, $\Z/2$-graded Lie algebra (Lie superalgebra).
\begin{Corollary}\label{cor:global-PBW}
Hall product induces an isomorphism of graded-commutative \(\mathbb Z/2\)-graded algebras, preserving length and filtration degree:
\[
\Phi_{}\colon
\operatorname{Sym}_{\mathbb C}(\mathfrak g)
\xrightarrow{\sim}
\operatorname{gr}_P\mathsf H.
\]
Hall symmetrization induces an isomorphism of  filtered $\Z/2$-graded vector spaces
\[
\mathrm{sym}\colon \Sym_\C\!\left(\mathfrak g\right)
 \xrightarrow{\sim}\HH.
\]
\end{Corollary}
\begin{proof}
The spaces $S_n$ and their products are affine, addition is finite, and
external global sections over $\C$ commute with tensor products and
permutation invariants. Applying global sections to Theorem \ref{thm:PBW} proves the claim. 
\end{proof}
From the $\Z/2$-graded Lie algebra $\mathfrak g$, we may associate its universal enveloping algebra $U(\mathfrak g)$.
\begin{Theorem}\label{cor on Ug}
The natural inclusion \(\mathfrak g\hookrightarrow\mathsf H\) induces an isomorphism of filtered associative superalgebras
\[
\Psi\colon U(\mathfrak g)\xrightarrow{\sim}\mathsf H,
\]
where \(U(\mathfrak g)\) is equipped with the PBW filtration and \(\mathsf H\) is with the support filtration \(P_\bullet\).
\end{Theorem}
\begin{proof}
We may decorate the associative superalgebra $\mathsf H$ with Lie superalgebra structure by \eqref{equ on hall comm}, and the inclusion $\mathfrak g\hookrightarrow\mathsf H$ 
is a Lie superalgebra homomorphism.
By the universal property of  universal enveloping algebra, the inclusion induces an algebra homomorphism
\[
\Psi\colon U(\mathfrak g)\rightarrow\mathsf H, \quad
x_1\cdots x_r\mapsto x_1*\cdots*x_r.
\]
The multiplicativity of the support filtration implies that \(\Psi\) preserves filtrations.

Consider the commutative diagram
$$
\xymatrix{
\operatorname{Sym}_{\mathbb C}(\mathfrak g)  \ar[d]_{\scriptstyle\cong} \ar[r]^-{\sim} & \operatorname{gr}_{}U(\mathfrak g)  \ar[d]^{\scriptstyle\operatorname{gr}\Psi} \\
\operatorname{gr}_P\mathsf H \ar@{=}[r] &  \operatorname{gr}_P\mathsf H.
}
$$
The upper horizontal isomorphism is the PBW theorem for Lie superalgebras (e.g.\,\cite[Thm.\,6.3.3]{Mu}), and the left vertical one is by Corollary \ref{cor:global-PBW}. 
Hence \(\operatorname{gr}\Psi\) is an isomorphism. 
Since $\mathfrak g$ is concentrated in strictly positive degrees,
the PBW filtration on $U(\mathfrak g)$ is finite in each degree,
even though the spaces $\mathfrak g_n$ may be infinite-dimensional.
The support filtration on $\mathsf H$ is also finite in each
degree. Hence, by induction on the filtration degree, $\Psi$ is
an isomorphism.
\end{proof}

\begin{Remark}
The BPS Lie superalgebra $\mathfrak g$ is expected to be some positively graded Lie subalgebra of
$E(5,10)$, one of the 
infinite-dimensional simple linearly compact Lie superalgebras in Kac's classification \cite{Kac}.
\end{Remark}


\subsection{Proof of auxiliary lemmas}

We now prove lemmas used in the proof of Theorem \ref{thm:PBW}.
Let 
$$j\colon U\hookrightarrow S_n $$ 
be the complement of \(Z_{n,\leqslant r-1}\). 

\begin{Lemma}\label{lem:Phi-open}
Notation as above, $j^*\Phi_{n,r}\colon \bigl(\operatorname{Sym}_{\odot}^{r}\BPS\bigr)_n|_U\to (P_r\sA_n/P_{r-1}\sA_n)|_U$ is an isomorphism. 
\end{Lemma}
\begin{proof}
Both sides clearly vanish on cycles with more than \(r\) support points. It remains to work near a cycle
\[
\xi=n_1[x_1]+\cdots+n_r[x_r], \,\,\text{where} \,\,\, x_i\ne x_j \,\,\,\text{if} \,\, i\ne j.
\]
Take the open locus \(U_{\xi}\subset S_{n_1}\times\cdots\times S_{n_r}\) of tuples with pairwise disjoint supports and consider the addition map
\begin{equation}\label{equ on fin sum}
\sigma\colon U_{\xi}\rightarrow S_n,\quad
(\xi_1,\ldots,\xi_r)\mapsto \xi_1+\cdots+\xi_r,
\end{equation}
This gives an \'etale neighborhood of \(\xi\).
By Theorem \ref{thm:factorization}, the pullback of \(\sA_n\) to $U_{\xi}$ is identified with
\[
\left(\sA_{n_1}\boxtimes\cdots\boxtimes\sA_{n_r}\right)\big|_{U_{\xi}},
\]
by the Hall product. 
Since the supports are pairwise disjoint and each \(\xi_i\) is nonempty,
\[
\#\,\mathrm{Supp}(\xi_1+\cdots+\xi_r)
=\sum_{i=1}^r\#\,\mathrm{Supp}(\xi_i)\geqslant r.
\]
Equality holds precisely when each \(\xi_i\) belongs to small diagonal \(\Delta_{n_i}(X)\). Therefore \(P_{r-1}\sA_n\) vanishes on this neighborhood, and \(P_r\sA_n\) becomes
\begin{equation}\label{equ on BPS prod}
\left(\BPS_{n_1}\boxtimes\cdots\boxtimes\BPS_{n_r}\right)\Big|_{U_{\xi}}.
\end{equation}
In fact, taking sections supported on a closed subset commutes with \'etale pullback. For the external product, imposing support on \(\Delta_{n_i}(X)\) in the \(i\)-th factor replaces \(\sA_{n_i}\) by \(\mathcal H^0_{\Delta_{n_i}(X)}(\sA_{n_i})\). Imposing this condition successively in all \(r\) factors gives \eqref{equ on BPS prod}.

The domain \(N_{n,r}\) has the same description on this neighborhood. In fact, denote the addition map by 
\[
\sigma_{m_1,\ldots,m_r}\colon
S_{m_1}\times\cdots\times S_{m_r}
\rightarrow S_n,\,\,\text{where}\,\,m_1+\cdots+m_r=n, 
\]
then by definition
\[
N_{n,r}=
\left(
\bigoplus_{\substack{m_1+\cdots+m_r=n\\m_i>0}}
(\sigma_{m_1,\ldots,m_r})_*
\left(
\BPS_{m_1}\boxtimes\cdots\boxtimes\BPS_{m_r}
\right)
\right)_{\mathfrak S_r}.
\]
Let \((\xi_1,\ldots,\xi_r)\in U_\xi\) and suppose that
\[
\xi_1+\cdots+\xi_r
=\eta_1+\cdots+\eta_r,
\]
where each \(\eta_j\) is a nonzero effective zero-cycle supported at a single point. Since \(\xi_i\) have pairwise disjoint supports, 
\[
r\leqslant\sum_{i=1}^r
\#\,\mathrm{Supp}(\xi_i)
=
\#\,\mathrm{Supp}\left(\sum_{j=1}^r\eta_j\right)
\leqslant r.
\]
Hence, each \(\xi_i\) is supported at a single point, and \(\eta_j\) have pairwise distinct supports. By comparing multiplicities, there exists a unique permutation \(\pi\in\mathfrak S_r\) such that
\[
\eta_j=\xi_{\pi(j)},\quad 1\leqslant j\leqslant r.
\]
Therefore, after pullback to \eqref{equ on fin sum} and by finite base change,  we have 
\begin{align*}&\quad \sigma^*\left(
\bigoplus_{\substack{m_1+\cdots+m_r=n\\m_i>0}}
(\sigma_{m_1,\ldots,m_r})_*
\left(\BPS_{m_1}\boxtimes\cdots\boxtimes\BPS_{m_r}
\right) \right) \\
&\cong \bigoplus_{\pi\in \mathfrak S_r} \left(\BPS_{n_1}\boxtimes\cdots\boxtimes\BPS_{n_r}\right)\Big|_{U_{\xi}}.
\end{align*}
Modulo the symmetry then gives
\begin{equation*}
\sigma^*N_{n,r}\cong \left(\bigoplus_{\pi\in \mathfrak S_r} \left(\BPS_{n_1}\boxtimes\cdots\boxtimes\BPS_{n_r}\right)\Big|_{U_{\xi}}\right)_{\mathfrak S_r} 
\cong \left(\BPS_{n_1}\boxtimes\cdots\boxtimes\BPS_{n_r}\right)\Big|_{U_{\xi}}. \qedhere
\end{equation*}
\end{proof}

\begin{Lemma}\label{lem:Hartogs}
The natural map
\begin{equation}\label{equ on Njj}N_{n,r}\xrightarrow{\ \sim\ } j_*j^*N_{n,r}
\end{equation} is an isomorphism.
\end{Lemma}
\begin{proof}
Before finite pushforward by addition and passing to symmetric tensors, each summand defining \(N_{n,r}\) has the form \eqref{equ on BPS prod}. 
Recall that 
\[
\BPS_{n_i}
=
\mathcal H^0_{\Delta_{n_i}(\mathbb C^4)}(\sA_{n_i}).
\]
Under the translation isomorphism $\mathcal{T}$ \eqref{equ on T}, the small diagonal corresponds to
\[
\mathcal{T}^{-1}(\Delta_{n_i}(\mathbb C^4))
=
\mathbb C^4\times\{n_i[0]\}.
\]
By Lemma \ref{lem on bycenter}, we have 
\[
\BPS_{n_i}\cong\mathcal O_{\C^4}\boxtimes M_{n_i},
\]
where \(M_{n_i}\) is a finite-length module supported at \(n_i[0]\in \Sym^{n_i}(\C^4)_0\). Hence 
as a module over $\oO_{(\C^4)^r}$, we have 
\begin{equation}\label{equ on Tnr}
\BPS_{n_1}\boxtimes\cdots\boxtimes\BPS_{n_r}\cong \mathcal O_{(\C^4)^r}\otimes_{\mathbb C}
   (M_{n_1}\otimes_{\mathbb C}\cdots\otimes_{\mathbb C}M_{n_r}).
\end{equation}
The reduced subscheme of the support of \eqref{equ on Tnr} is 
\[
\Delta_{n_1}(X)\times\cdots\times\Delta_{n_r}(X)
\cong (\C^4)^r.
\]
The sum \(\sum_i n_i[x_i]\) has less than \(r\) support points exactly when \(x_i=x_j\) for some \(i\ne j\). Each such locus has codimension 4 in \((\C^4)^r\). 
By algebraic Hartogs extension theorem \cite[Lem.\,31.5.11,\,Tag\,0E9I]{Stacks}, 
every regular function on the complement of their union extends uniquely across it, since \((\C^4)^r\) is normal and the complement contains every codimension-one point. The same holds for the finite free module \eqref{equ on Tnr}. 

We note that the above extension argument also keeps track of the possible nilpotent actions on the \(M_{n_i}\) since the actions are \(\mathcal O_{(\C^4)^r}\)-linear, and extension of sections is unique. Finally, we note that the finite pushforward commutes with restriction to \(U\) and with the extension map in 
\eqref{equ on Njj}. Since symmetric tensors are direct summands of tensor product over $\C$, we conclude that \eqref{equ on Njj} follows.
\end{proof}

\begin{Lemma}\label{lem:saturation}
$P_{n,r}$ has no nonzero local section supported on
$Z_{n,\leqslant r-1}$. Therefore
$P_{n,r}\into j_*j^*P_{n,r}$.
\end{Lemma}
\begin{proof}
It is enough to work locally, let \(I\) be the ideal of \(Z_{n,\leqslant r-1}\) in $\Sym^n(\C^4)$. Suppose a section of \(P_{n,r}\), represented by \(m\in P_r\sA_n\), is supported on this closed subset. Then \(I^k m\subseteq P_{r-1}\sA_n\) locally for some \(k\). By definition, \(P_{r-1}\sA_n\) is the \(I\)-power torsion subsheaf of \(\sA_n\). Since it is coherent, a single power \(I^\ell\) annihilates it locally. Hence
\[
I^{k+\ell}m=0.
\]
This puts \(m\) itself in \(P_{r-1}\sA_n\), so its class in \(P_{n,r}\) is zero, i.e. $\mathcal H_{Z_{n,\leqslant r-1}}^0(P_{n,r})=0$.

As there is a canonical exact sequence of sheaves
\[
0\rightarrow
\mathcal H_{Z_{n,\leqslant r-1}}^0(P_{n,r})
\rightarrow P_{n,r}
\rightarrow
j_*j^*P_{n,r},
\]
the injectivity of the last map then follows.
\end{proof}

\section{Modules of COHA: Hilbert schemes on $\C^4$}\label{sect on hilbC4 mod}

By analogy with the three-dimensional COHA action on critical cohomology of moduli spaces of framed representations \cite{Fr, S, RSYZ}, we construct some modules of COHA on $\C^4$.


Let \(V_n=\mathbb C^n\). Recall the unframed representation stack and define the cyclically framed representation variety: 
\[
\mathcal A_n=[(\operatorname{End}(V_n)^{\oplus4})/\mathrm{GL}(V_n)],
\quad
A_{n,1}:=\big\{(X_0,X_1,X_2,X_3,v):v\text{ is cyclic}\big\}/\mathrm{GL}(V_n).
\]
It is well-known that \(A_{n,1}\) is smooth and carries a tautological rank-\(n\) bundle \(\mathcal V_n\). We have a forgetful map  
\begin{equation}\label{equ on rhon}\rho_n:A_{n,1}\to\mathcal A_{n}, \quad  (X_0,X_1,X_2,X_3,v)\mapsto (X_0,X_1,X_2,X_3). \end{equation}
The closed locus on which the matrices $X_i$ commute is the Hilbert scheme of $n$-points on $\mathbb C^4$: 
\[
\operatorname{Hilb}^n(\mathbb C^4)\subset A_{n,1}.
\]
Recall the two-periodic complex $\hK_n$ \eqref{eq:spinor}. We define its pullback to \(A_{n,1}\) by 
$$\kK_n^{\mathrm{fr}}:=\rho_n^*\hK_n. $$ 
Its cohomology sheaves are sheaves on \(\operatorname{Hilb}^n(\mathbb C^4)\). 
We take an extra trivial $\C_y^*$-action with character \(y\), and pass to the double cover $\widetilde{\C}_y^*$ of the torus on which \(y^{1/2}\) exists. We define 
\begin{equation}\label{equ on fr insert}
\begin{aligned}
&\mathrm{Taut}_n(y):=\bigoplus_{j=0}^n
 \bigl(\kK_n^{\mathrm{fr}}\otimes\Lambda^j\mathcal V_n^\vee\bigr)
                 [j]\otimes y^{\,j-n/2},\\
&M_n(y):=\mathbb H^{0}(A_{n,1},\mathrm{Taut}_n(y))\oplus \mathbb H^{1}(A_{n,1},\mathrm{Taut}_n(y)).
\end{aligned}
\end{equation}
Here the exterior-power factor has zero differential, the shift \([j]\) is in parity \(j\bmod 2\). We set \(A_{0,1}=\mathrm{pt}\) and \(M_0(y)=\mathbb C\) in even parity. 
$M_n(y)$ is viewed as a $\mathbb{Z}/2$-graded $\widetilde{\C}_y^*$-equivariant vector space. 

Given coherent COHA of \(\mathbb C^4\): \(\mathsf H=\bigoplus_{n\geqslant 0}\mathsf H_n\) \eqref{hall prod}, we will construct a left \(\mathsf H\)-module structure on
\[
M(y)=\bigoplus_{n\geqslant 0}M_n(y),
\]
whose localized equivariant Euler characteristic is Nekrasov's invariant of \(\operatorname{Hilb}^n(\mathbb C^4)\) with mass \(y\) \cite{Nek1, CKM, KR}.

\subsection{The framed attracting correspondence}

Fix \(k,n\geqslant 0\), \(N=k+n\), and a decomposition
\[
V_N=V_k\oplus V_n.
\]
Consider the parabolic subgroup $P$ of $G_N$ preserving $V_k$ and let 
\(\mathfrak p\) be its Lie algebra. We define the cyclic open subset
\[
(\mathfrak p^{\oplus4}\oplus V_N)^{\mathrm{cyc}}:=\left\{(X_\bullet,v)\in \mathfrak p^{\oplus4}\oplus V_N:
\mathbb C\langle X_0,\ldots,X_3\rangle v=V_N
\right\},
\]
and 
\[
Z_{k,n}:=
\left[
\frac{
(\mathfrak p^{\oplus4}\oplus V_N)^{\mathrm{cyc}}
}{P}
\right].
\]
Similarly as \eqref{equ on attr corr}, we consider the correspondence
\[
\mathcal A_k\times A_{n,1}
\xleftarrow{\ q\ }
Z_{k,n}
\xrightarrow{\ p\ }
A_{N,1}.
\]
In local block coordinates,
\[
X_i=
\begin{pmatrix}
A_i&C_i\\0&B_i
\end{pmatrix},
\quad
v=\begin{pmatrix}u\\w\end{pmatrix},
\]
the maps are given by 
\[
q(X_\bullet,v)=(A_\bullet,(B_\bullet,w)),
\quad
p(X_\bullet,v)=(X_\bullet,v).
\]
On \(Z_{k,n}\), there is a universal exact sequence
\begin{equation}\label{equ on unv seq on zkn}
0\rightarrow\mathcal U
\rightarrow p^*\mathcal V_N
\rightarrow\mathcal Q
\rightarrow0,
\end{equation}
where \(\mathcal U\) and \(\mathcal Q\) are pullbacks of tautological bundles of rank $k$ and $n$ respectively. 
As in Lemma \ref{lem on proper smooth}, we have 
\begin{Lemma}\label{lem on pq mod}
The map \(p\) is representable and proper, and  \(q\) is smooth. There is a canonical isomorphism 
\begin{equation}\label{equ on pOAN}
p^!\mathcal O_{A_{N,1}}\cong (\det M)^3[-3kn],\,\,\, \text{where}\,\,\, M=\operatorname{Hom}(\mathcal U,\mathcal Q). 
\end{equation}
\end{Lemma}
\begin{proof}
On representation spaces, $q$ is the projection
\[
(A_\bullet,B_\bullet,C_\bullet,u,w)
\mapsto(A_\bullet,B_\bullet,w).
\]
Its fibers are affine spaces
$\operatorname{Hom}(V_n,V_k)^{\oplus4}\oplus V_k$ before imposing cyclic stability.
The cyclic condition is open, and the projection
$P\rightarrow G_k\times G_n$ is also smooth. Hence \(q\) is smooth.

To show $p$ is proper, we consider the relative Grassmannian
\begin{equation}\label{equ on grpro}
\operatorname{Gr}(k,\mathcal V_N)
\rightarrow A_{N,1}.
\end{equation}
The condition that the universal subbundle is invariant under \(X_i\) is equivalent to the vanishing of the section of
\[
\operatorname{Hom}(\mathcal U,\mathcal Q)\otimes W,
\]
given by the compositions of the following maps 
\[
\mathcal U\rightarrow
\mathcal V_N\xrightarrow{X_i}
\mathcal V_N\rightarrow\mathcal Q.
\]
These are independent linear equations in the matrix coordinates before restriction to the cyclic open set. Hence the closed immersion $Z_{k,n}\to \operatorname{Gr}(k,\mathcal V_N)$ is regular. \(p\) is its composition with the smooth projective map \eqref{equ on grpro}.  

The normal bundle of the above regular immersion is $M\otimes W$
of rank \(4kn\). The relative tangent bundle of \eqref{equ on grpro} is \(M\) of rank \(kn\).
Grothendieck duality therefore gives
\[
\begin{aligned}
p^!\mathcal O\cong
\det(M\otimes W)\otimes(\det M)^{-1}
[kn-4kn]\cong
(\det M)^3[-3kn],
\end{aligned}
\]
where we use \(\det W=1\). 
\end{proof}
As in Proposition \ref{prop:coefficient}, we have 
\begin{Proposition}
On $Z_{k,n}$, there is a canonical map of two-periodic complexes:
\begin{equation}\label{fkn}
f_{k,n}^{\mathrm{fr}}\colon
q^*(\hK_k\boxtimes \kK_n^{\mathrm{fr}})
\rightarrow p^!\kK_N^{\mathrm{fr}}.
\end{equation}
\end{Proposition}
\begin{proof}
Recall the unframed attracting correspondence \eqref{equ on attr corr}
\[
\mathcal E^A_{k,n}
=[\mathfrak p^{\oplus4}/P],
\]
with maps $q_0: \mathcal E^A_{k,n} \to \mathcal{A}_k\times\mathcal{A}_n$ and $p_0: \mathcal E^A_{k,n}\to \mathcal{A}_{k+n}$.
We have a Cartesian diagram
\begin{equation*}
\xymatrix{
Z_{k,n}  \ar[d]_{p} \ar[r]^-{r} & \mathcal E^A_{k,n}  \ar[d]^{p_0} \\
A_{N,1} \ar[r]^{\rho_N} &  \mathcal A_N,
}
\end{equation*}
and moreover
\[
q_0r=(\mathrm{id}\times\rho_n)q.
\]
By Proposition \ref{prop:coefficient}, there is a canonical map
\[
f_{k,n}\colon
q_0^*(\hK_k\boxtimes \hK_n)
\rightarrow p_0^!\hK_N.
\]
Pulling this morphism back along \(r\), we obtain
\[
\begin{aligned}
q^*(\hK_k\boxtimes \kK_n^{\mathrm{fr}})\cong r^*q_0^*(\hK_k\boxtimes \hK_n)
\xrightarrow{r^*f_{k,n}}
r^*p_0^! \hK_N\cong p^!\rho_N^*\hK_N=p^!\kK_N^{\mathrm{fr}}.
\end{aligned}
\]
The composition gives the desired $f_{k,n}^{\mathrm{fr}}$.
\end{proof}

Next we incorporate the tautological insertion.
Dualizing \eqref{equ on unv seq on zkn} gives a canonical injection
\[
\mathcal Q^\vee\hookrightarrow p^*\mathcal V_N^\vee.
\]
Taking exterior powers gives 
\begin{equation}\label{mapQVN}
\Lambda^j\mathcal Q^\vee
\rightarrow
p^*\Lambda^j\mathcal V_N^\vee, \quad 0\leqslant j\leqslant n.
\end{equation}
Here we note that 
\[
\mathcal Q=q_2^*\mathcal V_n,
\]
where \(q_2\colon Z_{k,n}\to A_{n,1}\) denotes the composition of \(q\colon Z_{k,n}\to \mathcal A_k\times A_{n,1}\) with the projection to \(A_{n,1}\). 

The maps \eqref{mapQVN} assemble into a canonical morphism preserving the exterior degree and parity:
\begin{equation}\label{mapLnN}
y^{-k/2}q_2^*\left(\bigoplus_{j=0}^n
\Lambda^j\mathcal V_n^\vee[j]\,y^{j-n/2} \right)
\rightarrow p^*\left(\bigoplus_{j=0}^N
\Lambda^j\mathcal V_N^\vee[j]\,y^{j-N/2} \right).
\end{equation}
Tensoring \eqref{fkn} with \eqref{mapLnN}, we obtain
\begin{equation}
q^*\bigl((\hK_k\,y^{-k/2})
\boxtimes \mathrm{Taut}_n(y)\bigr)\rightarrow
p^!\kK_N^{\mathrm{fr}}\otimes p^*\left(\bigoplus_{j=0}^N
\Lambda^j\mathcal V_N^\vee[j]\,y^{j-N/2} \right)\cong
p^!\left(\kK_N^{\mathrm{fr}}\otimes\left(\bigoplus_{j=0}^N
\Lambda^j\mathcal V_N^\vee[j]\,y^{j-N/2} \right)\right).
\end{equation}
Therefore we obtain: 
\begin{Proposition}
There is a canonical $\widetilde{\C}_y^*$-equivariant (even) map of two-periodic complexes:
\begin{equation}\label{equ on fkn with insert}
\widetilde f_{k,n}\colon
q^*\left(( \hK_k\,y^{-k/2})
\boxtimes \mathrm{Taut}_n(y)\right)
\rightarrow p^!\mathrm{Taut}_N(y).
\end{equation}
\end{Proposition}

\subsection{Definition of COHA action}

Applying \(\dR p_*\) to \eqref{equ on fkn with insert}, taking the trace map 
\[
\operatorname{Tr}_p:\dR p_*p^!\mathrm{Taut}_N(y)
\rightarrow \mathrm{Taut}_N(y),
\]
and taking periodic hypercohomology, we obtain the action. 
More explicitly, for $x\in\mathsf H_k$, $m\in M_n(y)$, we define
\begin{equation}\label{equ on module str}
x\cdot m
:=\operatorname{Tr}_p
\left(
\widetilde f_{k,n}
\bigl(q^*((x\,y^{-k/2})\boxtimes m)\bigr)\right),
\end{equation}
i.e. it is given by the composition
\[
\begin{aligned}
\mathsf H_k\,y^{-k/2}\otimes M_n(y)&\xrightarrow{\boxtimes}
\mathbb H^{\bullet}
\left(Z_{k,n},
q^*(( \hK_k\,y^{-k/2})\boxtimes \mathrm{Taut}_n(y))
\right)\\
&\xrightarrow{\widetilde f_{k,n}}
\mathbb H^{\bullet}(Z_{k,n},p^!\mathrm{Taut}_N(y))\\
&\xrightarrow{\operatorname{Tr}_p}
\mathbb H^{\bullet}(A_{N,1},\mathrm{Taut}_N(y))=M_N(y).
\end{aligned}
\]

\subsection{Associativity of COHA action}

\begin{Theorem}\label{thm on coha ass}
For homogeneous elements
$x_1\in\mathsf H_a,\,\,x_2\in\mathsf H_b,\,\,m\in M_n(y)$, we have 
\begin{equation}\label{equ on coha module ass}
(x_1*x_2)\cdot m
=
x_1\cdot(x_2\cdot m).
\end{equation}
\end{Theorem}
\begin{proof}
The proof is similar to the proof of Theorem \ref{thm on Hall prod}, so we sketch the argument. 
Fix a decomposition
\[
V=V_a\oplus V_b\oplus V_n,
\quad N=a+b+n.
\]
Let \(P_{a,b,n}\) be the parabolic subgroup of block upper-triangular matrices for this decomposition, and define
\[
Z_{a,b,n}=
\left[
\frac{
(\mathfrak p_{a,b,n}^{\oplus4}\oplus V)^{\mathrm{cyc}}
}{P_{a,b,n}}
\right].
\]
It parametrizes cyclic framed representations equipped with invariant flags
\[
0\subset U_a\subset U_{a+b}\subset V,
\]
whose successive quotients have dimensions \(a,b,n\).
There are natural morphisms
\[
\mathcal A_a\times\mathcal A_b\times A_{n,1}
\xleftarrow{\ s\ }
Z_{a,b,n}
\xrightarrow{\ r\ }
A_{N,1},
\]
where \(s\) maps to the successive quotients and \(r\) forgets the flag.
There are canonical isomorphisms
\begin{equation}\label{iso of Zabn}
\begin{aligned}
Z_{a,b,n}
&\cong
(\mathcal E^A_{a,b}\times A_{n,1})
\times_{\mathcal A_{a+b}\times A_{n,1}}
Z_{a+b,n},\\
Z_{a,b,n}
&\cong
(\mathcal A_a\times Z_{b,n})
\times_{\mathcal A_a\times A_{b+n,1}}
Z_{a,b+n},
\end{aligned}
\end{equation}
which correspond to the left- and right-hand sides of \eqref{equ on coha module ass} respectively.
These fiber products are Tor-independent by the smoothness in Lemma \ref{lem on pq mod}. 
The analogues of \eqref{equ fL}, \eqref{equ fR} in this framed case gives the same even morphism
\begin{equation}\label{equ on kakabkn}
s^*(\hK_a\boxtimes\hK_b
\boxtimes \kK_n^{\mathrm{fr}})
\rightarrow r^!\kK_N^{\mathrm{fr}}.
\end{equation}
On the common flag, we have quotient maps
\[
\mathcal V_N
\twoheadrightarrow
\mathcal V_N/\mathcal U_a
\twoheadrightarrow
\mathcal V_N/\mathcal U_{a+b}.
\]
whose dual is 
\[
(\mathcal V_N/\mathcal U_{a+b})^\vee
\hookrightarrow
(\mathcal V_N/\mathcal U_a)^\vee
\hookrightarrow
\mathcal V_N^\vee.
\]
By the functoriality of exterior powers, we have a commutative diagram
\begin{equation*}
\xymatrix{
\Lambda^j(\mathcal V_N/\mathcal U_{a+b})^\vee  \ar[dr]_{} \ar[r]^-{} & \Lambda^j(\mathcal V_N/\mathcal U_a)^\vee  \ar[d]^{} \\
& \Lambda^j\mathcal V_N^\vee.
}
\end{equation*}
The direct inclusion is the insertion morphism for the first parenthesization in \eqref{equ on coha module ass}. The composition through the intermediate exterior power is the one for the second parenthesization.
Hence, both compositions produce the same
\begin{equation}\label{equ on inser}
y^{-(a+b)/2}s_3^*\left(\bigoplus_{j=0}^n
\Lambda^j\mathcal V_n^\vee[j]\,y^{j-n/2} \right)
\rightarrow r^*\left(\bigoplus_{j=0}^{N}\Lambda^j\mathcal V_N^\vee[j]\,y^{j-N/2}\right),
\end{equation}
where \(s_3\) denotes the final framed quotient.

Combining \eqref{equ on kakabkn} and \eqref{equ on inser} gives a morphism  
\begin{equation}\label{equ on shky}
\begin{aligned}
s^*\bigl(
&(\hK_a\,y^{-a/2})
\boxtimes(\hK_b\,y^{-b/2})
\boxtimes \mathrm{Taut}_n(y)
\bigr)\rightarrow r^!\mathrm{Taut}_N(y).
\end{aligned}
\end{equation}
By the isomorphisms \eqref{iso of Zabn}, proper base change and the projection formula, we known both sides of \eqref{equ on coha module ass} are obtained by applying \(\dR r_*\) to \eqref{equ on shky} and then composing with
\[
\operatorname{Tr}_r:\dR r_*r^!\mathrm{Taut}_N(y)\rightarrow \mathrm{Taut}_N(y).
\]
The trace is compatible with Tor-independent base change and natural under compositions of proper morphisms.
Thus the two iterated actions agree, proving
\[
(x_1*x_2)\cdot m
=x_1\cdot(x_2\cdot m).
\]
Finally, for \(k=0\), the correspondence is the identity correspondence, and all determinant and insertion comparisons are identities. Hence the action is unital. 
\end{proof}
\begin{Remark}
For an integer $k$, we denote $\bar{k}$ to be its residue class modulo two. Let
\[
M_{n,j}^{\bar\epsilon}
=
\mathbb H^{\overline{\epsilon-j}}
\left(
A_{n,1},
\kK_n^{\mathrm{fr}}\otimes\Lambda^j\mathcal V_n^\vee
\right).
\]
Then
\[
M_n(y)=
\bigoplus_{\substack{0\leqslant j\leqslant n\\
\bar\epsilon\in\mathbb Z/2}}
M_{n,j}^{\bar\epsilon}\,y^{j-n/2}.
\]
The action constructed above satisfies
\[
\mathsf H_k^{\bar\delta}\otimes
M_{n,j}^{\bar\epsilon}
\rightarrow
M_{n+k,j}^{\overline{\epsilon+\delta}}.
\]
In particular, the module has a canonical decomposition into COHA submodules
\[
M(y)=\bigoplus_{j\geqslant 0}M^{(j)}(y),
\quad
M^{(j)}(y):=
\bigoplus_{n\geqslant j}M_{n,j}\,y^{j-n/2}.
\]
\end{Remark}

\subsection{Connection to Nekrasov's invariants}\label{sect on conn to nek}
Take the Calabi-Yau torus 
$$T:=\big\{(t_0,t_1,t_2,t_3)\in (\C^*)^4: t_0t_1t_2 t_3=1\big\}, $$ 
which preserves holomorphic volume form of $\C^4$. Consider the $K$-theory class of the cohomology sheaves
\[[\mathcal H^{0}(\kK_n^{\mathrm{fr}})]
     -[\mathcal H^{1}(\kK_n^{\mathrm{fr}})]\in G_0^T(\mathrm{Hilb}^n(\C^4)).
\]
With orientation fixed by maximal isotropic subbundle \eqref{equ on max iso}, the virtual structure sheaf of $\mathrm{Hilb}^n(\C^4)$ satisfies 
\[
\widehat{\mathcal O}^{\mathrm{vir}}_{\mathrm{Hilb}^n(\C^4)}
       = \left([\mathcal H^{0}(\kK_n^{\mathrm{fr}})]
     -[\mathcal H^{1}(\kK_n^{\mathrm{fr}})]\right)\cdot (\det\mathcal V_n)^{-1/2},
\]
in the localized equivariant $G$-theory, see e.g. \cite[Prop.~3.5]{KR}.

Denote 
$$\widehat\Lambda^\bullet F=(\det F)^{-1/2}\sum_j(-1)^j[\Lambda^jF]. $$ 
Since
\(\det(\mathcal V_n^\vee\otimes y)=(\det\mathcal V_n)^{-1}y^n\),  we obtain an identity of $T$-equivariant \(K\)-theory classes on \(\mathrm{Hilb}^n(\C^4)\):
\begin{equation}\label{equality to nek inv}
\widehat{\mathcal O}^{\mathrm{vir}}_{\mathrm{Hilb}^n(\C^4)}\,
\widehat\Lambda^\bullet(\mathcal V_n^\vee\otimes y)=\left([\mathcal H^{0}(\kK_n^{\mathrm{fr}})]
     -[\mathcal H^{1}(\kK_n^{\mathrm{fr}})]\right)\cdot\sum_{j=0}^n(-1)^j y^{j-n/2}[\Lambda^j\mathcal V_n^\vee]
 =[\mathcal H^{0}(\mathrm{Taut}_n(y))]-[\mathcal H^{1}(\mathrm{Taut}_n(y))].
\end{equation}
By taking the localized equivariant Euler characteristic, we recover Nekrasov's invariants. 
In the coming section, we calculate Nekrasov's invariants using the COHA action.

\section{A proof of Nekrasov's conjecture using COHA action}


\subsection{A Kempf-Ness stratification}\label{sect on kn}

We introduce the ambient stack of all framed representations 
\[
\mathfrak B_n:=
\left[
\frac{\operatorname{End}(V_n)^{\oplus4}\oplus V_n}
{G_n}
\right].
\]
Given a framed representation \((X_\bullet,v)\in \operatorname{End}(V_n)^{\oplus4}\oplus V_n\), we define
\[
U=\mathbb C\langle X_0,X_1,X_2,X_3\rangle v
\subseteq V_n.
\]
Fixing a decomposition \(V_n=U\oplus Q\), where 
$$\dim U=d, \quad \dim(V_n/U)=m, \quad d+m=n, $$ 
their matrix descriptions are
\begin{equation}\label{equ on xiaici}
X_i=
\begin{pmatrix}
A_i&C_i\\
0&B_i
\end{pmatrix}, \quad
v=\begin{pmatrix}u\\0\end{pmatrix},
\end{equation}
where \((A_\bullet,u)\) is cyclic on \(U\).
Consider the one-parameter subgroup $\lambda_{d,m}: \C^*\to G_n$:
\[
\lambda_{d,m}(t)=
\begin{pmatrix}
1_U&0\\
0&t^{-1}\,1_Q
\end{pmatrix}.
\]
The center of the Kempf-Ness stratum associated with \(\lambda_{d,m}\) is
$$\mathfrak F_{d,m}:=\left[F_{d,m}^{\mathrm{KN}}/(G_d\times G_m) \right]\cong A_{d,1}\times\mathcal A_m, $$
where 
$$F_{d,m}^{\mathrm{KN}}
:=(\operatorname{End}(U)^{\oplus4}\oplus U)^{\mathrm{cyc}}
\times\operatorname{End}(Q)^{\oplus4}, $$
and the attracting substack is 
\[
\mathfrak S_{d,m}
=
\left[Y_{d,m}^{\mathrm{KN}}/P_{d,m}\right],
\]
where $P_{d,m}$  is the parabolic subgroup preserving $U=\C^d$ and 
$$Y_{d,m}^{\mathrm{KN}}:=F_{d,m}^{\mathrm{KN}}\times\operatorname{Hom}(Q,U)^{\oplus4}. $$ 
We define the Kempf-Ness stratum:
\[
S_{d,m}:=
\big\{(X_\bullet,v)\in \operatorname{End}(V_n)^{\oplus4}\oplus V_n:
\dim U=d \big\}.
\]
Then
\[
\operatorname{End}(V_n)^{\oplus4}\oplus V_n
=(\operatorname{End}(V_n)^{\oplus4}\oplus V_n)^{\mathrm{cyc}}
\sqcup
\bigsqcup_{d=0}^{n-1}S_{d,n-d}.
\]
Passing to quotient stacks gives
\[
\mathfrak B_n
=A_{n,1}\sqcup
\bigsqcup_{d=0}^{n-1}\mathfrak S_{d,n-d},
\]
where we use $S_{d,m}=G_n\cdot Y_{d,m}^{\mathrm{KN}}\cong
G_n\times_{P_{d,m}}Y_{d,m}^{\mathrm{KN}}$,
so that
\[
\mathfrak S_{d,m}\cong [S_{d,m}/G_n].
\]

\subsection{Vacuum-generated submodule}
Recall \eqref{equ on fr insert} that
\begin{equation}\label{equ on Mnj}
M_n(y)=
\bigoplus_{j=0}^n
M_{n,j}\,y^{j-n/2}, \,\,\,\text{where}\,\,\,
M_{n,j}=
\mathbb H^{ \bullet}
\left(
A_{n,1},
\kK_n^{\mathrm{fr}}\otimes
\Lambda^j\mathcal V_n^\vee[j]
\right).
\end{equation}
The COHA action preserves \(j\), therefore, the \textit{vacuum-generated representation} satisfies
\[
M_{\mathrm{vac}}
:=\mathsf H\cdot 0\rangle
\subseteq
\bigoplus_{n\geqslant 0}M_{n,0}\,y^{-n/2},
\]
where the vacuum vector is defined as $|0\rangle:=1\in M_{0,0}\cong\mathbb C$. 

The vacuum action in length \(n\) is the pullback by the forgetful map \eqref{equ on rhon}:
$$\rho_n^*\colon \mathsf H_n \rightarrow M_{n,0}.$$
\begin{Proposition}\label{prop on vac gene}
The vacuum action induces an isomorphism
$$\mathsf H_n\xrightarrow{\sim}M_{n,0}.
$$
In particular, we have
\[
M_{\mathrm{vac}}
=\bigoplus_{n\geqslant0}M_{n,0}\,y^{-n/2}.
\]
\end{Proposition}
To prove this, let $\kK_n^{\mathrm{fr}}:=\operatorname{pr}^* \hK_n$
be the pullback under the projection $\operatorname{pr}\colon \mathfrak B_n\to  \mathcal A_n$. We first show that: 
\begin{Lemma}\label{lem on pb iso}
The pullback map gives a canonical isomorphism 
$$\dR\Gamma(\mathcal A_n,\hK_n)\cong \dR\Gamma(\mathfrak B_n,\kK_n^{\mathrm{fr}}). $$
\end{Lemma}
\begin{proof}
By the projection formula,
\[
\begin{aligned}
\dR\Gamma(\mathfrak B_n,\kK_n^{\mathrm{fr}})
&\cong
\bigoplus_{l\geqslant 0}
\dR\Gamma(\mathcal A_n,
\hK_n\otimes\operatorname{Sym}^l\mathcal V_n^\vee).
\end{aligned}
\]
Since \(R_n\) is affine and \(G_n\) is reductive, we have 
\[\dR\Gamma(\mathcal A_n,
\hK_n\otimes\operatorname{Sym}^l\mathcal V_n^\vee)=
\left(
\mathcal O(R_n)\otimes\hK_n
\otimes\operatorname{Sym}^l V_n^\vee
\right)^{G_n}.
\]
Consider the central one-parameter subgroup $\lambda: \C^*\to G_n$ by $t\mapsto t\,\mathrm{id}_{V_n}$. As the weight
of $\operatorname{Sym}^l V_n^\vee$ is $-l$, the right hand side vanishes when \(l>0\).
\end{proof}
Then we consider the restriction to open substack  
\begin{equation}\label{equ on restrict to open stra}\mathbb H^{ \bullet}
\left(\mathfrak B_n,\kK_n^{\mathrm{fr}}\right)\to  \mathbb H^{ \bullet}
\left(A_{n,1},\kK_n^{\mathrm{fr}}\right).
\end{equation}
\begin{Lemma}\label{lem on rest iso}
The restriction map \eqref{equ on restrict to open stra} is an isomorphism. 
\end{Lemma}
\begin{proof}
Here we use the proof of Lemma \ref{lem on id of bdmj} which is independent of other results. In there, we may take $j=0$, $m>0$ and $d+m=n$, then 
$$\dR\Gamma_{\mathfrak S_{d,m}}(\mathfrak B_n^{\geqslant d},\kK_n^{\mathrm{fr}})=0. $$
By the successive application of the distinguished triangle 
\[
\begin{aligned}
\dR\Gamma_{\mathfrak S_{d,m}}(\mathfrak B_n^{\geqslant d},\kK_n^{\mathrm{fr}})\rightarrow \dR\Gamma(\mathfrak B_n^{\geqslant d},\kK_n^{\mathrm{fr}})
\rightarrow \dR\Gamma(\mathfrak B_n^{\geqslant d+1},\kK_n^{\mathrm{fr}})
\xrightarrow{+1},
\end{aligned}
\]
we conclude that 
$$\dR\Gamma(\mathfrak B_n^{},\kK_n^{\mathrm{fr}})=\dR\Gamma(\mathfrak B_n^{\geqslant 0},\kK_n^{\mathrm{fr}})\cong \dR\Gamma(\mathfrak B_n^{\geqslant n},\kK_n^{\mathrm{fr}})\cong \dR\Gamma(A_{n,1},\kK_n^{\mathrm{fr}}). $$ 
By taking cohomology, we are done. 
\end{proof}
\begin{proof}[Proof of Proposition \ref{prop on vac gene}]
This follows from Lemmas \ref{lem on pb iso}, \ref{lem on rest iso}.
\end{proof}
 
 \subsection{The recursive relation}\label{sect on res relation}
 
Recall that \(S_n=\operatorname{Sym}^n(\mathbb C^4)\). For a finitely generated \(T\)-equivariant \(\mathbb Z/2\)-graded \(\mathcal O(S_n)\)-module \(M=M^0\oplus M^1\), we define its \(T\)-localized equivariant Euler characteristic by
\[
\chi_T^{\mathrm{loc}}(M):=
\chi_T^{\mathrm{loc}}(S_n,M^0)
-\chi_T^{\mathrm{loc}}(S_n,M^1). \]
Here \({M^i}\) also denotes the coherent sheaf on \(S_n\) associated with \(M^i\) by abuse of notation. The above is well-defined by equivariant localization, since the reduced \(T\)-fixed locus of \(S_n\) consists of the single point \(n[0]\).
 
We give a shorthand notation 
\begin{equation}\label{equ on dnj}\mathcal D_{n,j}:=\kK_n^{\mathrm{fr}}\otimes\Lambda^j\mathcal V_n^\vee[j].
\end{equation}
For any \(T\)-invariant open substack \(\mathfrak U\subseteq\mathfrak B_n\) and any \(T\)-invariant closed substack \(\mathfrak Z\subseteq\mathfrak U\), the cohomology groups
\[
\mathbb H^\bullet(\mathfrak U,\mathcal D_{n,j}),
\quad
\mathbb H^\bullet_{\mathfrak Z}
(\mathfrak U,\mathcal D_{n,j})
\]
are naturally \(T\)-equivariant \(\mathcal O(S_n)\)-modules. 
Indeed, both carry natural actions of \(\mathbb C[R_n]^{G_n}\). Recall the section \eqref{equ on sect sn}, we have a surjection
\[
\mathbb C[R_n]^{G_n}
\twoheadrightarrow
\mathbb C[s_n^{-1}(0)]^{G_n}
\cong\mathcal O(S_n).
\]
Any element \(f\) in the kernel can be written as
\[
f=\langle s_n,v\rangle
\]
for some \(G_n\)-equivariant section \(v\) of \(E_n\). By \eqref{equ on cliff mult}, multiplication by \(f\) is null-homotopic. 
The same homotopy applies to \(\mathcal D_{n,j}\) and its restrictions. Hence the above actions factor through \(\mathcal O(S_n)\). 

Note that $\HH_n$ is finitely generated by Definition \ref{def on An Hn}. $M_{n,j}=\mathbb H^\bullet(A_{n,1},\mathcal D_{n,j})$ 
is finitely generated since cohomology sheaves of \(\mathcal D_{n,j}\) are coherent sheaves on \(\operatorname{Hilb}^n(\mathbb C^4)\) which is proper over $S_n$.

Therefore we may define
\begin{equation}\label{equ on hnanj}
h_n:=\chi_T^{\mathrm{loc}}(\HH_n), \quad a_{n,j}:=\chi_T^{\mathrm{loc}}(M_{n,j}).
\end{equation}
In particular, Proposition \ref{prop on vac gene} implies that
\begin{equation}\label{equ on ano}
a_{n,0}=h_n.
\end{equation}
The aim of this section is to show that 
all $a_{n,j}$ can be determined by the vacuum representation.
\begin{Proposition}\label{prop on rec id}
For any $1\leqslant j\leqslant n$, we have
\[
0=a_{n,j}+\sum_{m=1}^{j}h_m\,a_{n-m,j-m}.
\]
\end{Proposition}
\begin{Lemma}\label{lem on vanishing of dgamma}
For any \(j>0\), we have 
\begin{equation}\label{equ on van of Dnj}
\dR\Gamma(\mathfrak B_n,\mathcal D_{n,j})=0. \end{equation}
\end{Lemma}
\begin{proof}
By projection formula, we have 
\[
\begin{aligned}
\dR\Gamma(\mathfrak B_n,\mathcal D_{n,j})
\cong
\bigoplus_{l\geqslant 0}\dR\Gamma\big(
\mathcal A_n, \hK_n
\otimes\operatorname{Sym}^l\mathcal V_n^\vee
\otimes\Lambda^j\mathcal V_n^\vee[j]
\big).
\end{aligned}
\]
Under the subgroup $\lambda:\mathbb C^*\to\mathrm{GL}(V_n)$, $t\mapsto t\,\mathrm{id}_{V_n}$,
the three factors above have weights
$0, -l, -j$ respectively.
Thus the total weight is $-l-j<0$
whenever \(j>0\).
Taking gauge invariants gives the claimed vanishing. 
\end{proof}
\begin{proof}[Proof of Proposition \ref{prop on rec id}]
Define 
$$\mathfrak B_n^{\geqslant d}:=\bigsqcup_{i\geqslant d}^{}\mathfrak S_{i,n-i}, $$
then  
\[
\mathfrak B_n^{\geqslant d}\setminus \mathfrak B_n^{\geqslant d+1}=\mathfrak S_{d,n-d}.
\]
By Lemma \ref{lem on id of bdmj} in below, we have 
\[
\mathbb H^\bullet_{\mathfrak S_{d,m}}(\mathfrak B_n^{\geqslant d},\mathcal D_{n,j})=
\begin{cases}
0,&\text{if}\,\,m>j,\\
M_{d,j-m}
\otimes
\HH_m,&\text{if}\,\, m\leqslant j.
\end{cases}
\]
Here the tensor product is equipped with \(\mathcal O(S_n)\)-module structure induced by the addition morphism $\sigma_{d,m}$
as in \eqref{equ on pb OSn}.
And the isomorphism is compatible with the \(\mathcal O(S_n)\)-module structures.

Define the contribution of the unstable stratum by
\begin{equation}\label{equ on bdmj}
b_{d,m;j}:=
\chi_T^{\mathrm{loc}}
\left(
\mathbb H^\bullet_{\mathfrak S_{d,m}}(\mathfrak B_n^{\geqslant d},\mathcal D_{n,j})\right)=
\begin{cases}
0,&\text{if}\,\,m>j,\\
a_{d,j-m}
h_m,&\text{if}\,\, m\leqslant j.
\end{cases}
\end{equation}
For each \(0\leqslant d \leqslant n-1\), the local cohomology exact triangle
\[
\begin{aligned}
\dR\Gamma_{\mathfrak S_{d,m}}(\mathfrak B_n^{\geqslant d},\mathcal D_{n,j})\rightarrow \dR\Gamma(\mathfrak B_n^{\geqslant d},\mathcal D_{n,j})
\rightarrow \dR\Gamma(\mathfrak B_n^{\geqslant d+1},\mathcal D_{n,j})
\xrightarrow{+1}
\end{aligned}
\]
remains valid in the two-periodic derived category and 
induces a long exact sequence of 
\(T\)-equivariant \(\mathcal O(S_n)\)-modules
\[
\begin{aligned}
&\cdots\rightarrow \mathbb H^0_{\mathfrak S_{d,m}}(\mathfrak B_n^{\geqslant d},\mathcal D_{n,j})\rightarrow \mathbb H^0(\mathfrak B_n^{\geqslant d},\mathcal D_{n,j})
\rightarrow \mathbb H^0(\mathfrak B_n^{\geqslant d+1},\mathcal D_{n,j})\\
&\rightarrow \mathbb H^1_{\mathfrak S_{d,m}}(\mathfrak B_n^{\geqslant d},\mathcal D_{n,j})
\rightarrow \mathbb H^1(\mathfrak B_n^{\geqslant d},\mathcal D_{n,j})
\rightarrow \mathbb H^1(\mathfrak B_n^{\geqslant d+1},\mathcal D_{n,j})
\rightarrow\cdots.
\end{aligned}
\]
By Lemma \ref{lem on vanishing of dgamma}, \(\mathbb H^\bullet(\mathfrak B_n^{\geqslant 0},\mathcal D_{n,j})=0\) if $j>0$. Since \(\mathcal O(S_n)\) is Noetherian and each 
\(\mathbb H^\bullet_{\mathfrak S_{d,m}}(\mathfrak B_n^{\geqslant d},\mathcal D_{n,j})\) is finitely generated, induction on \(d\) shows that all 
\(\mathbb H^\bullet(\mathfrak B_n^{\geqslant d},\mathcal D_{n,j})\) are finitely generated over \(\mathcal O(S_n)\).

Taking localized equivariant Euler characteristics of the above long exact sequence gives
\[
\chi_T^{\mathrm{loc}}(\mathbb H^\bullet(\mathfrak B_n^{\geqslant d},\mathcal D_{n,j}))
=
b_{d,m;j}
+\chi_T^{\mathrm{loc}}(\mathbb H^\bullet(\mathfrak B_n^{\geqslant d+1},\mathcal D_{n,j})).
\]
Summing over $0\leqslant d\leqslant n-1$ and using \eqref{equ on van of Dnj}, we obtain
\[
0=a_{n,j}+\sum_{m=1}^{n}b_{n-m,m;j}. 
\]
Combining with \eqref{equ on bdmj}, we are done. 
\end{proof}
\begin{Lemma}\label{lem on id of bdmj}
Let $n=d+m$. Then
\[
\dR\Gamma_{\mathfrak S_{d,m}}(\mathfrak B_n^{\geqslant d},\mathcal D_{n,j})=
\begin{cases}
0,&\text{if}\,\,m>j,\\
 \dR\Gamma\left(
A_{d,1},
\mathcal D_{d,j-m}
\right)
\otimes
\dR\Gamma(\mathcal A_m, \hK_m),&\text{if}\,\, m\leqslant j.
\end{cases}
\]
\end{Lemma}
\begin{proof}
Write the natural immersion
\[
i:\mathfrak S_{d,m}\hookrightarrow \mathfrak B_n^{\geqslant d}.
\]
This is a regular closed immersion of codimension $r=3dm+m$
with normal bundle \(N=N_{d,m}\).
Here the codimension is counted by $4dm+m-dm$, where $4dm+m$ is the dimension of zero blocks in \eqref{equ on xiaici} and $dm$ is 
the dimension of $\operatorname{Gr}(d,V_n)$ where \(U\) is allowed to vary in. We subtract $dm$ as \(U\) is uniquely determined by \((X_\bullet,v)\) as its cyclic subspace.

The local cohomology complex satisfies 
\[
\dR\Gamma_{\mathfrak S_{d,m}}(\mathfrak B_n^{\geqslant d},\mathcal D_{n,j})\cong 
\varinjlim_{k\geqslant 1}
\dR\mathcal Hom_{\mathfrak B_n^{\geqslant d}}(\mathcal O_{\mathfrak B_n^{\geqslant d}}/I^k,\mathcal D_{n,j}),
\]
where $I$ is the ideal sheaf of $i$. So it has an ``increasing filtration'' 
\[
P_k=\dR\mathcal Hom_{\mathfrak B_n^{\geqslant d}}
(\mathcal O_{\mathfrak B_n^{\geqslant d}}/ I^{k+1},\mathcal D_{n,j}),
\] 
whose associated graded pieces are derived sections of  
\begin{equation}\label{equ on iDnj}
i^*\mathcal D_{n,j}
\otimes\det N
\otimes\operatorname{Sym}^{k}N[-3dm-m], \quad k\geqslant 0,
\end{equation}
viewed on the stratum. Here an increasing filtration means a sequence of morphisms 
\[
0=P_{-1} \rightarrow P_0 \rightarrow P_1 \rightarrow P_2 \rightarrow\cdots,
\]
and the associated graded pieces are cones of those morphisms.   

Recall from \S \ref{sect on kn} that
\[
\mathfrak S_{d,m}
=[Y_{d,m}^{\mathrm{KN}}/P_{d,m}], \quad
Y_{d,m}^{\mathrm{KN}}
=F_{d,m}^{\mathrm{KN}}\times
\operatorname{Hom}(Q,U)^{\oplus4}.
\]
On \(\mathfrak S_{d,m}\), we have a universal exact sequence
\[
0\rightarrow\mathcal U
\rightarrow\mathcal V_n
\rightarrow\mathcal Q
\rightarrow 0.
\]
By the fixed decomposition \(V_n=U\oplus Q\) in \S \ref{sect on kn}, the pullback of the above exact sequence to \(Y_{d,m}^{\mathrm{KN}}\)
admits a \((G_d\times G_m)\)-equivariant splitting
\[
\mathcal V_n=\mathcal U\oplus\mathcal Q.
\]
We compute weights of \eqref{equ on iDnj} in terms of the one parameter subgroup
\[\lambda:=
\lambda_{d,m}(t)=
\begin{pmatrix}
1_U&0\\
0&t^{-1}1_Q
\end{pmatrix}.
\] 
By a straightforward calculation 
\[
\operatorname{wt}_\lambda(\det N)=-3dm-m, \quad \operatorname{wt}_\lambda(\operatorname{Sym}^{k}N)=-k.
\]
and  
\[
\max\operatorname{wt}_\lambda(\hK_n)=3dm.
\]
In the decomposition  
\[
\Lambda^j\mathcal V_n^\vee
=
\bigoplus_{p=0}^{\min(j,m)}
\Lambda^{j-p}\mathcal U^\vee\otimes\Lambda^p\mathcal Q^\vee,
\]
the summand indexed by \((j-p,p)\) has weight \(p\). So the total weight of \eqref{equ on iDnj} $\leqslant -k$.
Taking gauge invariance requires weight to be zero, which forces to take the maximum-weight component of $\hK_n$ and 
\[p=m,\quad k=0.
\]
In particular, if \(m>j\), we cannot have \(p=m\). Hence
\[\dR\Gamma_{\mathfrak S_{d,m}}(\mathfrak B_n^{\geqslant d},\mathcal D_{n,j})=0,\,\,\text{if}\,\,m>j.
\]
Since \(p=m\), the surviving summand in $\Lambda^j\mathcal V_n^\vee$ is
\begin{equation}\label{equ on suv summand}\Lambda^{j-m}\mathcal U^\vee\otimes\Lambda^m \mathcal Q^\vee
=\Lambda^{j-m}\mathcal U^\vee\otimes\det \mathcal Q^\vee.
\end{equation}
By a direct calculation, the maximum-weight component of $\hK_n$ is
\begin{equation}\label{equ on suv summand of Kn}
(\det M)^{-3}[3dm]\otimes
(\hK_d\boxtimes\hK_m), \quad M=\operatorname{Hom}(\mathcal U,\mathcal Q),
\end{equation}
with the diagonal differentials.

Note also that there is an exact sequence
\[
0\rightarrow M
\rightarrow M\otimes \C^4\oplus \mathcal Q
\rightarrow N_{d,m}
\rightarrow0,
\]
therefore 
\begin{equation}\label{equ on det of N}
\det N_{d,m}=
(\det M)^3\otimes\det \mathcal Q,
\end{equation}
Combining \eqref{equ on suv summand}, \eqref{equ on suv summand of Kn}, \eqref{equ on det of N}, 
the surviving complex on 
$\mathfrak F_{d,m}^{\mathrm{KN}}
\cong A_{d,1}\times\mathcal A_m$ is
\[
\left(
\kK_d^{\mathrm{fr}}
\otimes\Lambda^{j-m}\mathcal V_d^\vee[j-m]
\right)
\boxtimes\hK_m.
\]
Consequently, the local cohomology contribution is identified with
\[
\begin{aligned}
\dR\Gamma_{\mathfrak S_{d,m}}(\mathfrak B_n^{\geqslant d},\mathcal D_{n,j})\cong
\dR\Gamma\left(
A_{d,1},
\kK_d^{\mathrm{fr}}\otimes
\Lambda^{j-m}\mathcal V_d^\vee[j-m]
\right)
\otimes
\dR\Gamma(\mathcal A_m, \hK_m). 
\end{aligned}  \qedhere
\]

\end{proof}

\subsection{Factorization}

Recall \eqref{equ on hnanj}, we define 
\begin{equation}\label{equ on HqAqy}
H(q):=1+\sum_{n\geqslant 1}h_nq^n, \quad A(q,y):=1+\sum_{n\geqslant 1}\sum_{j=0}^n a_{n,j}q^ny^j.
\end{equation}
By \eqref{equ on ano} and Proposition \ref{prop on rec id}, we obtain  
\begin{equation}\label{equ on factor}A(q,y)=\frac{H(q)}{H(qy)}. \end{equation}
We gather Nekrasov invariants into a generating series: 
\[
\begin{aligned}
Z_{\mathbb C^4}^{\mathrm{DT_4}}(q,y):=\sum_{n,j}a_{n,j}q^ny^{j-n/2}=A(qy^{-1/2},y).
\end{aligned}
\]
Substituting into \eqref{equ on factor} gives
\begin{equation}\label{equ on Zdt4}
Z_{\mathbb C^4}^{\mathrm{DT_4}}(q,y)
=
\frac{H(qy^{-1/2})}{H(qy^{1/2})}.
\end{equation}

\subsection{Nekrasov's magnificent four conjecture}

Denote 
\[
[X]=X^{1/2}-X^{-1/2}.
\]
Consider the $T$-equivariant version of the BPS sheaf \eqref{eq:BPS-definition} and its global section $\mathfrak g_n=\Gamma(\Sym^n(\C^4),\BPS_n)$.
We have the following independence of the localized $T$-character of $\mathfrak g_n$ on $n$. 
\begin{Proposition}\label{prop on BPS ind}
\[
\chi_T^{\mathrm{loc}}(\mathfrak g_n)
=\frac{[t_0t_1][t_0t_2][t_0t_3]}
{[t_0][t_1][t_2][t_3]} \quad\text{for any }n\geqslant 1.
\]
\end{Proposition}
From this and the PBW theorem, we obtain a proof of Nekrasov's conjecture \cite{Nek1} using Hall algebra action. We remark that this conjecture was first proven by \cite{KR} using factorization sequence of 
Okounkov. Another proof using degeneration formula along the line of \cite{CZZ} is recently obtained by \cite{Liu}.
\begin{Theorem}\label{thm on ZDT4}
\[
Z_{\mathbb C^4}^{\mathrm{DT_4}}(q,y)
=
\operatorname{Exp}\left(
\frac{[t_0t_1][t_0t_2][t_0t_3][y]}
{[t_0][t_1][t_2][t_3]
[y^{1/2}q][y^{1/2}q^{-1}]}
\right).
\]
Here \(\operatorname{Exp}\) is the plethystic exponential.
\end{Theorem}
\begin{proof}
Theorem \ref{thm:PBW} implies that 
\begin{equation}\label{equ on bps sym}
\bigoplus_{n\geqslant 0}\mathsf H_nq^n
\cong
\bigotimes_{n\geqslant 1}
\left(
\bigoplus_{k\geqslant 0}
\operatorname{Sym}^k(\mathfrak g_n)q^{nk}
\right).
\end{equation}
We also have 
\begin{equation}\label{equ on sch}
\sum_{k\geqslant 0}
\chi_T^{\mathrm{loc}}(\operatorname{Sym}^k\mathfrak g_n)q^k
=\operatorname{Exp}(\chi_T^{\mathrm{loc}}(\mathfrak g_n) q).
\end{equation}
Therefore 
\begin{equation}\label{equ Hq}
H(q)=\operatorname{Exp}
\left(\sum_{n\geqslant 1}\chi_T^{\mathrm{loc}}(\mathfrak g_n) q^n\right).
\end{equation}
By Proposition \ref{prop on BPS ind}, we obtain   
\[
H(q)=\operatorname{Exp}\left(\frac{[t_0t_1][t_0t_2][t_0t_3]}
{[t_0][t_1][t_2][t_3]}\frac{q}{1-q}\right).
\]
Combining with \eqref{equ on Zdt4}, we are done. 
\end{proof}


\begin{proof}[Proof of Proposition \ref{prop on BPS ind}]

By the above \eqref{equ Hq}, we have 
\begin{equation}\label{equ Hq2}
H(q)=\operatorname{Exp}
\left(\sum_{n\geqslant 1}b_nq^n\right).
\end{equation}
We are left to show \(b_n=\frac{[t_0t_1][t_0t_2][t_0t_3]}
{[t_0][t_1][t_2][t_3]}\) for every \(n\geqslant 1\).
By specializing $y=\kappa:=t_1t_2t_3$ and using \eqref{equ on factor}, we obtain
\[
\begin{aligned}
A(q,\kappa)=\operatorname{Exp}\left(
\sum_{n\geqslant 1}(1-\kappa^n)b_nq^n
\right).
\end{aligned}
\]
Hence
\begin{equation}\label{equ on logA}
\operatorname{Log}A(q,\kappa)
=\sum_{n\geqslant 1}(1-\kappa^n)b_nq^n.
\end{equation}
If we write
\[
Z_{\mathbb C^3}(Q)
=1+\sum_{n\geqslant 1}
(-Q)^n
\chi_T^{\mathrm{loc}}\left(
\operatorname{Hilb}^n(\mathbb C^3),
\widehat{\mathcal O}^{\mathrm{vir}}
\right),
\]
where $T\cong\{(t_1,t_2,t_3)\in (\C^*)^3\}$ acts on $\C^3$ and $\chi_T^{\mathrm{loc}}(-)$ is well-defined as the $T$-fixed locus of 
$\operatorname{Hilb}^n(\mathbb C^3)$ is proper. 
By dimensional reduction (Proposition \ref{prop on dim red}), we have 
\[
A(q,\kappa)=Z_{\mathbb C^3}(\kappa^{1/2}q).
\]
By Okounkov's computation \cite[Thm.~3.3.6]{Oko}, we have 
\[
Z_{\mathbb C^3}(Q)
=
\operatorname{Exp}\left(
\frac{[t_1t_2][t_1t_3][t_2t_3]}
{[t_1][t_2][t_3]
[\kappa^{1/2}Q]
[\kappa^{1/2}Q^{-1}]}
\right).
\]
Therefore 
\[
A(q,\kappa)
=
\operatorname{Exp}\left(
\frac{[t_1t_2][t_1t_3][t_2t_3]}
{[t_1][t_2][t_3][\kappa q][q^{-1}]}
\right),
\]
and hence 
\begin{equation}\label{equ on logA2}
\operatorname{Log}A(q,\kappa)
=
\frac{[t_1t_2][t_1t_3][t_2t_3]}
{[t_1][t_2][t_3][\kappa q][q^{-1}]}.
\end{equation}
Since \(t_0t_1t_2 t_3=1\), we have
\[
\frac{[t_1t_2][t_1t_3][t_2t_3]}{[t_1][t_2][t_3]}
=-[t_0]\frac{[t_0t_1][t_0t_2][t_0t_3]}
{[t_0][t_1][t_2][t_3]}.
\]
and also 
\[
\begin{aligned}
-\frac{[t_0]}{[\kappa q][q^{-1}]}
=
\sum_{n\geqslant 1}(1-\kappa^n)q^n.
\end{aligned}
\]
Combining with \eqref{equ on logA2}, we obtain
\begin{equation}\label{equ on logA3}
\operatorname{Log}A(q,\kappa)
=\frac{[t_0t_1][t_0t_2][t_0t_3]}
{[t_0][t_1][t_2][t_3]}\sum_{n\geqslant 1}(1-\kappa^n)q^n.
\end{equation}
Comparing \eqref{equ on logA} and \eqref{equ on logA3}, we get
\[
\sum_{n\geqslant 1}(1-\kappa^n)b_nq^n
=
\sum_{n\geqslant 1}(1-\kappa^n)\frac{[t_0t_1][t_0t_2][t_0t_3]}
{[t_0][t_1][t_2][t_3]}q^n.
\]
Since \(1-\kappa^n\) is nonzero in the fraction field of \(K^T(\mathrm{pt})\),
we conclude that 
\[b_n=\frac{[t_0t_1][t_0t_2][t_0t_3]}
{[t_0][t_1][t_2][t_3]}. 
\]
This finishes the proof.
\end{proof}

\subsection{Dimensional reduction}

\begin{Proposition}\label{prop on dim red}
Let \(T=\big\{(t_0,t_1,t_2,t_3)\in(\mathbb C^*)^4 : t_0t_1t_2t_3=1\big\}\) and $\kappa:=t_1t_2t_3$.
Then
\[
A(q,\kappa)=Z_{\mathbb C^3}(\kappa^{1/2}q),
\]
where
\[
Z_{\mathbb C^3}(Q)
=1+\sum_{n\geqslant 1}(-Q)^n
\chi_T^{\mathrm{loc}}\left(
\operatorname{Hilb}^n(\mathbb C^3),
\widehat{\mathcal O}^{\mathrm{vir}}
\right).
\]
\end{Proposition}
\begin{proof}
Consider the two-periodic complex on \(A_{n,1}\): 
\[
\mathcal C_n
=
\left(
\mathcal K_n^{\mathrm{fr}}\otimes
\Lambda^\bullet(\kappa\mathcal V_n^\vee),
\delta+\iota_{X_0v}
\right).
\]
Here $\delta$ is the differential in \eqref{eq:spinor} and the contraction
\[
\iota_{X_0v}\colon \mathcal K_n^{\mathrm{fr}}\otimes\Lambda^j(\kappa\mathcal V_n^\vee)\rightarrow \mathcal K_n^{\mathrm{fr}}\otimes\Lambda^{j-1}(\kappa\mathcal V_n^\vee)
\]
decreases the exterior degree of the insertion by one. We have an increasing filtration by subcomplexes   
\[
F_j\mathcal C_n
:=
\mathcal K_n^{\mathrm{fr}}\otimes
\bigoplus_{i=0}^j\Lambda^i(\kappa\mathcal V_n^\vee)[i].
\]
With notation as \eqref{equ on dnj}, the associated graded objects of the filtration satisfy 
\[
\operatorname{gr}^j_F\mathcal C_n
\cong
\kappa^j\mathcal D_{n,j}.
\]
As in \S \ref{sect on res relation}, one can show that \(\mathbb H^\bullet(A_{n,1},F_j\mathcal C_n)\) are naturally \(T\)-equivariant \(\mathcal O(S_n)\)-modules.

The short exact sequence of two-periodic complexes
\[
0\rightarrow F_{j-1}\mathcal C_n
\rightarrow F_j\mathcal C_n
\rightarrow\kappa^j\mathcal D_{n,j}
\rightarrow0
\]
induces a long exact sequence of \(T\)-equivariant \(\mathcal O(S_n)\)-modules.
Since \(M_{n,j}\) \eqref{equ on Mnj} is finitely generated over \(\mathcal O(S_n)\), induction on \(j\) shows that
\[
\mathbb H^\bullet(A_{n,1},F_j\mathcal C_n)
\]
is finitely generated over \(\mathcal O(S_n)\) for every \(j\).
Taking localized equivariant Euler characteristics, we obtain
\[
\begin{aligned}
\chi_T^{\mathrm{loc}}\big(
\mathbb H^\bullet(A_{n,1},\mathcal C_n)
\big)=\sum_{j=0}^n\kappa^j
\chi_T^{\mathrm{loc}}(M_{n,j})=\sum_{j=0}^n\kappa^j a_{n,j}.
\end{aligned}
\]
Comparing with \eqref{equ on HqAqy}, we obtain   
\begin{equation}\label{equ on aqk}
A(q,\kappa)=1+\sum_{n\geqslant 1}
\chi_T^{\mathrm{loc}}(\mathbb H^\bullet(A_{n,1},\mathcal C_n))q^n.
\end{equation}
Consider the noncommutative Hilbert scheme on $\C^3$: 
\[
\mathrm{NHilb}^n(\C^3)=
\left[
\frac{
(\operatorname{End}(V_n)^{\oplus3}\oplus V_n)^{\mathrm{cyc}}
}{\GL(V_n)}
\right]
\]
which is smooth of dimension $2n^2+n$.
The potential
\[
f=\operatorname{Tr}(X_1[X_2,X_3])
\]
is of weight \(\kappa\), so 
\[
df\in\Gamma\left(\mathrm{NHilb}^n(\C^3),\kappa\,\Omega_{\mathrm{NHilb}^n(\C^3)}\right),
\quad
\operatorname{Crit}(f)\cong\operatorname{Hilb}^n(\mathbb C^3).
\]
The cohomology sheaves of \(\mathcal C_n\) are annihilated by all commutators $[X_i,X_j]$ and by \(X_0v\). On their common zero locus, \(X_i\)'s mutually commute and $X_0$ annihilates \(v\). Cyclicity then implies that \(X_0=0\).

Hence we may restrict to the open subset of $A_{n,1}$ where \((X_1,X_2,X_3,v)\) is cyclic, which is the total space
\[
p:\operatorname{Tot}(t_0\operatorname{End}(\mathcal V_n))
\rightarrow \mathrm{NHilb}^n(\C^3),
\]
where $t_0$ remembers the equivariant structure of the fiber. 
Recall \eqref{equ on max iso} that
\[
F_n=\operatorname{End}(\mathcal V_n)\otimes
\bigoplus_{i=1}^3\mathbb C_{t_0t_i}.
\]
The tangent bundle sequence of \(\mathrm{NHilb}^n(\C^3)\), tensored by \(t_0\) is 
\begin{equation}\label{equ on tan bdl seq}
0\rightarrow
t_0\operatorname{End}(\mathcal V_n)
\xrightarrow{\alpha}
F_n\oplus t_0\mathcal V_n
\rightarrow
t_0T_{\mathrm{NHilb}^n(\C^3)}
\rightarrow0,
\end{equation}
where $\alpha$ is the infinitesimal gauge action such that 
\[
\alpha(X_0)=
\left(([X_0,X_i])_{i=1}^3,X_0v\right).
\]
The differential of \(\mathcal C_n\) is the contraction by \(\alpha(X_0)\) plus exterior multiplication by \((J,0)\).  
Under the dual of \eqref{equ on tan bdl seq}:
\begin{equation}\label{equ on tan bdl seq dual}
0\rightarrow
\kappa\Omega_{\mathrm{NHilb}^n(\C^3)}
\rightarrow
F_n^\vee\oplus\kappa\mathcal V_n^\vee
\rightarrow
\kappa\operatorname{End}(\mathcal V_n)^\vee
\rightarrow 0,
\end{equation}
one can check that  
\[
df\in\Gamma(\mathrm{NHilb}^n(\C^3),\kappa\,\Omega_{\mathrm{NHilb}^n(\C^3)})
\]
goes to
\[
(J,0)\in
\Gamma(\mathrm{NHilb}^n(\C^3),F_n^\vee\oplus\kappa\mathcal V_n^\vee).
\]
Thus the exterior multiplication in  \(\mathcal C_n\) is induced by \(df\wedge\).

By the the inclusion of constant polynomials in \(X_0\), i.e.  
$$\oO_{\mathrm{NHilb}^n(\C^3)}\to \mathrm{Sym}^\bullet(t_0\operatorname{End}(\mathcal V_n))^\vee, $$
and \eqref{equ on tan bdl seq dual}, we obtain a chain map  
\begin{equation}\label{equ on qsi Cn}
t_0^{n^2}
\left(
\Lambda^\bullet\left(\kappa\,\Omega_{\mathrm{NHilb}^n(\C^3)}\right),
df\wedge
\right)\to  \dR p_*\mathcal C_n\cong t_0^{n^2}\mathrm{Sym}^\bullet(t_0\operatorname{End}(\mathcal V_n))^\vee\otimes
\Lambda^\bullet(F_n^\vee\oplus\kappa\mathcal V_n^\vee).
\end{equation}
Here the right hand side has $t_0^{n^2}$ because we turn on $T$-torus action (Remark \ref{rmk on twist by sq root}).
To show the map is a quasi-isomorphism, we may work locally such that \eqref{equ on tan bdl seq dual} splits, and the map becomes
$$\left(\Lambda^\bullet\left(\kappa\,\Omega_{\mathrm{NHilb}^n(\C^3)}\right),
df\wedge
\right)\to \left(\Lambda^\bullet\left(\kappa\,\Omega_{\mathrm{NHilb}^n(\C^3)}\right),
df\wedge
\right)\otimes \mathrm{Sym}^\bullet(t_0\operatorname{End}(\mathcal V_n))^\vee\otimes\Lambda^\bullet (t_0\operatorname{End}(\mathcal V_n))^\vee,$$
$$\omega\mapsto \omega\otimes 1, $$
where the differential on $\mathrm{Sym}^\bullet(t_0\operatorname{End}(\mathcal V_n))^\vee\otimes\Lambda^\bullet (t_0\operatorname{End}(\mathcal V_n))^\vee$ 
is $\iota_{X_0}$.
To show the above is a quasi-isomorphism, it is enough to show the inclusion of constant 
$$\oO_{\mathrm{NHilb}^n(\C^3)}\to \mathrm{Sym}^\bullet(t_0\operatorname{End}(\mathcal V_n))^\vee\otimes\Lambda^\bullet (t_0\operatorname{End}(\mathcal V_n))^\vee $$
is a quasi-isomorphism. This holds because the latter is the Koszul resolution of $\oO_{\mathrm{NHilb}^n(\C^3)}$. 

Denote $\mathrm{Obs}=\kappa\,\Omega_{\mathrm{NHilb}^n(\C^3)}$. 
The virtual structure sheaf of \(\operatorname{Crit}(f)\) is represented by the Koszul complex:
\[
\mathcal O^{\mathrm{vir}}
=
\left(\Lambda^\bullet \mathrm{Obs}^\vee,\iota_{df}\right).
\]
Note also the exterior duality  
\begin{equation}\label{equ on duality of obs}
\left(\Lambda^\bullet \mathrm{Obs},df\wedge\right)
\cong
\left(\Lambda^\bullet \mathrm{Obs}^\vee,\iota_{df}\right)
\otimes\det \mathrm{Obs}\,[2n^2+n].
\end{equation}
Since
\[
K^{\mathrm{vir}}
=
K_{\mathrm{NHilb}^n(\C^3)}\otimes\det \mathrm{Obs}
=
\kappa^{2n^2+n} K_{\mathrm{NHilb}^n(\C^3)}^{\otimes2},
\]
the natural square root is
\[
(K^{\mathrm{vir}})^{1/2}
=
\kappa^{(2n^2+n)/2}K_{\mathrm{NHilb}^n(\C^3)}.
\]
Then
\[
\begin{aligned}
t_0^{n^2}\det \mathrm{Obs}=\kappa^{-n^2+(2n^2+n)}K_{\mathrm{NHilb}^n(\C^3)}=\kappa^{n/2}(K^{\mathrm{vir}})^{1/2}.
\end{aligned}  
\]
Let $\widehat{\mathcal O}^{\mathrm{vir}}={\mathcal O}^{\mathrm{vir}}\otimes (K^{\mathrm{vir}})^{1/2}$. 
Then \eqref{equ on qsi Cn} and \eqref{equ on duality of obs} imply that 
\[
[\dR p_*\mathcal C_n]
=
(-1)^n\kappa^{n/2}
\widehat{\mathcal O}^{\mathrm{vir}}
\]
holds in $T$-equivariant \(K\)-theory with support on \(\operatorname{Hilb}^n(\mathbb C^3)\). Here we use the fact that the cohomology sheaves of \eqref{equ on qsi Cn} are scheme 
theoretically supported on $\operatorname{Hilb}^n(\mathbb C^3)$.
And the sign comes from $(-1)^{2n^2+n}=(-1)^n$.

Taking localized Euler characteristics and applying \eqref{equ on aqk}, we conclude that
\begin{equation*}A(q,\kappa)=1+\sum_{n\geqslant 1}
q^n\chi_T^{\mathrm{loc}}(\mathbb H^\bullet(A_{n,1},\mathcal C_n))= 1+\sum_{n\geqslant 1}
(-1)^n\kappa^{n/2}q^n\chi_T^{\mathrm{loc}}\left(
\operatorname{Hilb}^n(\mathbb C^3),
\widehat{\mathcal O}^{\mathrm{vir}}
\right)=Z_{\mathbb C^3}(\kappa^{1/2}q) \qedhere
\end{equation*}
\end{proof}

\section{Modules of COHA: spiked instantons}\label{sec on spiked mod}

Nekrasov introduced spiked instantons to study BPS/CFT correspondence in physics \cite{Nek2}. In \cite{AKL}, Arbesfeld-Kool-Lim studied moduli spaces of 
spiked instantons and realized them as global zero loci of isotropic sections of oriented 
orthogonal vector bundles, analogously to the description of Hilbert schemes of points on $\C^4$.
We recall the notation, define their coherent cohomology and construct a COHA action on it. 
As the construction is similar to the one discussed in \S \ref{sec:Hall} and \S \ref{sect on hilbC4 mod}, we keep the construction 
brief and leave details for the reader to check.

\subsection{Moduli of spiked instantons}

Here we follow the convention of \cite{AKL} and write \(x_1,x_2,x_3,x_4\) for the coordinates\footnote{In the previous sections, we use $x_0,x_1,x_2,x_3$ to denote the coordinates instead.} of \(\mathbb C^4\) and denote 
\[
\underline{\mathbf4}=\{1,2,3,4\},\quad
\underline{\mathbf6}=\{12,13,14,23,24,34\},\quad
\underline{\mathbf3}=\{12,13,23\}.
\]
Here \(12\) is shorthand for the set \(\{1,2\}\). For \(A=\{a,b\}\) with \(a<b\), the plane \(\mathbb C^2_A\) is spanned by the \(a\)-th and \(b\)-th coordinate axes. Its complementary pair of indices is \(\bar A=\underline{\mathbf4}\setminus A\). 
The set \(\underline{\mathbf3}\) chooses one representative of each complementary pair \(12\leftrightarrow34\), \(13\leftrightarrow24\), \(23\leftrightarrow14\). 

Fix the (framed) dimension vector 
$$(\vec r,n)=((r_A)_{A\in\underline{\mathbf 6}},n), \quad r:=\sum_A r_A, $$
where \(r_A\) is the framing rank on the plane \(A\), and \(r\) is the total sum. 
Fix vector spaces
$$V=V_n=\mathbb C^n,\quad W_A=\mathbb C^{r_A}. $$
Consider the $\C^4$ quiver: there is one vertex and four loops. Decorate it with the (framed) dimension vector as above and consider the representation space
\[
R=(\underbrace{\operatorname{End}(V)}_{B_i})^{\oplus4}
\oplus\bigoplus_{A\in\underline{\mathbf6}}
\left(\underbrace{\operatorname{Hom}(W_A,V)}_{I_A}\oplus\underbrace{\operatorname{Hom}(V,W_A)}_{J_A}\right).
\]
Consider equations:
$$\mu_A:=[B_a,B_b]+I_AJ_A=0 \in \operatorname{End}(V), \quad \nu_A:=J_{\bar A}I_A=0 \in \operatorname{Hom}(W_A,W_{\bar A}), $$
$$\mu_{A,\bar a}:=B_{\bar a}I_A=0 \in \operatorname{Hom}(W_A,V), \quad \nu_{A,\bar a}:=J_AB_{\bar a}=0 \in  \operatorname{Hom}(V,W_A). $$
Here \(A=\{a<b\}\) ranges over \(\underline{\mathbf6}\), and \(\bar a\) ranges over both elements of \(\bar A\).

The group \(G=\mathrm{GL}(V)\) changes basis at the vertex:
\[
g\cdot(B_i,I_A,J_A)=(gB_ig^{-1},\,gI_A,\,J_Ag^{-1}),
\]
and fixes the equations.  To take a GIT quotient, we choose the \textit{cyclic} stability: a tuple is stable if its incoming framing images generate \(V\) under the four loops:
\[
\sum_{A\in\underline{\mathbf6}}
\mathbb C\langle B_1,B_2,B_3,B_4\rangle I_A(W_A)=V.
\]
This is an open condition and we denote the open subset by \(U^{\mathrm{cyc}}\subset R\). Define 
$$\mathcal A_{\vec r,n}:=U^{\mathrm{cyc}}/G, $$
which is a smooth quasi-projective variety. 

The moduli space of spiked instantons is  
\begin{equation}\label{moduli of spiked inst}
\mathcal M_{\vec r,n}=
\big\{(B,I,J)\in U^{\mathrm{cyc}}: \mu_A=\nu_A=\mu_{A,\bar a}=\nu_{A,\bar a}=0 \big\}/G.
\end{equation}

\subsection{Coherent cohomology}

Consider the Calabi-Yau torus
\[
T=\{(t_1,t_2,t_3,t_4)\in(\mathbb C^*)^4:
t_1t_2t_3t_4=1\}
\]
and the framing torus
\[
T_{\mathrm{fr}}=\prod_A(\mathbb C^*)^{r_A}.
\]
Their action is given by 
\[
(t,w)\cdot(B_i,I_A,J_A)
=
(t_i^{-1}B_i,\ I_Aw_A^{-1},\ t_A^{-1}w_AJ_A),
\]
where for $A=\{a,b\}$, $t_A:=t_at_b$. 

We have the quadratic vector bundle 
\[
\begin{aligned}
E={}&
\bigoplus_{A\in\underline{\mathbf6}}\operatorname{End}(\mathcal V_n)t_A^{-1}\oplus\bigoplus_{A
\in\underline{\mathbf6}}\operatorname{Hom}(W_A,W_{\bar A})t_{\bar A}^{-1}\oplus\bigoplus_{A\in\underline{\mathbf6},\,\bar a\in\bar A}
\operatorname{Hom}(W_A,\mathcal V_n)t_{\bar a}^{-1}\oplus\bigoplus_{A\in\underline{\mathbf6},\,\bar a\in\bar A}
\operatorname{Hom}(\mathcal V_n,W_A)t_A^{-1}t_{\bar a}^{-1}.
\end{aligned}
\]
The equations in \eqref{moduli of spiked inst} define an isotropic section 
$$s\in \Gamma(\mathcal A_{\vec r,n},E).$$
Choose a maximal isotropic subbundle 
\[
\begin{aligned}
\Lambda_{\vec r,n}={}&
\bigoplus_{A\in\underline{\mathbf3}}
\operatorname{End}(\mathcal V_n)t_A^{-1}\oplus
\bigoplus_{A\in\underline{\mathbf3}}
\operatorname{Hom}(W_A,W_{\bar A})t_{\bar A}^{-1}\oplus
\bigoplus_{\substack{A\in\underline{\mathbf6},\,\bar a\in\bar A}}
\operatorname{Hom}(\mathcal V_n,W_A)
t_A^{-1}t_{\bar a}^{-1}.
\end{aligned}
\]
Then we may decompose the isotropic section as
\[
s=(s_\Lambda,s_{\Lambda^\vee}), \,\,\,\text{where}\,\,\, s_\Lambda^{} \in \Gamma(\mathcal A_{\vec r,n},\Lambda_{\vec r,n}),\,\,\,s_\Lambda^{\vee} \in \Gamma(\mathcal A_{\vec r,n},\Lambda_{\vec r,n}^\vee).
\]
Consider the two-periodic complexes 

\[
\begin{aligned}
\mathcal K_{\vec r,n}=\left(\bigwedge\nolimits^\bullet\Lambda_{\vec r,n}^\vee,\,
            \iota_{s_\Lambda}+s_{\Lambda^\vee}\wedge\right), \quad 
\widetilde{\mathcal K}_{\vec r,n}=\left(t_4^{n^2}(\det\mathcal V)^{-r}
              \prod_A(\det W_A)^n\otimes\mathcal K_{\vec r,n}\right)[(r-1)n],
\end{aligned}
\]
where the latter is normalized by some twist of line bundle.

The cohomology sheaves are supported on \(\mathcal M_{\vec r,n}\). The $\Z/2$-graded vector space is defined as 
\[
\mathsf M_{\vec r,n}
=\mathbb H^{ 0}(\mathcal A_{\vec r,n},\widetilde{\mathcal K}_{\vec r,n})\oplus
 \mathbb H^{ 1}(\mathcal A_{\vec r,n},\widetilde{\mathcal K}_{\vec r,n}), \quad \mathsf M_{\vec r}:=\bigoplus_{n\geqslant 0} \mathsf M_{\vec r,n}
\]


\subsection{COHA action}

Fix \(k,n\geqslant 0\) and write \(N=k+n\). Consider the correspondence 
\[
\mathcal A_k\times\mathcal A_{\vec r,n}
 \xleftarrow{ q } Z^{\vec r}_{k,n}
 \xrightarrow{ p }\mathcal A_{\vec r,N}.
\]
Here \(Z_{k,n}^{\vec r}\) parametrizes tuples $(V_N,B_a,I_A,J_A,U)$ such that
\begin{itemize}
\setlength{\parskip}{1ex}

\item \((B_a,I_A,J_A)\) is stable,
\item \(U\subseteq V_N\) is a \(k\)-dimensional subspace,
\item \(B_a(U)\subseteq U\) for every \(a\),
\item \(J_A|_U=0\) for every \(A\).
\end{itemize}
The maps in the correspondence are
\[
p(V_N,B,I,J,U)=(V_N,B,I,J), \quad q(V_N,B,I,J,U)=\big((U,B|_U),(Q=V_N/U,\bar B,\bar I,\bar J)\big).
\]
Here \(\bar B,\bar I,\bar J\) are induced maps on the quotient representations.
It is easy to check that $p$ is projective and $q$ is smooth. 

As in \eqref{fkn}, one can construct an even morphism of two-periodic complexes
\[
f_{k,n}:
q^*\left(
\hK_k^{}
\boxtimes
\widetilde{\mathcal K}_{\vec r,n}
\right)
\rightarrow
p^!\widetilde{\mathcal K}_{\vec r,N}.
\]
Then we define the COHA action by 
$$
\begin{aligned}
\cdot:\mathsf H_k\otimes\mathsf M_{\vec r,n}
&\xrightarrow{q^*}
\mathbb H^{\bullet}\left(
Z_{k,n}^{\vec r},
q^*(\hK_k
\boxtimes\widetilde{\mathcal K}_{\vec r,n})
\right)\\
&\xrightarrow{f_{k,n}}
\mathbb H^{\bullet}\left(
Z_{k,n}^{\vec r},
p^!\widetilde{\mathcal K}_{\vec r,N}
\right)\\
&\xrightarrow{\operatorname{Tr}_p}\mathbb H^{\bullet}\left(
\mathcal A_{\vec r,N},
\widetilde{\mathcal K}_{\vec r,N}
\right)=\mathsf M_{\vec r,N}.
\end{aligned}
$$
By an argument similar to that of Theorems \ref{thm on Hall prod}, \ref{thm on coha ass}, 
one has the associativity   
\[
(a*b)\cdot m=a\cdot(b\cdot m).
\]

\begin{Remark}
Pomoni-Yan-Zhang \cite{PYZ} introduced \textit{tetrahedron instantons} 
as analogues of Nekrasov's spiked instantons where the support of instantons is a union of three dimensional subspaces on 
$\C^4$. One can define coherent cohomology on their moduli spaces. An action of the COHA on them is also expected. 

\end{Remark}


\begin{thebibliography}{MNOP06}


\bibitem[Alp]{Alp}J. Alper, \emph{Good moduli spaces for Artin stacks}, Annales de l Institut Fourier 63 (2013), no. 6, 2349--2402.

\bibitem[AKL]{AKL}N. Arbesfeld, M. Kool and W. Lim,
\emph{The geometry of Nekrasov's gauge origami theory}, arXiv:2602.00984.


\bibitem[BJ]{BJ}
D.~Borisov and D.~Joyce, \emph{Virtual fundamental classes for moduli spaces of
  sheaves on {C}alabi-{Y}au four-folds}, Geom. Topol. 21, (2017) 3231--3311.
 


\bibitem[CL]{CL}
Y.~Cao and N.~C. Leung, \emph{Donaldson-{T}homas theory for {C}alabi-{Y}au 4-folds}, arXiv:1407.7659. 


\bibitem[CK]{CK}
Y.~Cao and M.~Kool, \emph{Zero-dimensional Donaldson-Thomas invariants of
  {C}alabi-{Y}au 4-folds}, Adv. Math. 338 (2018), 601--648.
  
\bibitem[CKM]{CKM}Y.~Cao, M.~Kool, and S.~Monavari, \emph{K--theoretic DT/PT correspondence for toric Calabi-Yau 4-folds}, 
Comm. Math. Phys. 396 (2022), no. 1, 225--264.


\bibitem[COZZ1]{COZZ1} Y. Cao, A. Okounkov, Y. Zhou, and Z. Zhou, \textit{Stable envelopes for critical loci}, arXiv:2512.23929.

\bibitem[COZZ2]{COZZ2} Y. Cao, A. Okounkov, Y. Zhou, and Z. Zhou, \textit{Shifted quantum groups via critical stable envelopes}, arXiv:2601.01518.



\bibitem[CZZ]{CZZ} Y.~Cao, G.~Zhao and Z. Zhou, \textit{A degeneration formula of Donaldson-Thomas theory on local Calabi-Yau 4-folds}, 
Compos. Math., 162, Issue 9, (2026), 1887--1955.




\bibitem[Dav]{Dav}B. Davison, \textit{The critical CoHA of a quiver with potential}. Q. J. Math. 68 (2017), no. 2, 635--703.




\bibitem[DM]{DM}
B.~Davison and S.~Meinhardt,
\emph{Cohomological Donaldson--Thomas theory of a quiver with potential and
quantum enveloping algebras}, Invent. Math.~221, (2020) 777--871.


\bibitem[Fr]{Fr}H. Franzen, \emph{On Cohomology Rings of Non-Commutative Hilbert Schemes and CoHa-Modules}, arXiv:1312.1499.


\bibitem[HLTW]{HLTW}Y. Huang, Q. Lou, J. Tian, Y. Wang, \emph{A note on the quantization of M2-branes on local Calabi-Yau manifolds}, arXiv:2611.00687v2.


\bibitem[Kac]{Kac}V. G. Kac, \textit{Classification of infinite-dimensional simple linearly compact Lie superalgebras},
Adv. Math. 139 (1998), 1--55.


\bibitem[KN1]{KN1}T. Kimura and G. Noshita, \textit{Gauge origami and quiver W-algebras}, arXiv:2310.08545v2. 

\bibitem[KN2]{KN2}T. Kimura and G. Noshita, \textit{Gauge origami and quiver W-algebras III: Donaldson-Thomas qq-characters}, arXiv:2411.01987v2.



\bibitem[KS]{KS} M. Kontsevich and Y. Soibelman, \textit{Cohomological Hall algebra, exponential Hodge structures and motivic Donaldson-Thomas invariants}, Commun. Number Theory Phys. 5 (2011), no. 2, 231--352.


\bibitem[KR]{KR}
M.~Kool and J.~V.~Rennemo,
\emph{Proof of a magnificent conjecture}, arXiv:2507.02852v3.


\bibitem[Ku]{Ku}
N.~Kuhn,
\emph{Spin structures on perfect complexes}, arXiv:2410.20623.


\bibitem[Liu]{Liu}X. Liu, \emph{A proof of Nekrasov's magnificent four conjecture via degeneration formula}, arXiv:2612.38950.

\bibitem[MO]{MO}D. Maulik and A. Okounkov, \emph{Quantum groups and quantum cohomology}, Ast\'erisque 408 (2019), ix+209. 

\bibitem[Mu]{Mu}I.~M.~Musson, \emph{Lie Superalgebras and Enveloping Algebras},
Graduate Studies in Mathematics, Vol.~131,
American Mathematical Society, Providence, RI, 2012.


\bibitem[Nek1]{Nek2} N. Nekrasov, \textit{BPS/CFT correspondence II: instantons at crossroads, moduli and compactness theorem}, 
Adv. Theor. Math. Phys. 21 (2017) 503--583.

\bibitem[Nek2]{Nek1} N.~Nekrasov, \textit{Magnificent Four},  Ann.~Inst.~Henri Poincar\'e D 7 (2020) no.~4 505--534.



 
\bibitem[OT]{OT} J.~Oh and R.~P.~Thomas, \textit{Counting sheaves on Calabi-Yau 4-folds I}, Duke~Math. J. 172~(7) (2023), 1333--1409.

\bibitem[Oko]{Oko} A.\,Okounkov, \textit{Lectures on K-theoretic computations in enumerative geometry}, Geometry of moduli spaces and representation theory, 251--380,~IAS/Park~City~Math.~Ser.,~24,~Amer.~Math.~Soc.,~Providence, RI, 2017. 


\bibitem[PYZ]{PYZ} E. Pomoni, W. Yan, and X. Zhang, \textit{Tetrahedron instantons}, Comm. Math. Phys. 393 (2022), no. 2, 781--838.

\bibitem[Pro]{Pro}C. Procesi, \textit{Invariants of commuting matrices}, arXiv:1501.05190v3.
 
\bibitem[RSYZ]{RSYZ}M. Rapcak, Y. Soibelman, Y. Yang and G. Zhao, \textit{Cohomological Hall algebras, vertex algebras and instantons}, 
Comm. Math. Phys. 376 (2020), 1803--1873.

\bibitem[SV]{SV} O.~Schiffmann, and E.~Vasserot, \textit{Cherednik Algebras, W-Algebras and the Equivariant Cohomology of the Moduli Space of Instantons on $\mathbb A^2$}, Publ. Math. Inst. Hautes Études Sci., vol. 118, no. 1, May 2013, pp. 213--342.


\bibitem[S]{S}Y. Soibelman, \textit{Remarks on Cohomological Hall algebras and their representations}, arXiv:1404.1606.

 
\bibitem[Stacks]{Stacks}
The Stacks Project Authors,
\emph{The Stacks Project},
\url{https://stacks.math.columbia.edu}.

\bibitem[Va]{Va}F. Vaccarino, \textit{The ring of multisymmetric functions}, Annales de l'Institut Fourier 55 (2005), no. 3, 717--731.


\bibitem[VV1]{VV1}M.~Varagnolo and E.~Vasserot, \textit{Quantum loop groups and critical convolution algebras}, arXiv:2302.01418.

\bibitem[VV2]{VV2}M.~Varagnolo and E.~Vasserot, \textit{Non symmetric quantum loop groups and $K$-theory}, Ann. Sci. Ec. Norm. Super. 59 (2026) 1--66.




\end{thebibliography}
\end{document}